\documentclass[twoside,a4paper,reqno,11pt]{amsart}
\usepackage[a4paper,hmargin=20mm,vmargin=20mm]{geometry}
\usepackage[T1]{fontenc}
\usepackage{lmodern,amsmath,amssymb,amsthm,mathtools,microtype}
\usepackage{booktabs,array,tabularx}
\usepackage{tikz}
\usepackage{enumitem}
\usepackage{needspace}
\usepackage{float}
\usepackage[colorlinks=true,allcolors=blue]{hyperref}

\setlist[enumerate]{itemsep=3pt,topsep=\glueexpr 3pt-\parskip\relax,partopsep=0pt,leftmargin=*}
\setlist[enumerate,1]{label=\textup{(\roman*)},widest=iii,align=left}
\setlist[enumerate,2]{label=\textup{(\alph*)}}
\newcolumntype{Y}{>{\raggedright\arraybackslash}X}

\theoremstyle{definition}
\newtheorem{maintheorem}{Theorem}
\newtheorem{theorem}{Theorem}[section]
\newtheorem{proposition}[theorem]{Proposition}
\newtheorem{lemma}[theorem]{Lemma}
\newtheorem{corollary}[theorem]{Corollary}
\newtheorem{remark}[theorem]{Remark}
\counterwithin*{theorem}{subsection}
\renewcommand{\thetheorem}{\ifnum\value{subsection}>0 \thesubsection\else\thesection\fi.\arabic{theorem}}

\makeatletter
\let\c@equation\c@theorem
\makeatother

\newcommand{\g}{\mathfrak g}
\newcommand{\Z}{\mathbb Z}
\newcommand{\Q}{\mathbb Q}
\newcommand{\C}{\mathbb C}
\renewcommand{\k}{\Bbbk}
\newcommand{\cl}[1]{\overline{#1}}
\newcommand{\Ad}{\operatorname{Ad}}
\newcommand{\Lie}{\operatorname{Lie}}

\usepackage{eucal,latexsym}

\title[Hesselink strata and closure orders]{Hesselink strata and closure orders in exceptional groups and Lie algebras}
\author{Alexander Premet}
\address{Department of Mathematics, The University of Manchester, Manchester M13 9PL, UK}
\email{sasha.premet@manchester.ac.uk}
\author{Adam R. Thomas}
\address{Mathematics Institute, University of Warwick, Coventry CV4 7AL, UK}
\email{adam.r.thomas@warwick.ac.uk}
\begin{document}
\setlength{\parindent}{0pt}
\setlength{\parskip}{6pt plus 2pt}
\begin{abstract}
Let $G_\Z$ be a split reductive group scheme over $\Z$, let $V_\Z$ be an admissible $G_\Z$-module, and write $G_\k$ and $V_\k$ for their base changes to an algebraically closed field $\k$. We show that the Hesselink strata of the nullcone $\mathcal N(V_\k)$ have the same closure ordering as those of $\mathcal N(V_\C)$, and that they are the Mizuno--Spaltenstein pieces of $\mathcal N(V_\k)$ when each stratum of $\mathcal N(V_\C)$ is a single orbit. For the unipotent variety of $G_\k$, we repair the case-free proof by Clarke and the first author that the Hesselink strata are the Mizuno--Spaltenstein pieces. For the exceptional groups, we combine these results with explicit calculations to determine the closure ordering on nilpotent orbits and to verify the closure ordering on unipotent classes. We draw the Hasse diagrams in all cases.
\end{abstract}
\maketitle
\vspace{-22pt}
\begingroup
\def\H{\mathcal H}
\def\X{\mathcal X}
\def\OO{\mathcal O}
\def\NN{\mathcal N}
\def\V{\mathcal V}
\def\m{\mathfrak m}

\section{Introduction}\label{sec:intro}
Let $G_\Z$ be a split reductive group scheme over $\Z$. Throughout the paper, $\k$ denotes an algebraically closed field of characteristic $p\geq0$. We write $G_\k=G_\Z(\k)$, and use the same notation over other algebraically closed fields, such as $\C$. An admissible $G_\Z$-module is a free $\Z$-module $V_\Z$ of finite rank with an action of the distribution algebra $\mathrm{Dist}(G_\Z)$, such that $V_\Z$ is the direct sum of its weight spaces (see Section~\ref{sec:prelims}). Then $V_\k=V_\Z\otimes_\Z\k$ is a rational $G_\k$-module.

Let $\NN(V_\k)$ be the nullcone of $V_\k$, the variety of its $G_\k$-unstable vectors. The Hesselink strata $\H_\k(\lambda,d)$ of $\NN(V_\k)$ are defined in Section~\ref{sec:strata-closures}, where they are indexed by a finite set $\Lambda(V_\Z)$ which does not depend on $\k$. Its elements are pairs $(\lambda,d)$, where $\lambda$ is a dominant cocharacter and $d$ is a positive integer.
Our first main result answers two questions of Lemaire in \cite[Remarque~2.10.3(iii)]{Lem26}.
\begin{maintheorem}\label{thm:strata}
Let $V_\Z$ be an admissible $G_\Z$-module, let $(\lambda,d),(\lambda',d')\in\Lambda(V_\Z)$ and let $\k$ be an algebraically closed field. Then
$$
\cl{\H_\k(\lambda,d)}\subseteq\cl{\H_\k(\lambda',d')}\quad\Longleftrightarrow\quad\cl{\H_\C(\lambda,d)}\subseteq\cl{\H_\C(\lambda',d')}
$$
and
$$
\H_\k(\lambda,d)\cap\cl{\H_\k(\lambda',d')}\neq\varnothing\quad\Longleftrightarrow\quad\H_\C(\lambda,d)\cap\cl{\H_\C(\lambda',d')}\neq\varnothing.
$$
\end{maintheorem}

For orbits $\OO$ and $\OO'$ in $\NN(V_\k)$, we write $\OO\leq\OO'$ if $\OO$ lies in the closure of $\OO'$. If every Hesselink stratum of $\NN(V_\C)$ and of $\NN(V_\k)$ is a single orbit, Theorem~\ref{thm:strata} shows that the posets $\NN(V_\C)/G_\C$ and $\NN(V_\k)/G_\k$ are isomorphic.

We call an admissible $G_\Z$-module $V_\Z$ \emph{excellent} if every Hesselink stratum of $\NN(V_\C)$ is a single $G_\C$-orbit. For $(\lambda,d)\in\Lambda(V_\Z)$ we then write $\OO_\C(\lambda,d)$ for this orbit. The \emph{Mizuno--Spaltenstein piece}, or MS-piece, of $\NN(V_\k)$ associated with $(\lambda,d)$ is
\begin{equation}\label{eq:ms-piece}
\mathrm{MS}_\k(\lambda,d)=\cl{\H_\k(\lambda,d)}\setminus
\biggl(\{0\}\cup\!\!\bigcup_{\cl{\OO_\C(\lambda',d')}\subsetneq\cl{\OO_\C(\lambda,d)}}
\cl{\H_\k(\lambda',d')}\biggr),
\end{equation}
and $\{0\}$ is a further piece. The unipotent Hesselink strata and the unipotent MS-pieces of $G_\k$ are defined in Section~\ref{sec:pieces}.

Lusztig's property $\mathfrak{P}_3$ says that the unipotent MS-pieces partition the unipotent variety, and in \cite[1.1]{Lus05} he conjectured that it holds in every characteristic. As in \cite[1.4]{CP13}, we also write $\mathfrak{P}_3$ for the same property of the MS-pieces of $\NN(\g_\k)$ and $\NN(\g_\k^*)$, where $\g_\k=\Lie(G_\k)$. Section~\ref{sec:history} describes earlier work on $\mathfrak{P}_3$. Clarke and the first author claimed in \cite{CP13} that $\mathfrak{P}_3$ holds in all cases, but their case-free argument was incomplete, as we explain in Remark~\ref{rem:clarke-premet}. Our second main result fills this gap for excellent modules and for the unipotent variety.
\needspace{4\baselineskip}
\begin{maintheorem}\label{thm:pieces}
Let $\k$ be an algebraically closed field.
\begin{enumerate}
\item\label{pieces:modules} If $V_\Z$ is an excellent $G_\Z$-module, then $\mathrm{MS}_\k(\lambda,d)=\H_\k(\lambda,d)$ for every $(\lambda,d)\in \Lambda(V_\Z)$. Hence the MS-pieces of $\NN(V_\k)$ form a partition of $\NN(V_\k)$.
\item\label{pieces:unipotent} The unipotent MS-pieces of $G_\k$ are its unipotent Hesselink strata. Moreover, the closure of one unipotent Hesselink stratum of $G_\k$ contains another if and only if the same holds for the corresponding strata of $G_\C$.
\end{enumerate}
\end{maintheorem}

By Theorem~\ref{thm:pieces}, property $\mathfrak{P}_3$ holds for the unipotent variety of $G_\k$, for $\NN(\g_\k)$ and for $\NN(\g_\k^*)$. Spaltenstein proved the second assertion of part~\ref{pieces:unipotent} in \cite[Theorem~III.5.2]{Spa82}, and Lemaire gave a case-by-case proof of the first in \cite[Section~3.5, \S4, and Lemme~3.5.5]{Lem26}, using Spaltenstein's diagrams for the exceptional groups. If $G_\Z$ is simple, part~\ref{pieces:modules} also applies to the Vinberg modules of inner semisimple automorphisms of $\g_\k$ and to the modules of the gradings given by inner subgroup schemes $\mu_p\subseteq G_\k$. Indeed, we show in Section~\ref{sec:gradings} that all of these are base changes of excellent modules for reductive subgroup schemes of $G_\Z$. When $p$ is bad, the modules of $\mu_p$-gradings can behave differently from Vinberg modules. By Proposition~\ref{prop:half-spin}, their nullcones can contain infinitely many orbits. Moreover, the nilpotent elements of $\g_\k$ in such a module need not all lie in its nullcone. For example, when $G_\Z$ has type $E_8$ and $p=2$, the module in Proposition~\ref{prop:regular-nilpotent} has dimension $128$ and its nilpotent elements form a set of dimension $124$, while its nullcone has dimension at most $120$.

Now let $G$ be a simple algebraic group over $\k$, and let $\g=\Lie(G)$. The order $\leq$ on the nilpotent orbits of $\g$ defined above, and the analogous order on the unipotent classes of $G$, are called the closure orderings. Our third main result combines Theorems~\ref{thm:strata} and~\ref{thm:pieces} with explicit calculations.

\needspace{4\baselineskip}
\begin{maintheorem}\label{thm:orders}
Let $G$ be of exceptional type. The closure orderings on the nilpotent orbits of $\g$ and on the unipotent classes of $G$ are those shown in Appendix~\ref{sec:diagrams}. They are the same as in characteristic zero unless $(G,p)$ is $(G_2,3)$, $(F_4,2)$, $(E_7,2)$, $(E_8,2)$ or $(E_8,3)$.
\end{maintheorem}

For $p>0$, our proof of Theorem~\ref{thm:orders} relies on the classification of the nilpotent orbits and unipotent classes by Liebeck and Seitz in \cite{LS12}, and on the closure orderings in characteristic zero. In bad characteristic, Hesselink determined the nilpotent ordering for $G_2$ in \cite[p.~643]{Hes19}, and Spaltenstein for $F_4$ with $p=2$ in \cite[Table~2]{Spa84}. Spaltenstein also gave the unipotent orderings in \cite[Proposition~II.10.4 and Section~IV.2]{Spa82}, and attributed those for $E_6$, $E_7$ and $E_8$ to Mizuno's work in \cite{Miz77,Miz80}. In \cite[p.~451]{Lus05}, Lusztig noted that Mizuno's computations are largely omitted. Our proof gives an independent verification of all these orderings.

\subsection*{AI declaration}
We made extensive use of the AI systems Claude (Anthropic) and Codex (OpenAI) in preparing this paper, to carry out and cross-check the computations and to check proofs and references. Some of the arguments, among them one direction of the second equivalence in Theorem~\ref{thm:strata} and the proofs of Propositions~\ref{prop:half-spin} and~\ref{prop:regular-nilpotent}, were found using these systems. Wherever possible, we have given arguments that can be checked by hand. The authors have checked all the results and take full responsibility for the paper.

\section{Preliminaries}\label{sec:prelims}

Let $T_\Z$ be a split maximal torus of $G_\Z$, and write $T_\k=T_\Z(\k)$. The character and cocharacter lattices $X$ and $Y$ of $T_\k$ and the root system $\Phi$ of $G_\k$ with respect to $T_\k$ do not depend on $\k$. Write $\langle\ ,\ \rangle$ for the natural pairing between $X$ and $Y$. Fix a basis of $\Phi$, let $\Phi^+$ be the set of positive roots, and let $Y^+$ be the set of dominant cocharacters in $Y$. Let $W$ be the Weyl group of $\Phi$, and for $w\in W$ let $n_w\in N_{G_\k}(T_\k)$ represent $w$. Let $B_\Z$ be the Borel subgroup scheme of $G_\Z$ corresponding to $\Phi^+$, with unipotent radical $U_\Z$. For $\alpha\in\Phi$ let $x_\alpha$ be the root homomorphism of $G_\Z$ in \cite[II.1.2]{Jan03}, and let $e_\alpha=(dx_\alpha)(1)$ and $h_\alpha=[e_\alpha,e_{-\alpha}]$. When $G_\Z$ is semisimple, we choose the $x_\alpha$ so that $e_\alpha$ and $x_\alpha(a)$ are the root vectors and root elements of \cite[Section~3]{Ste67}.

Let $V_\Z$ be an admissible $G_\Z$-module, and for $\mu\in X$ let $V_{\Z,\mu}$ be the weight space on which $\mathrm{Dist}(T_\Z)$ acts through $\mu$. For a commutative ring $S$ we write $V_S=V_\Z\otimes_\Z S$, and we use the subscript $S$ in the same way for submodules of $V_\Z$ and for other admissible modules. It follows from \cite[I.2.11, II.1.19 and II.1.20]{Jan03} that $V_\k$ is a rational $G_\k$-module with $\mu$-weight space $V_{\k,\mu}$. By \cite[II.1.12 and II.1.19(6)]{Jan03}, the element $x_\alpha(a)$ with $a\in S$ acts on $V_S$ as $\sum_{n\geq0}a^nX_{\alpha,n}$, where $X_{\alpha,n}\in\mathrm{Dist}(G_\Z)$ is the $n$th divided power of $e_\alpha$. For $\lambda\in Y$ and $d\in\Z$, let $V_\Z(\lambda,d)$ be the sum of the weight spaces $V_{\Z,\mu}$ with $\langle\mu,\lambda\rangle=d$. Let $V_\Z(\lambda,\geq d)=\bigoplus_{i\geq d}V_\Z(\lambda,i)$ and $V_\Z(\lambda,>d)=V_\Z(\lambda,\geq d+1)$. Thus $V_\k(\lambda,d)$ is the subspace of $V_\k$ on which $\lambda(t)$ acts as $t^d$.

The Lie algebra $\g_\Z$ of $G_\Z$ is an admissible $G_\Z$-module under the adjoint action, and $\Lie(G_\k)=\g_\Z\otimes_\Z\k$. Let $P_\k(\lambda)$ be the parabolic subgroup of $G_\k$ with Lie algebra $\g_\k(\lambda,\geq0)$, and call $\langle\beta,\lambda\rangle$ the $\lambda$-degree of a root $\beta$.

Fix a $W$-invariant inner product $(\ ,\ )$ on $Y\otimes_\Z\mathbb{Q}$. When $G_\Z$ is simple and simply laced, we scale it so that the coroots have squared length $2$. The linear map sending each coroot $\beta^\vee$ to $\beta$ then carries it to an inner product $(\ ,\ )$ on the rational span of the roots, for which the roots have squared length $2$.

When $G_\Z$ is simple, we number the simple roots $\alpha_1,\dots,\alpha_\ell$ as in \cite[Planches~I--IX]{Bou68}. A cocharacter $\lambda$ of $T_\k$ is specified by the tuple of its values $\langle\alpha_i,\lambda\rangle$ on the simple roots. A string such as $1110$ denotes the root with those simple-root coefficients, and $e_{1110}$ denotes its root vector. We also write $e_i$ for $e_{\alpha_i}$ in types $F_4$, $E_7$ and $E_8$.

In type $E_8$, let $\tilde\alpha=23465432$ be the highest root. The Killing form of $\g_\Z$ divided by $60$ is an integral $G_\Z$-invariant symmetric bilinear form, with value $\pm1$ at $(e_\alpha,e_{-\alpha})$ for every root $\alpha$. Its Gram matrix on the coroots is the Cartan matrix, which has determinant $1$. Hence its base change to $\g_\k$ is a nondegenerate $G_\k$-invariant form, which we write $(\ ,\ )_\g$.

\section{Hesselink strata}\label{sec:strata}
In this section we prove Theorems~\ref{thm:strata} and~\ref{thm:pieces}. Fix an admissible $G_\Z$-module $V_\Z$. We call $\lambda\in Y^+$ \emph{primitive} if $\lambda\notin nY$ for every integer $n\geq2$.

To pass between characteristic $0$ and characteristic $p$, we reduce modulo a prime ideal. Let $\bar{\mathbb Q}$ be the field of algebraic numbers in $\C$, and let $\bar\Z$ be its ring of integers. If $p>0$, we fix a maximal ideal $\m$ of $\bar\Z$ containing $p$, and we identify the field $\bar\Z/\m$ with the algebraic closure $\bar{\mathbb F}_p$ of $\mathbb F_p$ in $\k$. For a finite extension $K$ of $\mathbb Q$ in $\bar{\mathbb Q}$, let $A_K$ be the localisation of $K\cap\bar\Z$ at the prime ideal $K\cap\m$. It is a discrete valuation ring with fraction field $K$, and its residue field is a subfield of $\bar{\mathbb F}_p$.

\subsection{Closures of Hesselink strata}\label{sec:strata-closures}

For nonzero $\lambda\in Y$, let $L_\Z(\lambda)$ be the centraliser of $\lambda$ in $G_\Z$. The group $L_\k(\lambda)=L_\Z(\lambda)(\k)$ is a Levi subgroup of $P_\k(\lambda)$. Let $L^\perp_\k(\lambda)$ be the subgroup of $L_\k(\lambda)$ generated by its derived subgroup and the images of the cocharacters $\nu\in Y$ with $(\nu,\lambda)=0$. By \cite[Proposition~4.3]{CP13}, there exists a reductive subgroup scheme $L^\perp_\Z(\lambda)$ of $L_\Z(\lambda)$ such that $L^\perp_\Z(\lambda)(\k)=L^\perp_\k(\lambda)$ for every $\k$.

Since $L^\perp_\Z(\lambda)$ centralises $\lambda$, it acts on $V_\Z(\lambda,d)$, so $V_\k(\lambda,d)$ is a rational $L^\perp_\k(\lambda)$-module. By Seshadri's theorem \cite[Proposition~6]{Ses77}, a vector $v\in V_\k(\lambda,d)$ is $L^\perp_\k(\lambda)$-semistable if and only if $F(v)\neq0$ for some homogeneous $L^\perp_\Z(\lambda)$-invariant $F\in S(V_\Z(\lambda,d)^*)$ of positive degree. Moreover, it is shown in \cite[4.2 and 6.1]{CP13} that there exists an open subscheme $\V(\lambda,d)_{ss}$ of $V_\Z(\lambda,d)$ such that, for every $\k$, the set $\V(\lambda,d)_{ss}(\k)$ consists of the $L^\perp_\k(\lambda)$-semistable vectors in $V_\k(\lambda,d)$.

Following \cite[6.2]{CP13}, let $\Lambda(V_\Z)$ be the set of pairs $(\lambda,d)\in Y^+\times\Z_{>0}$ such that $\lambda$ is primitive and $\V(\lambda,d)_{ss}(\k)\neq\varnothing$. For $(\lambda,d)\in\Lambda(V_\Z)$ let
$$
\X_\k(\lambda,d)=\V(\lambda,d)_{ss}(\k)\oplus\bigoplus_{i>d}V_\k(\lambda,i)\qquad\text{and}\qquad\H_\k(\lambda,d)=G_\k\cdot\X_\k(\lambda,d).
$$
The sets $\X_\k(\lambda,d)$ are \emph{blades} of $\NN(V_\k)$, as defined in \cite[4.1]{Hes79}. By \cite[Theorems~6.1 and 6.2]{CP13}, the set $\Lambda(V_\Z)$ is finite and does not depend on $\k$, each $\H_\k(\lambda,d)$ is a Hesselink stratum of $\NN(V_\k)$ for the norm given by $(\ ,\ )$, and
\begin{equation}\label{eq:strata}
\NN(V_\k)=\{0\}\sqcup\bigsqcup_{(\lambda,d)\in\Lambda(V_\Z)}\H_\k(\lambda,d).
\end{equation}

The group $L^\perp_\k(\lambda)$ is normal in $L_\k(\lambda)$, and the unipotent radical of $P_\k(\lambda)$ acts trivially on $V_\k(\lambda,\geq d)/V_\k(\lambda,>d)$. Hence the blade $\X_\k(\lambda,d)$ is $P_\k(\lambda)$-stable. Its closure is $V_\k(\lambda,\geq d)$, because $\V(\lambda,d)_{ss}(\k)$ is a nonempty open subset of $V_\k(\lambda,d)$. Since $G_\k/P_\k(\lambda)$ is projective, it follows that
$$
\cl{\H_\k(\lambda,d)}=G_\k\cdot V_\k(\lambda,\geq d).
$$

The proofs of Theorems~\ref{thm:strata} and~\ref{thm:pieces}\ref{pieces:unipotent} use the following form of the Iwasawa decomposition.

\begin{lemma}\label{lem:iwasawa}
Let $p>0$, let $K$ be a finite extension of $\mathbb Q$ in $\bar{\mathbb Q}$ and let $g\in G_\Z(K)$. Then $g=g_0b$, where $b\in B_\Z(K)$ and $g_0$ is a product of root elements $x_\alpha(a)$ with $a\in A_K$.
\end{lemma}

\begin{proof}
Let $E$ be the subgroup of $G_\Z(K)$ generated by the root elements $x_\alpha(t)$ with $t\in K$. Since $E$ is normalised by $T_\Z(K)$, it follows from \cite[II.1.4 and II.1.9]{Jan03} that $g=g'h$ with $g'\in E$ and $h\in T_\Z(K)$. The derived subalgebra of $\g_\C$ acts faithfully on $\g_\C$, and $\g_\Z$ is stable under the operators $X_{\alpha,n}$. Hence $\Ad(E)$ is the Chevalley group constructed from the lattice $\g_\Z$ over $K$ in \cite[Section~3]{Ste67}. The discrete valuation ring $A_K$ is a Euclidean domain, so it follows from \cite[Theorem~18 and Corollary~3]{Ste67} that $\Ad(g')=\Ad(g_0b')$ with $b'\in B_\Z(K)$ and $g_0$ as required. The kernel of $\Ad$ on $G_\Z(K)$ is the centre, which lies in $T_\Z(K)$, so $g'=g_0b'z$ with $z\in T_\Z(K)$. Thus $g=g_0b$ with $b=b'zh$.
\end{proof}

We use the next lemma to compare $\k$ with $\C$ in both equivalences of Theorem~\ref{thm:strata}.

\begin{lemma}\label{lem:dominant}
Let $\varphi_\k\colon\k^m\to\k^n$ and $\varphi_\C\colon\C^m\to\C^n$ be morphisms given by the same polynomials with integer coefficients. If $\varphi_\k$ is dominant, then $\varphi_\C$ is dominant.
\end{lemma}

\begin{proof}
Suppose that $\varphi_\C$ is not dominant, and let $f$ be a nonzero polynomial on $\C^n$ such that $f\circ\varphi_\C=0$. The equation $f\circ\varphi_\C=0$ amounts to a system of homogeneous linear equations over $\Z$ in the coefficients of $f$, so we may assume that the coefficients are integers with greatest common divisor $1$. The image $f_\k$ of $f$ over $\k$ is therefore nonzero, and it satisfies $f_\k\circ\varphi_\k=0$, which contradicts the dominance of $\varphi_\k$.
\end{proof}

\begin{proof}[Proof of Theorem~\ref{thm:strata}]
We first determine which vectors in $V_\k(\lambda,\geq d)$ lie in $\cl{\H_\k(\lambda',d')}$. Let $v$ be such a vector. Since $\cl{\H_\k(\lambda',d')}=G_\k\cdot V_\k(\lambda',\geq d')$, there exists $g\in G_\k$ such that $v\in gV_\k(\lambda',\geq d')$. The element $g$ lies in a Bruhat cell $B_\k n_wB_\k$ with $w\in W$. Let $V_\Z(w)$ be the sum of the weight spaces $V_{\Z,\mu}$ with $\langle\mu,\lambda\rangle\geq d$ and $\langle\mu,w\lambda'\rangle\geq d'$. Then $V_\k(w)$ is the intersection of $V_\k(\lambda,\geq d)$ and $n_wV_\k(\lambda',\geq d')$. Since $V_\k(\lambda,\geq d)$ and $V_\k(\lambda',\geq d')$ are $B_\k$-stable, it follows that $v\in B_\k\cdot V_\k(w)$. Conversely, each $V_\k(w)$ is contained in the $B_\k$-stable sets $V_\k(\lambda,\geq d)$ and $\cl{\H_\k(\lambda',d')}$. Hence
\begin{equation}\label{eq:bruhat}
V_\k(\lambda,\geq d)\cap\cl{\H_\k(\lambda',d')}=\bigcup_{w\in W}B_\k\cdot V_\k(w).
\end{equation}

We begin with the first equivalence. Suppose that $\cl{\H_\k(\lambda,d)}\subseteq\cl{\H_\k(\lambda',d')}$. Each $V_\k(w)$ is $T_\k$-stable, so \eqref{eq:bruhat} shows that $V_\k(\lambda,\geq d)$ is the union of the finitely many subsets $U_\k\cdot V_\k(w)$ with $w\in W$. One of these subsets is dense, because $V_\k(\lambda,\geq d)$ is irreducible. Thus there exists $w\in W$ such that the morphism $\varphi_\k\colon U_\k\times V_\k(w)\to V_\k(\lambda,\geq d)$ sending $(u,y)$ to $uy$ is dominant. Since $V_\Z$ is admissible, $\varphi_\k$ and the corresponding morphism $\varphi_\C$ are given by the same polynomials with integer coefficients, in the parameters $t_\alpha$ of $u=\prod_{\alpha>0}x_\alpha(t_\alpha)$ and the coordinates of $y$. Hence $U_\C\cdot V_\C(w)$ is dense in $V_\C(\lambda,\geq d)$ by Lemma~\ref{lem:dominant}. It lies in the closed $G_\C$-stable set $G_\C\cdot V_\C(\lambda',\geq d')$, and therefore $\cl{\H_\C(\lambda,d)}\subseteq\cl{\H_\C(\lambda',d')}$.

Conversely, suppose that $\cl{\H_\C(\lambda,d)}\subseteq\cl{\H_\C(\lambda',d')}$. Fix a basis of $V_\Z(\lambda,\geq d)$. To prove the same inclusion over $\k$, we show that each vector of $V_\k(\lambda,\geq d)$ whose coordinates are algebraic over the prime field of $\k$ lies in $G_\k\cdot V_\k(\lambda',\geq d')$. First let $v\in V_{\bar{\mathbb Q}}(\lambda,\geq d)$. The equation $v=gv'$ with $g\in G_\C$ and $v'\in V_\C(\lambda',\geq d')$ is a system of polynomial equations with coefficients in $\bar{\mathbb Q}$. It has a solution by assumption. By Hilbert's Nullstellensatz, it also has a solution with $g\in G_{\bar{\mathbb Q}}$ and $v'\in V_{\bar{\mathbb Q}}(\lambda',\geq d')$. This deals with the case $p=0$, since $\k$ then contains a copy of $\bar{\mathbb Q}$.

Now let $p>0$ and let $v\in V_{\bar{\mathbb F}_p}(\lambda,\geq d)$. Choose $\tilde v\in V_{\bar\Z}(\lambda,\geq d)$ with image $v$. By the previous paragraph, there exist $g\in G_{\bar{\mathbb Q}}$ and $v'\in V_{\bar{\mathbb Q}}(\lambda',\geq d')$ such that $\tilde v=gv'$. Let $K$ be a finite extension of $\mathbb Q$ in $\bar{\mathbb Q}$ over which $\tilde v$, $v'$ and $g$ are defined, and write $g=g_0b$ as in Lemma~\ref{lem:iwasawa}. Each $x_\alpha(a)$ with $a\in A_K$ stabilises $V_{A_K}$, and $b$ stabilises $V_K(\lambda',\geq d')$. Hence the element $z=g_0^{-1}\tilde v=bv'$ lies in
$$
V_{A_K}\cap V_K(\lambda',\geq d')=V_{A_K}(\lambda',\geq d').
$$
Since $\tilde v=g_0z$, reducing modulo the maximal ideal of $A_K$ shows that $v$ lies in $G_{\bar{\mathbb F}_p}\cdot V_{\bar{\mathbb F}_p}(\lambda',\geq d')$.

Thus the closed $G_\k$-stable set $\cl{\H_\k(\lambda',d')}=G_\k\cdot V_\k(\lambda',\geq d')$ contains every vector of $V_\k(\lambda,\geq d)$ whose coordinates are algebraic over the prime field. These vectors are dense in $V_\k(\lambda,\geq d)$, and therefore $\cl{\H_\k(\lambda,d)}=G_\k\cdot V_\k(\lambda,\geq d)$ lies in $\cl{\H_\k(\lambda',d')}$.

For the second equivalence, let $V'_\Z(w)=V_\Z(w)\cap V_\Z(\lambda,d)$ for $w\in W$. The blade $\X_\k(\lambda,d)$ is a $B_\k$-stable subset of $V_\k(\lambda,\geq d)$. By \eqref{eq:bruhat}, the stratum $\H_\k(\lambda,d)=G_\k\cdot\X_\k(\lambda,d)$ therefore meets $\cl{\H_\k(\lambda',d')}$ if and only if $\X_\k(\lambda,d)$ meets $V_\k(w)$ for some $w\in W$. Since $V_\k(w)$ is a sum of $T_\k$-weight spaces, this holds if and only if $V'_\k(w)$ contains an $L^\perp_\k(\lambda)$-semistable vector for some $w\in W$. The same is true over $\C$, so it remains to show that, for each $w\in W$, the space $V'_\k(w)$ contains an $L^\perp_\k(\lambda)$-semistable vector if and only if $V'_\C(w)$ contains an $L^\perp_\C(\lambda)$-semistable vector.

Suppose that $V'_\k(w)$ contains an $L^\perp_\k(\lambda)$-semistable vector $v$. By Seshadri's theorem, $F(v)\neq0$ for some homogeneous $L^\perp_\Z(\lambda)$-invariant $F\in S(V_\Z(\lambda,d)^*)$ of positive degree. The restriction of $F$ to $V'_\Z(w)$ is a polynomial with integer coefficients which does not vanish at $v$. Hence this polynomial is nonzero, and $F$ does not vanish on $V'_\C(w)$. Since $F$ is $L^\perp_\C(\lambda)$-invariant, $V'_\C(w)$ contains an $L^\perp_\C(\lambda)$-semistable vector.

For the converse, suppose that $V'_\C(w)$ contains an $L^\perp_\C(\lambda)$-semistable vector. We first describe the unstable vectors in $V'_\k(w)$. The elements $\nu\in Y$ with $(\nu,\lambda)=0$ are the cocharacters of a maximal torus of $L^\perp_\k(\lambda)$. For such $\nu$, let $N_{\nu,\Z}$ be the sum of the weight spaces $V_{\Z,\mu}$ with $\langle\mu,\lambda\rangle=d$ and $\langle\mu,\nu\rangle>0$. By the Hilbert--Mumford theorem, each $L^\perp_\k(\lambda)$-unstable vector $v\in V'_\k(w)$ lies in $gN_{\nu,\k}$ for some such $\nu$ and some $g\in L^\perp_\k(\lambda)$. The spaces $V'_\k(w)$ and $N_{\nu,\k}$ are stable under the parabolic subgroups $L_\k(\lambda)\cap P_\k(w\lambda')$ and $L_\k(\lambda)\cap P_\k(\nu)$ of $L_\k(\lambda)$. Let $B'_\k$ be a Borel subgroup of $L_\k(\lambda)\cap P_\k(w\lambda')$ which contains $T_\k$, and let $U'_\k$ be the unipotent radical of $B'_\k$. The element $g$ lies in a double coset $B'_\k n_x(L_\k(\lambda)\cap P_\k(\nu))$ with $x$ in the Weyl group of $L_\k(\lambda)$. Since $n_xN_{\nu,\k}=N_{x\nu,\k}$, it follows as before that $v\in B'_\k\cdot(V'_\k(w)\cap N_{x\nu,\k})$. Moreover, $(x\nu,\lambda)=0$ since $x$ fixes $\lambda$.

The spaces $V'_\k(w)\cap N_{\nu,\k}$ are $T_\k$-stable, so every unstable vector in $V'_\k(w)$ lies in one of the sets $U'_\k\cdot(V'_\k(w)\cap N_{\nu,\k})$ with $(\nu,\lambda)=0$. Only finitely many of these sets are distinct. We show that no such set is dense in $V'_\k(w)$.

Let $U'_\C$ be the unipotent subgroup of $L_\C(\lambda)$ with the same roots as $U'_\k$. Since $U'_\C\subseteq L^\perp_\C(\lambda)$, the set $U'_\C\cdot(V'_\C(w)\cap N_{\nu,\C})$ consists of unstable vectors. The unstable vectors form a closed subset of $V_\C(\lambda,d)$ which does not contain $V'_\C(w)$, so $U'_\C\cdot(V'_\C(w)\cap N_{\nu,\C})$ is not dense in $V'_\C(w)$. By Lemma~\ref{lem:dominant}, the set $U'_\k\cdot(V'_\k(w)\cap N_{\nu,\k})$ is not dense in $V'_\k(w)$.

Since $V'_\k(w)$ is irreducible, it is not the union of these finitely many sets. Hence $V'_\k(w)$ contains an $L^\perp_\k(\lambda)$-semistable vector.
\end{proof}

\subsection{Nullcones of excellent modules}\label{sec:excellent}

Recall that an admissible $G_\Z$-module $V_\Z$ is excellent if every Hesselink stratum of $\NN(V_\C)$ is a single $G_\C$-orbit. The Lie algebras of split reductive groups and their duals are excellent. For the Lie algebras this follows from the Dynkin--Kostant theory and an observation of Kraft, recorded in \cite[(11.3) and~(11.6)]{Hes78} and \cite[Theorem~5.1(i)]{CP13}, that the cocharacters coming from Dynkin gradings are optimal in the sense of the Kempf--Rousseau theory. The duals are excellent since $\g_\C^*\cong\g_\C$ as $G_\C$-modules.

\begin{corollary}\label{cor:closure-union}
Let $V_\Z$ be an excellent $G_\Z$-module and let $(\lambda,d)\in\Lambda(V_\Z)$. Then $\cl{\H_\k(\lambda,d)}$ is the union of $\{0\}$ and the strata $\H_\k(\lambda',d')$ with $\OO_\C(\lambda',d')\subseteq\cl{\OO_\C(\lambda,d)}$.
\end{corollary}

\begin{proof}
The closure $\cl{\H_\k(\lambda,d)}=G_\k\cdot V_\k(\lambda,\geq d)$ contains $0$. If $\OO_\C(\lambda',d')\subseteq\cl{\OO_\C(\lambda,d)}$, then Theorem~\ref{thm:strata} gives $\H_\k(\lambda',d')\subseteq\cl{\H_\k(\lambda,d)}$. Conversely, if $\H_\k(\lambda',d')$ meets $\cl{\H_\k(\lambda,d)}$, then the same theorem shows that the orbit $\OO_\C(\lambda',d')$ meets the $G_\C$-stable set $\cl{\OO_\C(\lambda,d)}$, and therefore lies in it. The result now follows from \eqref{eq:strata}.
\end{proof}

\begin{corollary}\label{cor:posets}
Let $V_\Z$ be an excellent $G_\Z$-module. If every Hesselink stratum of $\NN(V_\k)$ is a single orbit, then the posets $\NN(V_\C)/G_\C$ and $\NN(V_\k)/G_\k$ are isomorphic.
\end{corollary}

\begin{proof}
By \eqref{eq:strata}, the nonzero orbits in $\NN(V_\C)$ and in $\NN(V_\k)$ are the strata $\H_\C(\lambda,d)$ and $\H_\k(\lambda,d)$ with $(\lambda,d)\in\Lambda(V_\Z)$. Since $\OO\leq\OO'$ if and only if $\cl{\OO}\subseteq\cl{\OO'}$, Theorem~\ref{thm:strata} shows that $\H_\k(\lambda,d)\leq\H_\k(\lambda',d')$ if and only if $\H_\C(\lambda,d)\leq\H_\C(\lambda',d')$. The zero orbit is the least element of both posets.
\end{proof}

We now apply this corollary to the Lie algebra $\g_\Z$.

\begin{corollary}\label{cor:single-orbits}
Suppose that $\Phi$ is irreducible, and that either $p$ is good for $\Phi$ or $(\Phi,p)$ is one of $(G_2,2)$, $(E_6,2)$, $(E_6,3)$, $(F_4,3)$, $(E_7,3)$ and $(E_8,5)$. Then each Hesselink stratum of $\NN(\g_\k)$ is a single $G_\k$-orbit, and the posets $\NN(\g_\C)/G_\C$ and $\NN(\g_\k)/G_\k$ are isomorphic.
\end{corollary}

\begin{proof}
Since $\g_\Z$ is excellent, the second assertion follows from the first by Corollary~\ref{cor:posets}. If $p$ is good for $\Phi$, then the first assertion holds by \cite[Section~2]{Pre03}.

In the remaining cases we count orbits. The nullcones $\NN(\g_\k)$ and $\NN(\g_\C)$ have the same number of orbits by \cite[Tables~22.1.1--22.1.5]{LS12} and \cite[Proposition~2.7(a)]{Jan04}. By \eqref{eq:strata}, the nonzero orbits in $\NN(\g_\C)$ and the Hesselink strata of $\NN(\g_\k)$ are both indexed by $\Lambda(\g_\Z)$. Thus $\NN(\g_\k)$ has as many nonzero orbits as Hesselink strata, and each stratum is a single orbit.
\end{proof}

\begin{remark}
For good $p$ in the classical types, the isomorphism of posets in Corollary~\ref{cor:single-orbits} also follows from the description of nilpotent orbit closures by Gerstenhaber in \cite{Ger61a,Ger61b} and Hesselink in \cite[Theorem~3.10]{Hes76}. For good $p$ in the exceptional types other than $G_2$, it can also be deduced from the results of Shoji \cite{Sho74} and Mizuno \cite{Miz77,Miz80} on unipotent classes and Springer's homeomorphism \cite[III,~3.12]{SS70}. When $p$ is bad, a Springer isomorphism need not exist. For example, for $(E_8,2)$ there are $74$ unipotent classes and $76$ nilpotent orbits by \cite[Table~22.1.1]{LS12}.
\end{remark}

The point counts of the strata in the proof of \cite[Theorem~6.2]{CP13} extend to their closures.

\begin{corollary}\label{cor:point-counts}
Let $V_\Z$ be an excellent $G_\Z$-module and let $(\lambda,d)\in\Lambda(V_\Z)$. There exists a polynomial $f\in\Z[t]$ such that, whenever $\k$ is an algebraic closure of $\mathbb F_p$ and $q$ is a power of $p$, the set $\cl{\H_\k(\lambda,d)}\cap V_{\mathbb F_q}$ has $f(q)$ elements.
\end{corollary}

\begin{proof}
Let $\Lambda'$ be the set of pairs $(\lambda',d')\in\Lambda(V_\Z)$ with $\OO_\C(\lambda',d')\subseteq\cl{\OO_\C(\lambda,d)}$. By the proof of \cite[Theorem~6.2]{CP13}, for each $(\lambda',d')\in\Lambda'$ there exists a polynomial $f_{\lambda',d'}\in\Z[t]$, which does not depend on $p$, such that $\H_\k(\lambda',d')\cap V_{\mathbb F_q}$ has $f_{\lambda',d'}(q)$ elements. Since $\Lambda'$ does not depend on $p$ either, it follows from Corollary~\ref{cor:closure-union} that the polynomial $f=1+\sum_{(\lambda',d')\in\Lambda'}f_{\lambda',d'}$ has the required property.
\end{proof}

\subsection{Vinberg modules and $\mu_p$-gradings}\label{sec:gradings}
In the introduction we apply Theorem~\ref{thm:pieces}\ref{pieces:modules} to the Vinberg modules and to the modules of $\mu_p$-gradings. We now show that these are base changes of excellent modules. We then study the module of a $\mu_2$-grading in type $E_8$, and show that its nullcone contains infinitely many orbits but not every nilpotent element of the module.

Let $G_\Z$ be simple, let $n\geq2$ be an integer and let $\eta$ be a homomorphism from the root lattice $\Z\Phi$ to $\Z$. The roots $\beta$ with $\eta(\beta)\in n\Z$ form a closed symmetric subset $\Phi_0$ of $\Phi$. Let $G_{0,\Z}$ be the split reductive subgroup scheme of $G_\Z$ with maximal torus $T_\Z$ and root system $\Phi_0$ constructed in \cite[II.1.7]{Jan03}, and let $V_\Z$ be the sum of the root spaces $\g_{\Z,\beta}$ with $\eta(\beta)\equiv1\pmod n$. If $\eta(\beta)\equiv1\pmod n$, then $\eta(\beta+m\gamma)\equiv1\pmod n$ for all $\gamma\in\Phi_0$ and $m\geq1$. In particular, $\beta+m\gamma$ is not zero, and if it is a root, then $\g_{\Z,\beta+m\gamma}$ lies in $V_\Z$. Hence the divided powers $X_{\gamma,m}$ preserve $V_\Z$, and $V_\Z$ is an admissible $G_{0,\Z}$-module.

Suppose that $p\nmid n$, let $\zeta\in\k$ be a primitive $n$th root of unity, and choose $s\in T_\k$ with $\beta(s)=\zeta^{\eta(\beta)}$ for every $\beta\in\Phi$, which is possible since $\k^\times$ is divisible. Then $V_\k$ is the $\zeta$-eigenspace of $\Ad(s)$, and $G_{0,\Z}(\k)$ is the identity component of $C_{G_\k}(s)$. Now let $\Ad(g)$ be an inner semisimple automorphism of $\g_\k$ of order $n$. We may assume that $g$ is semisimple and lies in $T_\k$. Then $\beta\mapsto\beta(g)$ is a homomorphism from $\Z\Phi$ to the group generated by $\zeta$. Since $\Z\Phi$ is free, this homomorphism has the form $\beta\mapsto\zeta^{\eta(\beta)}$, and we may choose $s=g$. Thus every inner semisimple automorphism of $\g_\k$ of order $n$ arises in this way, up to conjugation. Suppose now that $\k=\C$ and $\zeta=e^{2\pi i/n}$. If $\Ad(s)$ has order $n$, then $V_\C$ is the Vinberg module of $\Ad(s)$ (see \cite{KR71} for involutions and \cite{Vin76} in general), and otherwise $V_\C=0$. For $G_{0,\Z}$, which has the same maximal torus $T_\Z$, we keep the inner product $(\ ,\ )$ of Section~\ref{sec:prelims}. Vinberg modules are excellent for this inner product by \cite[Section~2]{GVY12}, so $V_\Z$ is excellent.

If instead $n=p$ and $\eta(\beta)=\langle\beta,\nu\rangle$ for some $\nu\in Y$ and every $\beta\in\Phi$, then $V_\k$ is the degree-one part of the grading of $\g_\k$ given by the subgroup scheme $\nu(\mu_p)$ of $T_\k$. Equivalently, $V_\k$ is the eigenspace of $\operatorname{ad}t$ with eigenvalue $1$, where $t=(d\nu)(1)$ is toral, that is, $t^{[p]}=t$. Every toral element of $\Lie(T_\k)$ is of this form. By \cite[Proposition~11.8]{Bor91} and the conjugacy of maximal tori, every semisimple element of $\g_\k$, and in particular every toral element, is conjugate to an element of $\Lie(T_\k)$.

\looseness=-1 Now let $G_\Z$ be simple of type $E_8$ and let $p=2$. Since the simple roots form a basis of $X$, there exists a cocharacter $\nu\in Y$ such that $\langle\alpha_i,\nu\rangle=1$ for every $i$, so that $\langle\beta,\nu\rangle$ is the height of $\beta$. With $n=2$ and $\eta(\beta)=\langle\beta,\nu\rangle$, the construction above gives the grading of $\g_\k$ by the parity of the height of the roots, which is the grading given by the subgroup scheme $\nu(\mu_2)$ of $T_\k$. We write $G_0=G_{0,\Z}(\k)$ and $V=V_\k$. Thus $G_0$ is generated by $T_\k$ and the root subgroups at the roots of even height, and $V$ is the sum of the root spaces of $\g_\k$ at the roots of odd height. The simple reflections at nodes $1,4,3,6,5,4,2,8,7,6,5,4,3,1$, applied in that order, carry this grading to the grading by the parity of the coefficient at $\alpha_1$. That grading is described in \cite[Appendix, Section~A.2]{GG17}: its degree-zero part is the Lie algebra of a half-spin group $\mathrm{HSpin}_{16}$, and its degree-one part is the half-spin module of dimension $128$.

Let $e=\sum_{i=1}^8e_{\alpha_i}\in V$, and let $U_0$ be the subgroup of $G_0$ generated by the root subgroups at the positive roots of even height.

\begin{proposition}\label{prop:half-spin}
Let $G_\Z$ be simple of type $E_8$, let $p=2$, and let $G_0$ and $V$ be as above. Then $\NN(V)$ contains infinitely many $G_0$-orbits.
\end{proposition}

\begin{proof}
Let $S$ be the set of the elements $e+y$ with $y$ in the sum of the root spaces at the roots of odd height at least $3$. This set is stable under $U_0$. If $x\in S$, then the coordinates of $\Ad(\nu(t))x$ are polynomials in $t\in\k^\times$ with value $0$ at $t=0$, since $\langle\gamma,\nu\rangle>0$ for every positive root $\gamma$. Hence $S\subseteq\NN(V)$.

We first show that elements of $S$ in the same $G_0$-orbit lie in the same $U_0$-orbit. The group $B_0=T_\k U_0$ is a Borel subgroup of $G_0$ with unipotent radical $U_0$. Let $x,x'\in S$, and suppose that $\Ad(h)x=x'$ with $h\in G_0$. The element $h$ lies in a Bruhat cell of $G_0$, so $h=bn_wb'$ with $b,b'\in B_0$ and $w$ in the Weyl group of $G_0$. The elements $\Ad(b')x$ and $\Ad(b^{-1})x'$ are combinations of positive root vectors with nonzero coefficient at every simple root, since $T_\k$ scales these coefficients and the root elements in $U_0$ add only terms of greater height. Now $\Ad(n_w)$ maps $\Ad(b')x$ to $\Ad(b^{-1})x'$ and sends each $e_\gamma$ to a multiple of $e_{w\gamma}$, so $w\alpha_i$ is positive for every $i$. Hence $w=1$ and $h\in B_0$. Write $h=h_0u$ with $h_0\in T_\k$ and $u\in U_0$. Since $u$ does not change the coefficients at the simple roots, $\alpha_i(h_0)=1$ for every $i$. Thus $h_0=1$ and $h\in U_0$.

It remains to show that $S$ contains infinitely many $U_0$-orbits. For $x\in S$, let $c(x)$ be the sum of the coefficients of $x$ at the three roots $\alpha_2+\alpha_3+\alpha_4$, $\alpha_2+\alpha_4+\alpha_5$ and $\alpha_3+\alpha_4+\alpha_5$. We show that $c$ is constant on the $U_0$-orbits in $S$. Let $\gamma$ be a positive root of even height and let $s\in\k$. Since $\Phi$ is simply laced, $\Ad(x_\gamma(s))e_\delta=e_\delta+s[e_\gamma,e_\delta]$ for every positive root $\delta$. If $\gamma+\delta$ is a root, then $[e_\gamma,e_\delta]=e_{\gamma+\delta}$, since the coefficient is $\pm1$ and $p=2$. The three roots have height $3$, so $x_\gamma(s)$ can change $c(x)$ only if $\gamma=\alpha_i+\alpha_4$ for some $i\in\{2,3,5\}$. In that case $\gamma+\alpha_j$ is one of the three roots for the two elements $j\neq i$ of $\{2,3,5\}$, and the coefficients of $x$ at the simple roots are $1$. Thus $c(x)$ changes by $2s=0$.

For $a\in\k$ we have $c(e+ae_{\alpha_2+\alpha_3+\alpha_4})=a$. Hence $S$ contains infinitely many $U_0$-orbits, and $\NN(V)$ contains infinitely many $G_0$-orbits.
\end{proof}

Kostant and Rallis \cite{KR71} and Vinberg \cite{Vin76} proved that an element of a Vinberg module is unstable for the degree-zero group if and only if it is nilpotent. This remains true in characteristic $p$, by \cite[Lemma~2.11]{Lev09}, when the grading comes from an automorphism of order prime to $p$. Related results on optimal cocharacters of nilpotent elements of $\Lie(K)$, where $K$ is a regular subgroup or the centraliser of a linearly reductive group, are in \cite[Proposition~3.5]{PS18} and \cite[Theorem~1.2]{FR08}. The next proposition shows that the `if' part fails for $V$.

\begin{proposition}\label{prop:regular-nilpotent}
Let $G_0$ and $V$ be as in Proposition~\ref{prop:half-spin}. Every irreducible component of $\NN(\g_\k)\cap V$ has dimension $124$, and $\NN(V)$ has dimension at most $120$. In particular, the $G_0$-semistable elements are dense in $\NN(\g_\k)\cap V$.
\end{proposition}

\begin{proof}
We first use characteristic polynomials to show that each irreducible component of $\NN(\g_\k)\cap V$ has dimension at least $124$. For $x\in\g_\k$ let $\chi(x)$ be the characteristic polynomial of $\operatorname{ad}x$, in a variable $t$. The semisimple part $x_s$ of $x$ is $G_\k$-conjugate to an element $h$ of $\Lie(T_\k)$. Hence
$$
\chi(x)=\chi(x_s)=t^8\prod_{\gamma\in\Phi}\bigl(t-\gamma(h)\bigr),
$$
where $\gamma(h)$ is the eigenvalue of $\operatorname{ad}h$ on $e_\gamma$. The simple roots form a basis of $X$, so $h=0$ if $\gamma(h)=0$ for every root $\gamma$. It follows that $x$ is nilpotent if and only if $\chi(x)=t^{248}$.

Since $\chi(x)$ is a monic polynomial in $t$ of degree $248$, we have a natural $G_\k$-equivariant morphism from $\g_\k$ to the affine space $\mathbb A_\k^{248}$, which will also be denoted by $\chi$. We show that the closure of $\chi(V)$ has dimension at most $4$. By \cite[Appendix, Section~A.3]{GG17}, there exist pairwise orthogonal roots $\gamma_1,\dots,\gamma_8$ of odd height such that the elements $h_{\gamma_i}$ span a four-dimensional subspace $\mathfrak t_0$ of $\Lie(T_\k)$. Let $\mathfrak r$ be the subspace of $V$ spanned by the root vectors $e_{\gamma_i}$ and $e_{-\gamma_i}$ for $1\leq i\leq8$. The set $G_0\cdot\mathfrak r$ is dense in $V$ by \cite[Appendix, Section~A.4]{GG17}, and $\chi$ is constant on $G_0$-orbits, so $\chi(\mathfrak r)$ is dense in $\chi(V)$.

Let $x=\sum_{i=1}^8(a_ie_{\gamma_i}+b_ie_{-\gamma_i})$ be an element of $\mathfrak r$. We find $h\in\mathfrak t_0$ such that $\chi(x)=\chi(h)$. Since $p=2$, we have $(y+z)^{[2]}=y^{[2]}+z^{[2]}+[y,z]$ for all $y,z\in\g_\k$. In type $E_8$ the sum and the difference of two orthogonal roots are not roots, and $e_\gamma^{[2]}=0$ for every root $\gamma$, so $x^{[2]}=\sum_{i=1}^8a_ib_ih_{\gamma_i}$. Let $h=\sum_{i=1}^8c_ih_{\gamma_i}$, where $c_i\in\k$ is the square root of $a_ib_i$. Then $h\in\mathfrak t_0$, and $h^{[2]}=x^{[2]}$ because $h_{\gamma_i}^{[2]}=h_{\gamma_i}$ for every $i$. Therefore $(\operatorname{ad}x)^2=(\operatorname{ad}h)^2$. Square roots in $\k$ are unique, so $\operatorname{ad}x$ and $\operatorname{ad}h$ have the same eigenvalues with the same multiplicities, and $\chi(x)=\chi(h)$. This shows that $\chi(\mathfrak r)\subseteq\chi(\mathfrak t_0)$, and so the closure of $\chi(V)$ has dimension at most $4$.

The nilpotent elements of $\g_\k$ which lie in $V$ are the elements $x\in V$ with $\chi(x)=t^{248}$. They form a fibre of the restriction of $\chi$ to $V$, so each irreducible component of $\NN(\g_\k)\cap V$ has dimension at least $128-4=124$.

We now show that each irreducible component of $\NN(\g_\k)\cap V$ has dimension at most $124$. Number the roots $\gamma_i$ so that the elements $h_{\gamma_i}$ with $1\leq i\leq4$ form a basis of $\mathfrak t_0$, and let $\mathfrak r_0$ be the span of the elements $e_{\gamma_i}+e_{-\gamma_i}$ with $1\leq i\leq4$. If $x=\sum_{i=1}^4a_i(e_{\gamma_i}+e_{-\gamma_i})$ is nilpotent, then $x^{[2]}=\sum_{i=1}^4a_i^2h_{\gamma_i}$ is both nilpotent and semisimple. Hence $x^{[2]}=0$, and therefore $x=0$. Thus $\mathfrak r_0$ meets $\NN(\g_\k)\cap V$ only in $0$. Each irreducible component of $\NN(\g_\k)\cap V$ is closed and stable under scalar multiplication, so it contains $0$. Since this component meets $\mathfrak r_0$ only in $0$, its dimension is at most $128-\dim\mathfrak r_0=124$.

Finally, we show that $\NN(V)$ has dimension at most $120$. By \eqref{eq:strata} applied to $G_0$ and $V$, every element of $\NN(V)$ is $G_0$-conjugate to an element of $V(\lambda,\geq1)$ for some cocharacter $\lambda$ of $T_\k$. There are finitely many such subspaces. For each root $\gamma$, such a subspace contains at most one of the root spaces at $\gamma$ and $-\gamma$, so it has dimension at most $64$. It is also stable under a Borel subgroup $B'$ of $G_0$, and $\dim G_0/B'=56$ since $G_0$ has type $D_8$. Hence $\dim G_0\cdot V(\lambda,\geq1)\leq56+64=120$, and so $\dim\NN(V)\leq120$. The closed set $\NN(V)$ therefore contains no irreducible component of $\NN(\g_\k)\cap V$. The $G_0$-semistable elements of $V$ are those outside $\NN(V)$, so they are dense in $\NN(\g_\k)\cap V$.
\end{proof}

\needspace{3\baselineskip}
\subsection{MS-pieces and Hesselink strata}\label{sec:pieces}

We first define the unipotent Hesselink strata and the unipotent MS-pieces, and then prove Theorem~\ref{thm:pieces}.

Let $\mathfrak D$ be the set of weighted Dynkin diagrams of the nilpotent orbits of $\g_\C$. For $\Delta\in\mathfrak D$, let $\tau_\Delta$ be the dominant cocharacter in the coroot lattice whose value $\langle\alpha,\tau_\Delta\rangle$ at each simple root $\alpha$ is the label of the corresponding node. For nonzero $\Delta$, write $\tau_\Delta=m\lambda$ with $\lambda$ primitive. Since $\g_\C(\tau_\Delta,2)$ is nonzero, the integer $m$ divides $2$. Write $\H_\k(\Delta)$ for the stratum $\H_\k(\lambda,2/m)$ of $\NN(\g_\k)$, and let $\H_\k(0)=\{0\}$. By \cite[Theorems~5.1 and~6.1]{CP13}, every stratum of $\NN(\g_\k)$ is one of the sets $\H_\k(\Delta)$. The closure of $\H_\k(\Delta)$ is $G_\k\cdot\g_\k(\tau_\Delta,\geq2)$, and $\H_\C(\Delta)$ is a single orbit, since $\g_\Z$ is excellent.

For $\lambda\in Y^+$ and $j>0$, let $U_{\lambda,\geq j,\Z}$ be the subgroup scheme generated by the root subgroups at the roots of $\lambda$-degree at least $j$, and let $U_{\lambda,\geq j,\k}$ be its group of $\k$-points. By \cite[II.1.7(1)]{Jan03}, every element of $U_{\lambda,\geq j,\k}$ can be written uniquely as a product $\prod_\alpha x_\alpha(t_\alpha)$ over these roots in a fixed order. We call the $t_\alpha$ its \emph{root coordinates}. When $\lambda=\tau_\Delta$ we write $U_{\Delta,\geq j,\Z}$ and $U_{\Delta,\geq j,\k}$ for these groups.

The unipotent Hesselink strata of $G_\k$ are the strata of its unipotent variety $\mathcal{U}(G_\k)$ under conjugation, defined as in \cite[2.7]{CP13} for the norm given by $(\ ,\ )$. They partition $\mathcal{U}(G_\k)$, and they are indexed by $\mathfrak{D}$ through the optimal cocharacters in the proof of \cite[Theorem~5.2(i)]{CP13}. We write $\H^{\mathrm u}_\k(\Delta)$ for the stratum indexed by $\Delta$. By \cite[Theorem~3.6 and Remark~3.6]{CP13}, for $\Delta\neq0$ the stratum $\H^{\mathrm u}_\k(\Delta)$ is the set of conjugates of the elements of $U_{\Delta,\geq2,\k}$ whose images under
$$
\pi_\Delta\colon U_{\Delta,\geq2,\k}\longrightarrow U_{\Delta,\geq2,\k}/U_{\Delta,\geq3,\k}\cong\g_\k(\tau_\Delta,2)
$$
are $L^\perp_\k(\tau_\Delta)$-semistable. Here the isomorphism of $L_\k(\tau_\Delta)$-modules sends the image of $x_\alpha(t)$ to $te_\alpha$ for each root $\alpha$ of $\tau_\Delta$-degree $2$.

The set $U_{\Delta,\geq2,\k}$ is closed and $P_\k(\tau_\Delta)$-stable, and $G_\k/P_\k(\tau_\Delta)$ is projective, so the set of its $G_\k$-conjugates is closed. The semistable set is a nonempty open subset of $\g_\k(\tau_\Delta,2)$, so its inverse image under $\pi_\Delta$ is dense in $U_{\Delta,\geq2,\k}$, and therefore
$$
\cl{\H^{\mathrm u}_\k(\Delta)}=G_\k\cdot U_{\Delta,\geq2,\k}.
$$
For $\Delta=0$, the stratum and its closure are both $\{1\}$. Following \cite[1.3]{CP13}, the \emph{unipotent MS-piece} associated with $\Delta\in\mathfrak{D}$ is
$$
\mathrm{MS}(G_\k,\Delta)=\cl{\H^{\mathrm u}_\k(\Delta)}\setminus\bigcup_{\cl{\H^{\mathrm u}_\k(\Gamma)}\subsetneq\cl{\H^{\mathrm u}_\k(\Delta)}}\cl{\H^{\mathrm u}_\k(\Gamma)}.
$$
By Theorem~\ref{thm:strata}, the MS-pieces of $\NN(\g_\k)$ are given by the same formula with $\H_\k$ in place of $\H^{\mathrm u}_\k$, as in \cite[7.1]{CP13}.

If $\k$ has characteristic $0$, then the exponential map is a $G_\k$-equivariant isomorphism from $\NN(\g_\k)$ onto $\mathcal{U}(G_\k)$, and it maps $\g_\k(\tau_\Delta,\geq2)$ onto $U_{\Delta,\geq2,\k}$. Hence it maps $\cl{\H_\k(\Delta)}$ onto $\cl{\H^{\mathrm u}_\k(\Delta)}$, and the closures of the unipotent strata of $G_\k$ are ordered by inclusion in the same way as those of the strata of $\NN(\g_\k)$.

\begin{proof}[Proof of Theorem~\ref{thm:pieces}]
For part~\ref{pieces:modules}, let $V_\Z$ be excellent and let $(\lambda,d)\in\Lambda(V_\Z)$. By Corollary~\ref{cor:closure-union}, the set which is removed from $\cl{\H_\k(\lambda,d)}$ in \eqref{eq:ms-piece} is the union of $\{0\}$ and the strata $\H_\k(\lambda',d')$ with $\cl{\OO_\C(\lambda',d')}\subsetneq\cl{\OO_\C(\lambda,d)}$. Distinct orbits have distinct closures, so $\H_\k(\lambda,d)$ is the only other stratum contained in $\cl{\H_\k(\lambda,d)}$. Since the strata are disjoint, it follows that $\mathrm{MS}_\k(\lambda,d)=\H_\k(\lambda,d)$. The last assertion of part~\ref{pieces:modules} now follows from \eqref{eq:strata}.

For part~\ref{pieces:unipotent}, let $\Delta,\Gamma\in\mathfrak{D}$. We first show that if $\H^{\mathrm u}_\k(\Delta)$ meets $\cl{\H^{\mathrm u}_\k(\Gamma)}$, then $\cl{\H^{\mathrm u}_\C(\Delta)}\subseteq\cl{\H^{\mathrm u}_\C(\Gamma)}$. This is clear if $\Delta=0$, so suppose that $\Delta\neq0$. Then $\Gamma\neq0$, since $\cl{\H^{\mathrm u}_\k(0)}=\{1\}$. By the commutator formula, the unipotent radical of $P_\k(\tau_\Delta)$ acts trivially by conjugation on $U_{\Delta,\geq2,\k}/U_{\Delta,\geq3,\k}$, and $L_\k(\tau_\Delta)$ normalises $L_\k^\perp(\tau_\Delta)$. Hence the inverse image of the semistable set is $P_\k(\tau_\Delta)$-stable. Since $U_{\Gamma,\geq2,\k}$ is $P_\k(\tau_\Gamma)$-stable and $G_\k$ is the union of the double cosets $P_\k(\tau_\Delta)n_wP_\k(\tau_\Gamma)$, there exist $w\in W$ and $u\in U_{\Delta,\geq2,\k}\cap n_wU_{\Gamma,\geq2,\k}n_w^{-1}$ such that $\pi_\Delta(u)$ is semistable.

By \cite[Lemma~17]{Ste67}, we can write $u$ uniquely as a product of root elements at the roots of $n_wU_{\Gamma,\geq2,\k}n_w^{-1}$, with the factors at negative roots first. Since $u$ lies in $U_\k$, these factors are trivial, and by uniqueness only the roots common to the two subgroups occur. Thus $\pi_\Delta(u)$ lies in $\g_\k(\tau_\Delta,2)\cap\Ad(n_w)\g_\k(\tau_\Gamma,\geq2)$. Since $\pi_\Delta(u)$ is semistable, it lies in $\H_\k(\Delta)$, and it also lies in $\cl{\H_\k(\Gamma)}$. Theorem~\ref{thm:strata} shows that $\H_\C(\Delta)$ meets $\cl{\H_\C(\Gamma)}$. Since $\H_\C(\Delta)$ is a single orbit, its closure lies in $\cl{\H_\C(\Gamma)}$. Applying the exponential map, we obtain $\cl{\H^{\mathrm u}_\C(\Delta)}\subseteq\cl{\H^{\mathrm u}_\C(\Gamma)}$.

Conversely, suppose that $\cl{\H^{\mathrm u}_\C(\Delta)}\subseteq\cl{\H^{\mathrm u}_\C(\Gamma)}$. By Theorem~\ref{thm:strata} and the exponential map, the same inclusion holds over every algebraically closed field of characteristic $0$, so we may assume that $p>0$. We show that each $u\in U_{\Delta,\geq2,\bar{\mathbb F}_p}$ is conjugate to an element of $U_{\Gamma,\geq2,\bar{\mathbb F}_p}$. Lifting the root coordinates of $u$ to $\bar\Z$ gives $\tilde u\in U_{\Delta,\geq2,\Z}(\bar\Z)$. The inclusion over $\bar{\mathbb Q}$ shows that $\tilde u=gu'g^{-1}$ for some $g\in G_{\bar{\mathbb Q}}$ and $u'\in U_{\Gamma,\geq2,\bar{\mathbb Q}}$. Let $K$ be a finite extension of $\mathbb Q$ in $\bar{\mathbb Q}$ over which $g$, $\tilde u$ and $u'$ are defined, and write $g=g_0b$ as in Lemma~\ref{lem:iwasawa}. Then $y=bu'b^{-1}$ lies in $U_{\Gamma,\geq2,\Z}(K)$, since $B_\Z(K)$ normalises it. Also $y=g_0^{-1}\tilde ug_0$ is a product of root elements with coefficients in $A_K$, so $\Ad(y)$ stabilises $\g_{A_K}$. By \cite[Lemma~49(b)]{Ste67}, applied to the lattice $\g_\Z$ as in the proof of Lemma~\ref{lem:iwasawa}, the root coordinates of $y$ lie in $A_K$. Since $\tilde u=g_0yg_0^{-1}$ holds in $G_\Z(A_K)$, reducing modulo the maximal ideal of $A_K$ shows that $u$ is conjugate to an element of $U_{\Gamma,\geq2,\bar{\mathbb F}_p}$. Since $U_{\Delta,\geq2,\bar{\mathbb F}_p}$ is dense in $U_{\Delta,\geq2,\k}$, it follows that $\cl{\H^{\mathrm u}_\k(\Delta)}\subseteq\cl{\H^{\mathrm u}_\k(\Gamma)}$.

Hence $\H^{\mathrm u}_\k(\Delta)$ meets $\cl{\H^{\mathrm u}_\k(\Gamma)}$ if and only if $\cl{\H^{\mathrm u}_\k(\Delta)}\subseteq\cl{\H^{\mathrm u}_\k(\Gamma)}$, and this holds if and only if $\cl{\H^{\mathrm u}_\C(\Delta)}\subseteq\cl{\H^{\mathrm u}_\C(\Gamma)}$. This proves the second assertion of part~\ref{pieces:unipotent}. It remains to prove the first assertion. The strata $\H_\C(\Delta)$ are distinct orbits, so their closures are distinct. By the exponential map and the second assertion, distinct unipotent strata over $\k$ therefore have distinct closures. Since the strata partition $\mathcal{U}(G_\k)$, the first equivalence shows that $\cl{\H^{\mathrm u}_\k(\Gamma)}$ is the union of $\H^{\mathrm u}_\k(\Gamma)$ and the stratum closures properly contained in it, and that $\H^{\mathrm u}_\k(\Gamma)$ meets none of these. Hence $\mathrm{MS}(G_\k,\Gamma)=\H^{\mathrm u}_\k(\Gamma)$.
\end{proof}

\begin{remark}\label{rem:clarke-premet}
The case-free argument for property $\mathfrak{P}_3$ in \cite{CP13} uses \cite[Proposition~2.7]{CP13}, which says that each Hesselink stratum is its closure minus the stratum closures properly contained in it. Lemaire pointed out to the first author that this is not true in general (see \cite[Section~3.5, \S4]{Lem26}). The results of \cite{CP13} which we use do not depend on this proposition.

To see that the proposition can fail, let a two-dimensional torus act on $\k^3$ with weights $(1,0)$, $(0,1)$ and $(1,-1)$, and use the Euclidean norm on its cocharacters. The optimal cocharacter of the vector $(1,1,0)$ is $(1,1)$, since the function $\min(a,b)/(a^2+b^2)^{1/2}$ on cocharacters $(a,b)$ with positive coordinates is maximal at $a=b$. Hence the stratum of $(1,1,0)$ consists of the vectors in the $xy$-plane with both coordinates nonzero. The optimal cocharacter of $(1,0,0)$ is $(1,0)$, and the closure of its stratum is the $xz$-plane. The only nonzero stratum closure properly contained in the $xy$-plane is the $y$-axis. If this axis is removed from the $xy$-plane, then $(1,0,0)$ remains, although it does not lie in the stratum of $(1,1,0)$.
\end{remark}

\subsection{Historical remarks}\label{sec:history}
Lusztig introduced the unipotent MS-pieces in \cite{Lus97}, to unify earlier results of Mizuno and Spaltenstein on unipotent classes in positive characteristic, especially for bad primes. Property $\mathfrak{P}_3$ is clear when every Hesselink stratum is a single orbit. In bad characteristic the strata need not be single orbits, and it is difficult to describe the $L_\k^\perp(\tau_\Delta)$-semistable vectors in $\g_\k(\tau_\Delta,2)$ explicitly, since this requires information on the invariants of $L_\k^\perp(\tau_\Delta)$ in $S(\g_\k(\tau_\Delta,2)^*)$. By \cite[Proposition~III.5.4]{Spa82} and \cite[Section~4]{Xue12}, the property holds for all classical groups and their Lie algebras in characteristic $2$.
For $\NN(\g_\k)$ with $(\Phi,p)=(F_4,2)$ it can be deduced from the Hasse diagram in \cite[Table~2]{Spa84}, and with $(\Phi,p)=(G_2,3)$ it follows from the results of Stuhler in \cite{Stu71} and from the closure order in \cite[p.~643]{Hes19}.

After \cite{Lus05}, Lusztig changed the definition of the pieces. The new pieces, now called Lusztig--Xue pieces, were studied by Lusztig and Xue in a series of papers (see \cite{Xue14}, \cite[Section~1]{Pre25} and the references there). These papers do not treat the MS-pieces in type $E$. The Lusztig--Xue pieces of $\NN(\g_\k)$ coincide with the Hesselink strata by \cite[Theorem~1.1]{Pre25}. Outside types $E_7$ and $E_8$ this follows from the work of Lusztig, Xue and Voggesberger \cite{Vog23}, as explained in \cite[Section~1]{Pre25}, and \cite{Pre25} deals with the remaining bad cases $(E_7,2)$, $(E_8,2)$ and $(E_8,3)$. By Theorem~\ref{thm:pieces}\ref{pieces:modules}, the MS-pieces of $\NN(\g_\k)$ are also the Hesselink strata, and hence the Lusztig--Xue pieces.

\endgroup

\section{Nilpotent orbits of exceptional Lie algebras}\label{sec:classes}

In this section we prove Theorem~\ref{thm:orders} for nilpotent orbits. By \cite[Lemma~27]{McN03}, a central isogeny restricts to a homeomorphism of unipotent varieties, and its differential restricts to a homeomorphism of nilpotent varieties. It is therefore enough to prove Theorem~\ref{thm:orders} for simply connected groups.

From now on, $G_\Z$ is simple and simply connected, and we drop the subscript $\k$ from $G_\k$, $T_\k$, $B_\k$, $U_\k$, $\g_\k$, $\g_\k(\lambda,j)$, $P_\k(\lambda)$, $L_\k(\lambda)$, $U_{\lambda,\geq j,\k}$ and $U_{\Delta,\geq j,\k}$, except where we compare $\k$ with $\C$. For $\Delta\in\mathfrak D$ we write $\g(\Delta,j)=\g(\tau_\Delta,j)$, $\g(\Delta,\geq j)=\g(\tau_\Delta,\geq j)$ and $P_\Delta=P(\tau_\Delta)$. For a fixed dominant cocharacter $\tau$ of $T$ we write $P=P(\tau)=QL$, where $L=L(\tau)$ and $Q$ is the unipotent radical of $P$. In Sections~\ref{sec:small-orbits}--\ref{sec:remaining} the pair $(G,p)$ is $(E_7,2)$, $(E_8,2)$ or $(E_8,3)$.

For $G$ of exceptional type we identify a weighted Dynkin diagram with the label of its complex orbit. We use the labels of Liebeck and Seitz in \cite[Tables~22.1.1--22.1.5]{LS12} for nilpotent orbits and unipotent classes. These are the labels of the complex orbits, except that each label $\Delta$ listed in Table~\ref{tab:split} for $(G,p)$ has two nilpotent orbits or two unipotent classes, according to its column. The smaller is labelled $\Delta$ and the larger $(\Delta)_p$.

\begin{table}[!ht]
\centering
\caption{The labels $\Delta$ with two orbits or classes, $\Delta$ and $(\Delta)_p$.}\label{tab:split}
\begin{tabular}{@{}lll@{\hspace{2.5em}}l@{}}
\toprule
Group & $p$ & Nilpotent orbits & Unipotent classes\\
\midrule
$G_2$ & $3$ & $\widetilde A_1$ & $\widetilde A_1$\\
$F_4$ & $2$ & $\widetilde A_1$,\ \ $\widetilde A_2$,\ \ $B_2$,\ \ $\widetilde A_2A_1$,\ \ $C_3(a_1)$,\ \ $C_3$ & $\widetilde A_1$,\ \ $B_2$,\ \ $\widetilde A_2A_1$,\ \ $C_3(a_1)$\\
$E_7$ & $2$ & $A_3A_2$,\ \ $A_6$ & $A_3A_2$\\
$E_8$ & $2$ & $A_3A_2$,\ \ $D_4A_2$,\ \ $A_6$,\ \ $D_5A_2$,\ \ $D_7(a_1)$,\ \ $D_7$ & $A_3A_2$,\ \ $D_4A_2$,\ \ $D_5A_2$,\ \ $D_7(a_1)$\\
$E_8$ & $3$ & $A_7$ & $A_7$\\
\bottomrule
\end{tabular}
\end{table}

For $\Delta,\Gamma\in\mathfrak D$, we write $\Delta\preceq\Gamma$ if the complex orbit with diagram $\Delta$ lies in the closure of the complex orbit with diagram $\Gamma$. We call $\preceq$ the characteristic-zero ordering, and reserve $\leq$ for the closure orderings over $\k$. The characteristic-zero ordering is shown in Appendix~\ref{sec:diagrams}, and for $E_7$ and $E_8$ it is also drawn in \cite[Section~13]{FJLS17}. Beynon and Spaltenstein computed this ordering by machine for $E_7$ and $E_8$ in \cite[pp.~167--173]{BS82}, without using Mizuno's results, and de Graaf, Vinberg and Yakimova computed it for all exceptional types in \cite[Section~1]{GVY12}.

\subsection{Dense orbits in stratum closures}
\label{sec:transfer}

Let $\Delta$ be a weighted Dynkin diagram. We saw in Section~\ref{sec:pieces} that $G_\k\cdot\g_\k(\Delta,\geq2)$ is the closure of $\mathcal H_\k(\Delta)$. It is therefore closed and irreducible, and it consists of nilpotent elements. The group $G_\k$ has finitely many nilpotent orbits by the classification in \cite{LS12}. It follows that $G_\k\cdot\g_\k(\Delta,\geq2)$ has a unique dense orbit, which we denote by $\mathcal O_\Delta$ or $\mathcal O_\Delta(\k)$, so that
\begin{equation}\label{eq:closure}
\cl{\mathcal O_\Delta(\k)}=G_\k\cdot\g_\k(\Delta,\geq2).
\end{equation}
Over $\C$, the orbit with diagram $\Delta$ is dense in $G_\C\cdot\g_\C(\Delta,\geq2)$ by the Dynkin--Kostant theory, so it is $\mathcal O_\Delta(\C)$.

\begin{corollary}\label{cor:dense}
Let $\Delta$ and $\Gamma$ be weighted Dynkin diagrams. Then $\mathcal O_\Delta\leq \mathcal O_\Gamma$ if and only if $\Delta\preceq\Gamma$.
\end{corollary}

\begin{proof}
For nonzero diagrams this follows from Theorem~\ref{thm:strata}, since $\cl{\mathcal O_\Delta(\k)}$ and $\cl{\mathcal O_\Delta(\C)}$ are the closures of the strata $\mathcal H_\k(\Delta)$ and $\mathcal H_\C(\Delta)$. The zero orbit is the least element over both fields.
\end{proof}

\begin{proposition}\label{prop:identify}
Let $G$ be of exceptional type and let $\Delta$ be a weighted Dynkin diagram. If $\Delta$ is a label with two nilpotent orbits (see Table~\ref{tab:split}), then $\mathcal O_\Delta(\k)$ is the orbit labelled $(\Delta)_p$, and the orbit labelled $\Delta$ lies in its closure. Otherwise $\mathcal O_\Delta(\k)$ is the orbit labelled $\Delta$.
\end{proposition}

\begin{proof}
For the zero diagram, \eqref{eq:closure} gives $\mathcal O_0(\k)=\{0\}$. Let $\Delta\ne0$. By \cite[Remark~2.5]{Pre25}, the orbit labelled $\Delta$ meets $\g(\Delta,\geq2)$. If there is only one nilpotent orbit with this label, the same remark shows that it contains an element whose $P_\Delta$-orbit is dense in $\g(\Delta,\geq2)$. If there are two, then the orbit labelled $(\Delta)_p$ contains such an element. The result now follows from \eqref{eq:closure}.
\end{proof}

Since we identify diagrams with labels, we write $\mathcal O_{A_7}$ for the orbit $\mathcal O_\Delta$ when $\Delta$ is the diagram of the complex orbit $A_7$. We also use the label of a nilpotent orbit over $\k$ as a name for the orbit. Thus, if $(G,p)=(E_8,3)$, then $A_7$ is the smaller orbit and $\mathcal O_{A_7}$ is the larger orbit $(A_7)_3$.

Suppose that $(G,p)$ is not one of the cases of Table~\ref{tab:split}. By Proposition~\ref{prop:identify}, every nilpotent orbit is then $\mathcal O_\Delta$ for its label $\Delta$, and Corollary~\ref{cor:dense} gives the closure ordering. This proves Theorem~\ref{thm:orders} for nilpotent orbits in this case.

\subsection{Regular nilpotent elements of Levi subalgebras}\label{sec:converse}

Many of the orbits which we compare below are represented by regular nilpotent elements of Levi subalgebras. A nilpotent element of the Lie algebra of a connected reductive group is called regular if its orbit is dense in the set of nilpotent elements. Fix a maximal torus of such a group and a Borel subgroup containing it. By \cite[6.7(1)]{Jan04}, a linear combination of positive root vectors is a regular nilpotent element if and only if its coefficient at every simple root is nonzero.

For a set $I$ of nodes, let $M_I$ be the standard Levi subgroup on $I$, with root system $\Phi_I$. Then $x_I=\sum_{i\in I}e_{\alpha_i}$ is regular nilpotent in $\Lie(M_I)$. For any root subsystem $R$ of $\Phi$, write $R^+=R\cap\Phi^+$, let $\Pi(R)$ be the simple system of $R$ contained in $R^+$ and write $x_R=\sum_{\beta\in\Pi(R)}e_\beta$. For a dominant cocharacter $\tau$ of $T$, let $\mathcal R_I(\tau)$ consist of the Weyl conjugates $R$ of $\Phi_I$ for which every root of $\Pi(R)$ has $\tau$-degree at least $2$. The Weyl group of such a subsystem $R$ is transitive on its simple systems, so there exists $w\in W$ which sends $\{\alpha_i\mid i\in I\}$ to $\Pi(R)$.

Let $\beta_1,\dots,\beta_r$ be linearly independent roots. The homomorphism $T\to(\k^\times)^r$ which sends $t$ to $(\beta_1(t),\dots,\beta_r(t))$ is surjective, since otherwise its image would lie in the kernel of a nontrivial character $(z_i)\mapsto\prod_iz_i^{m_i}$, and then $\sum_im_i\beta_i=0$. We express this by saying that $T$ scales the root vectors $e_{\beta_i}$ independently. For $w\in W$, the element $n_w$ sends each $e_{\beta_i}$ to a nonzero multiple of $e_{w\beta_i}$, so it sends $\sum_i e_{\beta_i}$ to a $T$-conjugate of $\sum_i e_{w\beta_i}$.

\begin{lemma}\label{lem:fixed-torus}
Let $I$ be a set of nodes, let $\tau$ be a dominant cocharacter of $T$ and let $Z\subseteq\g(\tau,\geq2)$ be a closed subset stable under $P(\tau)$. Then $G\cdot Z$ is closed, and $x_I\in G\cdot Z$ if and only if $x_R\in Z$ for some $R\in\mathcal R_I(\tau)$.
\end{lemma}

\begin{proof}
Since $G/P(\tau)$ is projective, the set $G\cdot Z$ is closed. For the second assertion, we adapt the argument in the proof of \cite[Proposition~3.1]{GVY12}. Suppose that $\Ad(g)x_I\in Z$ with $g\in G$. The element $g$ lies in a Bruhat cell, so $g=bn_wb'$ with $b,b'\in B$ and $w\in W$. Since $B\subseteq P(\tau)$, we have $\Ad(n_wb')x_I\in Z$. In $\Ad(b')x_I$ the coefficient at each $\alpha_i$ with $i\in I$ is nonzero, since $T$ scales these coefficients and positive root elements add only terms of greater height. But $Z\subseteq\g(\tau,\geq2)$, so every $w\alpha_i$ with $i\in I$ has $\tau$-degree at least $2$. These roots are positive because $\tau$ is dominant, and therefore they form $\Pi(R)$ for $R=w\Phi_I\in\mathcal R_I(\tau)$.

We now show that $x_R\in Z$. Write $b'=b_Iu$, where $b_I\in B\cap M_I$ and $u$ is a product of root elements at positive roots outside $\Phi_I$. The element $n_wb_In_w^{-1}$ lies in $B$, because $w\Phi_I^+\subseteq\Phi^+$, and therefore $\Ad(n_wu)x_I\in Z$. Choose a cocharacter $\nu$ of $T$ with $\langle\alpha_i,\nu\rangle=0$ for $i\in I$ and $\langle\alpha_i,\nu\rangle>0$ at the other nodes. Since $\nu$ fixes $x_I$ and $n_w\nu(t)n_w^{-1}\in T$ stabilises $Z$, we have
$$
\Ad\bigl(n_w\nu(t)u\nu(t)^{-1}\bigr)x_I\in Z\qquad(t\ne0).
$$
Conjugation by $\nu(t)$ sends a factor $x_\alpha(a)$ of $u$ to $x_\alpha(t^{\langle\alpha,\nu\rangle}a)$, and $\langle\alpha,\nu\rangle>0$. Hence the coordinates of the displayed element are polynomials in $t$, and its value at $t=0$ is $\Ad(n_w)x_I$. The set $Z$ is closed, so it contains $\Ad(n_w)x_I$, which is $T$-conjugate to $x_R$. Thus $x_R\in Z$.

Conversely, let $R\in\mathcal R_I(\tau)$ with $x_R\in Z$. Some $w\in W$ sends $\{\alpha_i\mid i\in I\}$ to $\Pi(R)$, so $x_R$ is $G$-conjugate to $x_I$, and $x_I\in G\cdot Z$.
\end{proof}

\begin{lemma}\label{lem:levi-sum}
Let $I$ be a set of nodes, let $\Delta$ be the diagram of the orbit of $x_I$ in $\g_\C$, and let $\Gamma$ be a diagram. Then $x_I\in\cl{\mathcal O_\Gamma}$ if and only if $\Delta\preceq\Gamma$.
\end{lemma}

\begin{proof}
Every $R\in\mathcal R_I(\tau_\Gamma)$ has $x_R\in\g(\Gamma,\geq2)$. By \eqref{eq:closure} and Lemma~\ref{lem:fixed-torus} applied to $Z=\g(\Gamma,\geq2)$, we have $x_I\in\cl{\mathcal O_\Gamma}$ if and only if $\mathcal R_I(\tau_\Gamma)$ is nonempty. This set of root subsystems is the same over $\k$ and over $\C$, and Lemma~\ref{lem:fixed-torus} also holds over $\C$. Over $\C$ the orbit of $x_I$ has diagram $\Delta$ and $\mathcal O_\Gamma(\C)$ is the orbit with diagram $\Gamma$, so $x_I\in\cl{\mathcal O_\Gamma(\C)}$ if and only if $\Delta\preceq\Gamma$.
\end{proof}

We use the following criterion to recognise the root systems of Levi subgroups. Here the root lattice $\Z\Phi$ has the inner product of Section~\ref{sec:prelims}.

\begin{lemma}\label{lem:primitive}
Let $G$ be simply laced and let $R\subseteq\Phi$ be a subsystem with $\Z R=\Z\Phi\cap\Q R$. Then $R$ is the root system of a Levi subgroup of $G$ containing $T$. The hypothesis holds if the determinant of the lattice $\Z R$ is square-free, and in particular if $R$ has type $A_6$ or $A_6A_1$.
\end{lemma}

\begin{proof}
A root of $G$ in $\Q R$ lies in $\Z\Phi\cap\Q R=\Z R$ and has squared length $2$. Since $R$ is simply laced, its roots are the vectors of squared length $2$ in the lattice $\Z R$. Thus $R$ is the set of roots of $G$ in $\Q R$. The cocharacters of $T$ vanishing on $R$ span its annihilator, so we may choose one which is nonzero on every root outside $\Q R$. Its centraliser is a Levi subgroup with root system $R$. For the last assertion, $\det(\Z R)$ is the product of $\det(\Z\Phi\cap\Q R)$ and the square of the index of $\Z R$ in $\Z\Phi\cap\Q R$, so a square-free determinant gives $\Z R=\Z\Phi\cap\Q R$. The lattices of types $A_6$ and $A_6A_1$ have determinants $7$ and $14$.
\end{proof}

Let $G$ have type $E_7$ or $E_8$. Suppose that the label of an orbit is the type of a Levi subgroup, such as $A_3A_2$. In every characteristic, including zero, Liebeck and Seitz represent this orbit by the sum of the simple root vectors of a Levi subgroup of that type. For the distinguished orbits of the Levi subgroups they use the representatives in \cite[Tables~12.1, 13.3 and~14.1]{LS12}, as explained in \cite[pp.~129 and~287]{LS12}. By \cite[Lemma~11.1]{LS12}, the Levi subgroups of $E_8$ of each type are conjugate.

In $E_7$ there are two classes of Levi subgroups of each of the types $A_1^3$, $A_3A_1$ and $A_5$ by \cite[Sections~16.1.2 and 16.1.3]{LS12}. The two corresponding orbits for each type are distinguished by superscripts $(1)$ and $(2)$ in \cite[Table~22.1.2]{LS12}. For these three types the double and single primes in \cite[Section~13]{FJLS17} correspond to $(1)$ and $(2)$, respectively. For the Levi subgroup on nodes $\{1,3,4,6\}$, the dominant conjugate of the sum of its positive coroots is $(1,0,0,1,0,0,0)$. This is the weighted Dynkin diagram of $(A_3A_1)^{(2)}$ in \cite[Table~22.1.2]{LS12}, and it follows from \cite[p.~129, Lemma~15.3(i) and Section~16.1.4]{LS12} that the sum of the simple root vectors on these nodes represents this orbit. In the same way, the nodes $\{1,3,4,5,6\}$ give $(1,0,0,1,0,2,0)$ and the orbit $(A_5)^{(2)}$.

\subsection{The closure orderings for \texorpdfstring{$G_2$ and $F_4$}{G2 and F4}}\label{sec:g2-f4}

We first consider the cases $(G_2,3)$ and $(F_4,2)$ of Table~\ref{tab:split}. Let $(G,p)$ be $(G_2,3)$. The characteristic-zero ordering is $0\preceq A_1\preceq\widetilde A_1\preceq G_2(a_1)\preceq G_2$, and the orbits $\mathcal O_\Delta$ are ordered in the same way by Corollary~\ref{cor:dense}. The only other orbit is the smaller orbit $\widetilde A_1$, which lies in $\cl{\mathcal O_{\widetilde A_1}}$ by Proposition~\ref{prop:identify}. By \cite[Table~22.1.5]{LS12}, the orbit $A_1$ and the smaller orbit $\widetilde A_1$ both have dimension $6$, so neither lies in the closure of the other. Hence the closure ordering is the one shown in Appendix~\ref{sec:diagrams}.

In the rest of this subsection, $G$ has type $F_4$ and $p=2$. For a label $\Delta$ with two nilpotent orbits, we write $\mathcal O'_\Delta$ for the smaller one. As in Section~\ref{sec:converse}, an orbit whose label is the type of a Levi subgroup is represented by $x_I$ for a set $I$ of nodes such that $M_I$ has this type. If there are two orbits with this label, then $x_I$ represents the smaller one by \cite[p.~129 and Tables~14.1 and~16.2]{LS12}. The only smaller orbit whose label is not of this form is $\mathcal O'_{C_3(a_1)}$. It is represented by $e_2+e_3+e_{0122}$, since the reflection at node $4$ sends the roots of this element to those of the representative in \cite[p.~272]{LS12}.

To exclude inclusions between orbit closures we use the special isogeny of $G$, which interchanges long and short root subgroups. By \cite[Section~2.4]{LS12}, there exists a bijective morphism of algebraic groups $\varphi\colon G\to G$ such that $\varphi(x_{\alpha_i}(t))$ is $x_{\alpha_{5-i}}(t)$ for $i\leq2$ and $x_{\alpha_{5-i}}(t^2)$ for $i\geq3$. Hence $d\varphi$ sends $e_1$, $e_2$, $e_3$ and $e_4$ to $e_4$, $e_3$, $0$ and $0$, respectively. Since $d\varphi(\Ad(g)x)=\Ad(\varphi(g))d\varphi(x)$ for $g\in G$ and $x\in\g$, the image of a nilpotent orbit under $d\varphi$ is a nilpotent orbit, and $\mathcal O\leq\mathcal O'$ implies $d\varphi(\mathcal O)\leq d\varphi(\mathcal O')$.

\begin{proposition}\label{prop:f4}
Let $(G,p)$ be $(F_4,2)$. The closure ordering on the nilpotent orbits of $\g$ is the partial order generated by the relations $\mathcal O_\Delta\leq\mathcal O_\Gamma$ for diagrams $\Delta\preceq\Gamma$, the relations $\mathcal O'_\Delta\leq\mathcal O_\Delta$ for the labels $\Delta$ with two nilpotent orbits, and the relations
\begin{equation}\label{eq:f4-inclusions}
\mathcal O_0\leq\mathcal O'_{\widetilde A_1}\leq\mathcal O'_{\widetilde A_2},\qquad
\mathcal O_{A_1\widetilde A_1}\leq\mathcal O'_{B_2}\leq\mathcal O'_{C_3(a_1)}\leq\mathcal O'_{C_3},\qquad
\mathcal O_{\widetilde A_2}\leq\mathcal O'_{\widetilde A_2A_1}\leq\mathcal O'_{C_3(a_1)}.
\end{equation}
\end{proposition}

\begin{proof}
The relations between the orbits $\mathcal O_\Delta$ hold by Corollary~\ref{cor:dense}, and Proposition~\ref{prop:identify} gives $\mathcal O'_\Delta\leq\mathcal O_\Delta$. We now prove the relations \eqref{eq:f4-inclusions}. The orbit $\mathcal O_0$ is $\{0\}$, which lies in every closure. Let $x$ be a sum of root vectors at linearly independent roots. Since $T$ scales these root vectors independently, $\cl{G\cdot x}$ contains every element obtained from $x$ by omitting some of them. Omitting $e_4$ from the representative $e_3+e_4$ of $\mathcal O'_{\widetilde A_2}$ gives $\mathcal O'_{\widetilde A_1}\leq\mathcal O'_{\widetilde A_2}$, and omitting $e_{0122}$ from the representative $e_2+e_3+e_{0122}$ of $\mathcal O'_{C_3(a_1)}$ gives $\mathcal O'_{B_2}\leq\mathcal O'_{C_3(a_1)}$. For $I=\{2,3,4\}$, the representative $x_I$ of $\mathcal O'_{C_3}$ is regular nilpotent in $\Lie(M_I)$, which contains $e_2+e_3+e_{0122}$. Hence $\mathcal O'_{C_3(a_1)}\leq\mathcal O'_{C_3}$.

For the other three inclusions we also conjugate by root elements. Let $\alpha$ and $\beta$ be roots with $\alpha\neq\pm\beta$. Since $p=2$, it follows from \cite[Theorem~1 and Section~3]{Ste67} that $\Ad(x_\alpha(1))$ fixes $e_\beta$ if $\beta-\alpha$ is a root, and otherwise sends $e_\beta$ to the sum of the $e_{\beta+n\alpha}$ over the integers $n\geq0$ such that $\beta+n\alpha$ is a root.

For $\mathcal O_{A_1\widetilde A_1}\leq\mathcal O'_{B_2}$, the reflection at node $1$ shows that $e_{1100}+e_3$ represents $\mathcal O'_{B_2}$. By the formula above, $\Ad(x_{-\alpha_2}(1))$ sends this element to $e_{1100}+e_1+e_3$. Omitting $e_{1100}$, we obtain $e_1+e_3$, which represents $\mathcal O_{A_1\widetilde A_1}$.

For $\mathcal O'_{\widetilde A_2A_1}\leq\mathcal O'_{C_3(a_1)}$, the formula above gives
$$
\Ad\bigl(x_{1120}(1)x_{1221}(1)x_{0011}(1)\bigr)(e_2+e_3+e_{0122})=e_2+e_3+e_{0111}+e_{1220}.
$$
The root elements $x_{0011}(1)$, $x_{1221}(1)$ and $x_{1120}(1)$ act in this order and add $e_{0111}+e_{0122}$, $e_{1231}$ and $e_{1220}+e_{1231}$, respectively. The two copies of $e_{0122}$ cancel, and so do the two copies of $e_{1231}$. Omitting $e_2$ from the right-hand side, we see that $e_3+e_{0111}+e_{1220}$ lies in $\cl{\mathcal O'_{C_3(a_1)}}$. The reflection in $0110$ sends the roots of this element to $\alpha_3$, $\alpha_4$ and $\alpha_1$, so the element represents $\mathcal O'_{\widetilde A_2A_1}$.

For $\mathcal O_{\widetilde A_2}\leq\mathcal O'_{\widetilde A_2A_1}$, the reflections in $0120$ and $1221$, applied in that order, send the roots $0121$, $1111$ and $1120$ to $\alpha_4$, $\alpha_3$ and $\alpha_1$. Thus $e_{0121}+e_{1111}+e_{1120}$ represents $\mathcal O'_{\widetilde A_2A_1}$. By the formula above, $\Ad(x_{1222}(1))$ adds $e_{2342}$ to this element. Omitting $e_{1120}$, we obtain the representative $e_{0121}+e_{1111}+e_{2342}$ of $(\widetilde A_2)_2$ in \cite[Table~16.2]{LS12}, and this orbit is $\mathcal O_{\widetilde A_2}$ by Proposition~\ref{prop:identify}.

It remains to show that these relations generate the closure ordering. Suppose first that $\mathcal O'_\Delta\leq\mathcal O_\Gamma$. We show that $\Delta\preceq\Gamma$, so that $\mathcal O'_\Delta\leq\mathcal O_\Delta\leq\mathcal O_\Gamma$. Unless $\Delta$ is $C_3(a_1)$, this holds by Lemma~\ref{lem:levi-sum}. If $\Delta$ is $C_3(a_1)$, then $\mathcal O'_{B_2}$ and $\mathcal O'_{\widetilde A_2A_1}$ lie in $\cl{\mathcal O'_\Delta}\subseteq\cl{\mathcal O_\Gamma}$ by \eqref{eq:f4-inclusions}, so $B_2\preceq\Gamma$ and $\widetilde A_2A_1\preceq\Gamma$. In the characteristic-zero ordering, every common upper bound of $B_2$ and $\widetilde A_2A_1$ is an upper bound of $C_3(a_1)$. Hence $C_3(a_1)\preceq\Gamma$.

Now suppose that $\mathcal O'_{\Delta'}\leq\mathcal O'_\Delta$. Then $\mathcal O'_{\Delta'}\leq\mathcal O_\Delta$, and so $\Delta'\preceq\Delta$. The characteristic-zero ordering on the labels with two nilpotent orbits is generated by the relations $\widetilde A_1\preceq\widetilde A_2\preceq\widetilde A_2A_1\preceq C_3(a_1)\preceq C_3$ and $\widetilde A_1\preceq B_2\preceq C_3(a_1)$. The corresponding relations between the smaller orbits follow from \eqref{eq:f4-inclusions}, since $\mathcal O'_{\widetilde A_1}\leq\mathcal O_{\widetilde A_1}\leq\mathcal O_{A_1\widetilde A_1}$ and $\mathcal O'_{\widetilde A_2}\leq\mathcal O_{\widetilde A_2}$.

Finally, suppose that $\mathcal O_\Gamma\leq\mathcal O'_\Delta$. Since $\mathcal O'_\Delta\leq\mathcal O_\Delta$, we have $\Gamma\preceq\Delta$. If $\Delta$ is $\widetilde A_1$ or $\widetilde A_2$, then $d\varphi$ vanishes on $\mathcal O'_\Delta$ but not on $\mathcal O_{A_1}$, so $\mathcal O_{A_1}\not\leq\mathcal O'_\Delta$. Hence $A_1\not\preceq\Gamma$, and $\Gamma=0$. Otherwise, $\mathcal O_\Gamma\leq\mathcal O'_{C_3}$ by \eqref{eq:f4-inclusions}. The map $d\varphi$ sends the representatives $e_1+e_2$ and $e_2+e_3+e_4$ of $\mathcal O_{A_2}$ and $\mathcal O'_{C_3}$ to $e_3+e_4$ and $e_3$, which represent $\mathcal O'_{\widetilde A_2}$ and $\mathcal O'_{\widetilde A_1}$. Since $\widetilde A_2\not\preceq\widetilde A_1$, we have $\mathcal O'_{\widetilde A_2}\not\leq\mathcal O'_{\widetilde A_1}$, and so $\mathcal O_{A_2}\not\leq\mathcal O'_{C_3}$. It follows that $A_2\not\preceq\Gamma$. In the characteristic-zero ordering, every diagram $b\preceq\Delta$ with $A_2\not\preceq b$ satisfies $b\preceq A_1\widetilde A_1$ if $\Delta$ is $B_2$, and $b\preceq\widetilde A_2$ if $\Delta$ is $\widetilde A_2A_1$, $C_3(a_1)$ or $C_3$. Thus $\mathcal O_\Gamma\leq\mathcal O'_\Delta$ follows from \eqref{eq:f4-inclusions} and the relations between the orbits $\mathcal O_\Delta$.
\end{proof}

Proposition~\ref{prop:f4} gives the ordering shown in Appendix~\ref{sec:diagrams} for $(F_4,2)$.

\subsection{Inclusions between orbit closures in \texorpdfstring{$E_7$ and $E_8$}{E7 and E8}}\label{sec:small-orbits}

Let $\Delta$ be a label with two nilpotent orbits. The larger of these orbits is $\mathcal O_\Delta$, and we now study the closure of the smaller one. Table~\ref{tab:smaller-comparisons} gives two sets of labels $A$ and $B$ for each $\Delta$. In this subsection we show that the closure of the smaller orbit contains $\mathcal O_a$ for every $a\in A$. In Sections~\ref{sec:explicit-calculations} and~\ref{sec:remaining} we show that it does not contain $\mathcal O_b$ for any $b\in B$. The set $B$ consists of the minimal labels $b\preceq\Delta$ with $b\not\preceq a$ for every $a\in A$, so this determines all the orbits $\mathcal O_\Gamma$ in the closure.

\begin{table}[!ht]
\centering
\caption{The sets $A$ and $B$ for the smaller orbit labelled $\Delta$.}\label{tab:smaller-comparisons}
\begin{tabular}{@{}lclll@{}}
\toprule
Group & $p$ & $\Delta$ & $A$ & $B$\\
\midrule
$E_7$ & $2$ & $A_3A_2$ & $(A_3A_1)^{(2)}$ & $(A_3A_1)^{(1)},\ D_4(a_1)$\\
 & & $A_6$ & $(A_5)^{(2)}$ & $(A_5)^{(1)},\ D_4$\\
\midrule
$E_8$ & $2$ & $A_3A_2$ & $A_3A_1^2$ & $D_4(a_1)$\\
 & & $D_4A_2$ & $A_3^2,\ D_4A_1$ & $A_4$\\
 & & $A_6$ & $D_6(a_2)$ & $E_6(a_3)$\\
 & & $D_5A_2$ & $D_5A_1,\ E_8(a_7)$ & $A_6,\ D_6(a_1)$\\
 & & $D_7(a_1)$ & $A_7,\ D_6$ & $E_6(a_1)$\\
 & & $D_7$ & $A_7,\ D_6$ & $E_6(a_1)$\\
\midrule
$E_8$ & $3$ & $A_7$ & $A_6A_1$ & $D_5$\\
\bottomrule
\end{tabular}
\end{table}

\begin{proposition}\label{prop:inclusions}
Let $(G,p)$ be $(E_7,2)$, $(E_8,2)$ or $(E_8,3)$, let $\Delta$ be a label with two nilpotent orbits, and let $A$ be the set in the row for $\Delta$ of Table~\ref{tab:smaller-comparisons}. The closure of the smaller orbit labelled $\Delta$ contains $\mathcal O_a$ for every $a\in A$. If $G$ has type $E_8$ and $p=2$, then the smaller orbit $D_7(a_1)$ lies in the closure of the smaller orbit $D_7$.
\end{proposition}

We prove Proposition~\ref{prop:inclusions} in the rest of this subsection, using five methods in turn. Each label $a$ in column $A$ has only one nilpotent orbit, which is $\mathcal O_a$ by Proposition~\ref{prop:identify}. The rows for $D_7(a_1)$ and $D_7$ have the same set $A$, so in the row for $D_7$ we only need to show that $D_7(a_1)\leq D_7$.

\subsubsection*{Conjugation by a torus}

Let $I$ be a set of nodes and let $j$ be a node which is not in $I$. For $t\ne0$, the element $x_I+te_j$ is $T$-conjugate to $x_I+e_j$, and hence $x_I\in\cl{G\cdot(x_I+e_j)}$.

Four of the inclusions, all in characteristic~$2$, are of this form. In each case the orbit on the right is represented by the sum of the simple root vectors on the nodes listed, and the orbit on the left by the sum with one node omitted.
\begin{center}
\begin{tabular}{@{}llll@{}}
\toprule
Group & Inclusion & Nodes & Omitted node\\
\midrule
$E_7$ & $(A_3A_1)^{(2)}\leq A_3A_2$ & $\{1,3,4,6,7\}$ & $7$\\
$E_7$ & $(A_5)^{(2)}\leq A_6$ & $\{1,3,4,5,6,7\}$ & $7$\\
$E_8$ & $D_4A_1\leq D_4A_2$ & $\{2,3,4,5,7,8\}$ & $8$\\
$E_8$ & $D_5A_1\leq D_5A_2$ & $\{1,2,3,4,5,7,8\}$ & $8$\\
\bottomrule
\end{tabular}
\end{center}

\subsubsection*{Subgroups of type \texorpdfstring{$A$}{A}}

For $A_3A_1^2\leq A_3A_2$ and $A_6A_1\leq A_7$ we use subgroups with a factor of type $A$. By \cite[Theorem~3.10]{Hes76}, the closure ordering on the nilpotent orbits of $\mathrm{SL}_n$ in any characteristic is the dominance ordering on the partitions of $n$ given by the sizes of the Jordan blocks.

For $A_3A_1^2\leq A_3A_2$ in $E_8$ with $p=2$, let $I=\{1,2,3,4,6,7,8\}$, so that $M_I$ has type $A_4A_3$, and let $v=e_6+e_7+e_8$. The two orbits are represented by $e_1+e_4+v$ and $e_1+e_3+v$, respectively. In the factor $\mathrm{SL}_5$ of $M_I$, the elements $e_1+e_4$ and $e_1+e_3$ have Jordan blocks of sizes $(2,2,1)$ and $(3,1,1)$. Hence $e_1+e_4$ lies in the closure of the $\mathrm{SL}_5$-orbit of $e_1+e_3$. Since this factor fixes $v$, we have $A_3A_1^2\leq A_3A_2$.

For $A_6A_1\leq A_7$ in $E_8$ with $p=3$, let $v=e_1+e_3+e_4+e_5+e_6+e_7$. The roots $\alpha_1,\alpha_3,\alpha_4,\ldots,\alpha_8,-\tilde\alpha$ form a chain of type $A_8$ in this order, so there is a homomorphism $\psi\colon\mathrm{SL}_9\to G$ onto the subsystem subgroup with these simple roots. The element $v+e_8$ represents $A_7$, and it is the image under $d\psi$ of a nilpotent matrix with Jordan blocks of sizes $(8,1)$. By Lemma~\ref{lem:primitive}, the roots of $v$ together with $-\tilde\alpha$ form a simple system of the root system of a Levi subgroup of type $A_6A_1$. Thus $v+e_{-\tilde\alpha}$ represents $A_6A_1$ by Section~\ref{sec:converse}, and it is the image of a matrix with Jordan blocks of sizes $(7,2)$. Since $d\psi(\Ad(g)x)=\Ad(\psi(g))d\psi(x)$ for $g\in\mathrm{SL}_9$ and $x\in\mathfrak{sl}_9$, it follows that $A_6A_1\leq A_7$.

\subsubsection*{Conjugation by root elements}

For $A_3^2\leq D_4A_2$ and $D_6(a_2)\leq A_6$ we also conjugate by root elements. Let $\alpha$ and $\beta$ be roots with $\alpha\ne-\beta$, and let $s\in\k$. Since $G$ is simply laced, it follows from \cite[Theorem~1 and Section~3]{Ste67} that $\Ad(x_\alpha(s))e_\beta=e_\beta$ if $\alpha+\beta$ is not a root, and $\Ad(x_\alpha(s))e_\beta=e_\beta\pm se_{\alpha+\beta}$ otherwise.

For $A_3^2\leq D_4A_2$ in $E_8$ with $p=2$, let $x=e_2+e_3+e_4+e_5+e_7+e_8$, which represents $D_4A_2$, and let $\beta=01122100$, $\rho=01121110$ and $\sigma=01111111$. By the formula above, we have
$$
\Ad(x_\gamma(1))x-x=
\begin{cases}
e_\beta+e_\rho&\text{if }\gamma=01121100,\\
e_\rho+e_\sigma&\text{if }\gamma=01111110,\\
e_\sigma&\text{if }\gamma=01011111.
\end{cases}
$$
The roots with coefficient $0$ at $\alpha_1$ form a subsystem of type $D_7$ and have height at most $11$. The sum of one of the three roots $\gamma$ above and one of $\beta$, $\rho$ and $\sigma$ has coefficient $0$ at $\alpha_1$ and height $13$, so it is not a root. Hence all three root elements fix $e_\beta$, $e_\rho$ and $e_\sigma$. In characteristic $2$ the two copies of $e_\rho$ and of $e_\sigma$ cancel. The product of the three root elements therefore sends $x$ to $z=x+e_\beta$.

For $\lambda=(0,0,0,0,1,-2,0,0)$ we have $\Ad(\lambda(t))z=v+te_5$, where $v=z-e_5$, and so $v\in\cl{G\cdot x}$. The reflections in $00111000$ and $01011000$, applied in that order, send the roots of $v$ to the simple roots on nodes $\{2,3,4,6,7,8\}$. These nodes give a Levi subgroup of type $A_3^2$, so $v$ represents $A_3^2$, and $A_3^2\leq D_4A_2$.

For $D_6(a_2)\leq A_6$ in $E_8$ with $p=2$, write $\beta_{ij}=\alpha_i+\alpha_j$ and $e_{ij}=e_{\beta_{ij}}$ for adjacent nodes $i$ and $j$, and let $v=e_2+e_{34}+e_{45}+e_{56}+e_{67}$. The roots of $v+e_{78}$ form a chain of type $A_6$ in the order
$$
\beta_{67},\quad\beta_{45},\quad\alpha_2,\quad\beta_{34},\quad\beta_{56},\quad\beta_{78}.
$$
By Lemma~\ref{lem:primitive}, these roots form a simple system of the root system of a Levi subgroup, and so $v+te_{78}$ represents $A_6$ for $t\ne0$.

Apply $x_{-\alpha_8}(t^{-1})$, $x_{-\alpha_6}(1)$ and $x_{-\alpha_4}(1)$ to $v+te_{78}$, in that order. By the formula above, the first adds $e_7$, the second adds $e_5+e_7$ and the third adds $e_3+e_5$. The two copies of each of $e_5$ and $e_7$ cancel in characteristic $2$. For every $t\ne0$ we obtain $v+te_{78}+e_3$, so its value $v+e_3$ at $t=0$ lies in $\cl{A_6}$. With $\alpha_7,\alpha_6,\ldots,\alpha_2$ as the simple roots $1,\ldots,6$ of $D_6$, the element $v+e_3$ is the representative of $D_6(a_2)$ in \cite[Table~12.1]{LS12}. Thus $D_6(a_2)\leq A_6$.

\subsubsection*{Orbits of a parabolic subgroup}

For $A_7\leq D_7(a_1)$ and $E_8(a_7)\leq D_5A_2$ we use the closure of an orbit of a parabolic subgroup. Let $\Delta$ be a weighted Dynkin diagram, and let $\tau=\tau_\Delta$. We write $\theta$ for the quotient map from $\g(\tau,\geq2)$ to ${\g(\tau,\geq2)/\g(\tau,\geq4)}$.

\begin{lemma}\label{lem:parabolic-orbit}
Let $e\in\g(\tau,2)$, and suppose that
$$
\dim C_G(e)\leq\dim C_L(e)+\dim\g(\tau,1)+\dim\g(\tau,2)+\dim\g(\tau,3)-\dim[\g(\tau,1),e].
$$
Then $\cl{P\cdot e}=\theta^{-1}(\cl{\theta(P\cdot e)})$. If $\tau$ takes even values, this set is $\cl{L\cdot e}+\g(\tau,\geq4)$.
\end{lemma}

\begin{proof}
We first bound the dimension of $Q\cdot e$ from below. Let $l\in L$ and $u\in Q$. Since $\Ad(lu)e$ lies in $\Ad(l)e+\g(\tau,\geq3)$, the element $lu$ fixes $e$ only if $l$ fixes $e$, and then $u$ fixes $e$ as well. Thus $C_P(e)=C_L(e)C_Q(e)$, and
$$
\dim Q\cdot e=\dim Q-\dim C_P(e)+\dim C_L(e)\geq\dim Q-\dim C_G(e)+\dim C_L(e).
$$
Since $\dim Q=\sum_{j\geq1}\dim\g(\tau,j)$, the hypothesis gives $\dim Q\cdot e\geq\dim[\g(\tau,1),e]+\dim\g(\tau,\geq4)$.

On the other hand, $u$ is a product of root elements $x_\alpha(t)$ at roots $\alpha$ of positive $\tau$-degree. Since $\Ad(x_\alpha(t))=\sum_nt^nX_{\alpha,n}$ and $X_{\alpha,n}$ raises degrees by $n\langle\alpha,\tau\rangle$, the orbit $Q\cdot e$ lies in the affine space $e+[\g(\tau,1),e]+\g(\tau,\geq4)$. This affine space and $Q\cdot e$ have the same dimension by the bound above, and $Q\cdot e$ is closed by \cite[Proposition~4.10]{Bor91}, since $Q$ is unipotent. Hence
$$
Q\cdot e=e+[\g(\tau,1),e]+\g(\tau,\geq4).
$$
The group $L$ preserves $\g(\tau,\geq4)$, and therefore $P\cdot e=LQ\cdot e$ is a union of cosets of $\g(\tau,\geq4)$. Thus $P\cdot e=\theta^{-1}(\theta(P\cdot e))$, and the first assertion follows by taking closures, since $\theta$ is a surjective linear map. If $\tau$ takes even values, then $\g(\tau,1)=0$ and $P\cdot e=L\cdot e+\g(\tau,\geq4)$.
\end{proof}

In the rest of this subsection, $G$ has type $E_8$ and $p=2$. Let $\Delta$ be $D_7(a_1)$ or $D_5A_2$, so that
$$
\tau=(2,0,0,0,2,0,0,2)\quad\text{for }D_7(a_1),\qquad
\tau=(0,0,0,0,2,0,0,2)\quad\text{for }D_5A_2.
$$
By the proof of \cite[Proposition~14.3]{LS12}, the orbit labelled $\Delta$ is represented by the element $e$ obtained from the representative of $(\Delta)_2$ in \cite[Table~14.1]{LS12} by omitting its bracketed root vector. The element $e$ lies in $\g(\tau,2)$ and is the sum of the root vectors at the following roots.
\begin{center}
\begin{tabular}{@{}ll@{}}
\toprule
Orbit & Roots\\
\midrule
$D_7(a_1)$ & $00001000,\ 00011000,\ 01121110,\ 10100000,\ 01011100,\ 00111100,\ 00000011$\\
$D_5A_2$ & $11111000,\ 01121000,\ 10111100,\ 01111100,\ 00111110,\ 01011110,\ 00000011$\\
\bottomrule
\end{tabular}
\end{center}

The group $C_L(e)$ has type $A_1$ by \cite[p.~206 and Section~15.3]{LS12}, so $\dim C_L(e)=3$. There are $25$ roots of $\tau$-degree $2$ for $D_7(a_1)$ and $33$ for $D_5A_2$, and $\tau$ takes even values. By \cite[Table~22.1.1]{LS12}, the dimension of $C_G(e)$ is $28=3+25$ for $D_7(a_1)$ and $36=3+33$ for $D_5A_2$. Lemma~\ref{lem:parabolic-orbit} therefore gives $\cl{P\cdot e}=\cl{L\cdot e}+\g(\tau,\geq4)$ for both representatives.

For $A_7\leq D_7(a_1)$, let $e$ be the representative of $D_7(a_1)$ above, and let $\beta=00011000$ and $v=e-e_\beta$. The cocharacter $\lambda=(1,-1,-1,1,0,0,0,0)$ has value $0$ on the six roots of $v$ and value $1$ on $\beta$. Hence $L\cdot e$ contains $\Ad(\lambda(t))e=v+te_\beta$ for $t\ne0$, and $v\in\cl{L\cdot e}$. The root $\delta=11121000$ has $\tau$-degree $4$, so $v+e_\delta\in\cl{L\cdot e}+\g(\tau,\geq4)=\cl{P\cdot e}$. In the order
$$
00001000,\quad 01121110,\quad 10100000,\quad 01011100,\quad 00000011,\quad 00111100,\quad 11121000,
$$
the roots of $v+e_\delta$ form a chain of type $A_7$. Let $R$ be the subsystem with this chain as simple system. The $7\times7$ minor of the coefficients of the chain at $\alpha_1,\dots,\alpha_7$ has absolute value $1$, so $\Z R=\Z\Phi\cap\Q R$. Lemma~\ref{lem:primitive} shows that $R$ is the root system of a Levi subgroup of type $A_7$. Thus $v+e_\delta$ represents $A_7$, and $A_7\leq D_7(a_1)$.

For $E_8(a_7)\leq D_5A_2$, let $e$ be the representative of $D_5A_2$ above, and let $v=e-e_{00000011}$. For the cocharacter $\lambda=(0,0,0,0,0,0,0,1)$ we have $\Ad(\lambda(t))e=v+te_{00000011}$, so $v\in\cl{L\cdot e}$ as before. Let $x=v+e_{00001111}+e_{11121111}$. The two added roots have $\tau$-degree $4$, so $x\in\cl{L\cdot e}+\g(\tau,\geq4)=\cl{P\cdot e}$. The roots of $x$ form two orthogonal chains of type $A_4$, in the orders
$$
\begin{gathered}
11111000,\quad 00111110,\quad 11121111,\quad 01111100,\\
00001111,\quad 01121000,\quad 10111100,\quad 01011110.
\end{gathered}
$$
Thus $x$ is the sum of the simple root vectors of a subsystem subgroup of type $A_4A_4$.

We show that $x$ represents $E_8(a_7)$ by comparing it with a representative $y$ of this orbit. The proof of \cite[Lemma~13.13, pp.~200--201]{LS12} constructs a subgroup $\mathrm{Sym}_5$ of $C_G(y)$. Let $s$ be an element of order $5$ in this subgroup. It is semisimple because $p=2$, so $\Lie(C_G(s)^\circ)$ is the fixed space of $\Ad(s)$ on $\g$, which contains $y$. Since $y$ is distinguished and every central torus of $C_G(s)^\circ$ centralises $y$, the group $C_G(s)^\circ$ is semisimple. It has type $A_4A_4$ by \cite[Lemma~11.13]{LS12}.

By \cite[Lemma~11.2]{LS12}, every proper subsystem of $\Phi$ lies in a conjugate of one of five subsystems, of types $A_8$, $D_8$, $A_1E_7$, $A_2E_6$ and $A_4A_4$. The root lattices of the first four have index $2$ or $3$ in the root lattice of $E_8$, and the root lattice of any subsystem of type $A_4A_4$ has index $5$. Since neither $2$ nor $3$ divides $5$, no subsystem of type $A_4A_4$ lies in a conjugate of one of the first four. It follows that all subsystems of type $A_4A_4$ are conjugate, and we may assume that $C_G(s)^\circ$ is the subsystem subgroup of $x$.

Since $p=2$, the Lie algebra of $C_G(s)^\circ$ is $\mathfrak{sl}_5\oplus\mathfrak{sl}_5$. In each factor the projection of $y$ is regular, since $y$ is distinguished and a nilpotent element with more than one Jordan block is centralised by a positive-dimensional torus in $\mathrm{SL}_5$. The projection of $x$ to each factor is also regular, being a sum of simple root vectors. Since each factor has only one regular nilpotent orbit, $x$ is conjugate to $y$. Thus $x$ represents $E_8(a_7)$, in agreement with \cite[Table~19]{KST22}, and $E_8(a_7)\leq D_5A_2$.

\subsubsection*{A Levi subgroup of type \texorpdfstring{$D_7$}{D7}}

The orbits in the two remaining inclusions, $D_7(a_1)\leq D_7$ and $D_6\leq D_7(a_1)$, have representatives in the Lie algebra of a Levi subgroup of type $D_7$. Let $I=\{2,\ldots,8\}$, so that $M_I$ has type $D_7$. With $\alpha_8,\alpha_7,\ldots,\alpha_2$ as the simple roots $1,\ldots,7$ of $D_7$, the representatives of $D_7$ and $D_7(a_1)$ in \cite[Table~12.1]{LS12} are $x_I$ and
$$
v=e_2+e_5+e_6+e_7+e_8+e_{01010000}+e_{00110000},
$$
and by Section~\ref{sec:converse} they represent the orbits $D_7$ and $D_7(a_1)$ of $G$.

For $D_7(a_1)\leq D_7$, recall from Section~\ref{sec:converse} that $x_I$ is regular nilpotent in $\Lie(M_I)$, so its $M_I$-orbit is dense in the set of nilpotent elements of $\Lie(M_I)$. This set contains $v$, which is a sum of positive root vectors of $M_I$, and the inclusion follows.

For $D_6\leq D_7(a_1)$, the cocharacter $\lambda=(0,1,1,-1,0,0,0,0)$ has value $1$ on $\alpha_2$ and value $0$ on the other six roots of $v$. Thus $\Ad(\lambda(t))v=(v-e_2)+te_2$, and $v-e_2\in\cl{D_7(a_1)}$. The simple reflections at nodes $4,5,6,7,8$, applied in that order, send the six roots of $v-e_2$ to the simple roots on nodes $2,\ldots,7$. Hence $v-e_2$ represents $D_6$, and $D_6\leq D_7(a_1)$.

\subsection{The orbits \texorpdfstring{$D_4$ in type $E_7$ and $D_5$ in type $E_8$}{D4 in type E7 and D5 in type E8}}\label{sec:explicit-calculations}

\begin{proposition}\label{prop:exclusions}
If $G$ has type $E_7$ and $p=2$, then $D_4$ does not lie in the closure of the smaller orbit $A_6$. If $G$ has type $E_8$ and $p=3$, then $D_5$ does not lie in the closure of the smaller orbit $A_7$.
\end{proposition}

\subsubsection*{The orbit \texorpdfstring{$D_4$}{D4}}

Let $G$ have type $E_7$, let $p=2$ and let $\tau=\tau_{A_6}=(0,0,0,2,0,2,0)$, and write $V_2=\g(\tau,2)$. To show that $D_4$ does not lie in the closure of the smaller orbit $A_6$, we find a closed set $G\cdot Z$ which contains this closure but not $D_4$. Let $J=\{1,3,4,5,6,7\}$. The sum of the positive coroots of $M_J$ has value $2$ on each $\alpha_i$ with $i\in J$, and its dominant conjugate is $\tau$. Some $w\in W$ therefore sends each $\alpha_i$ with $i\in J$ to a root of $\tau$-degree $2$. Hence a conjugate of $x_J$ lies in $V_2$, and $x_J$ represents the smaller orbit $A_6$ by Section~\ref{sec:converse}. Let $Z=\cl{Q\cdot V_2}\subseteq\g(\tau,\geq2)$. Since $L$ preserves $V_2$ and normalises $Q$, the set $Z$ is $P$-stable. By Lemma~\ref{lem:fixed-torus}, the set $G\cdot Z$ is closed, and it contains the closure of the smaller orbit $A_6$.

To show that $D_4$ does not lie in $G\cdot Z$, we use polynomial functions which vanish on $Z$. By the degree of a root we mean its $\tau$-degree. Since $\tau$ takes even values, every root of positive degree has degree at least $2$. For $y\in\g(\tau,\geq2)$ and $i\geq2$, write $y_i$ for the component of $y$ in $\g(\tau,i)$. We also regard a polynomial function $F$ on $V_2\times\g(\tau,4)$ as the function $y\mapsto F(y_2,y_4)$ on $\g(\tau,\geq2)$.

\begin{lemma}\label{lem:bracket-identity}
Let $F$ be a polynomial function on $V_2\times\g(\tau,4)$ such that $F(v,[a,v])=0$ for all $v,a\in V_2$. Then $F$ vanishes on $Z$.
\end{lemma}

\begin{proof}
Let $v\in V_2$ and $u\in Q$. As in Section~\ref{sec:pieces}, write $u$ as a product of root elements $x_\alpha(a_\alpha)$ over the roots $\alpha$ of positive degree, in a fixed order. For such a root $\alpha$, of degree $d$, and for $x\in\g(\tau,i)$, the definition of $x_\alpha(s)$ in \cite[Section~3]{Ste67} gives
$$
\Ad(x_\alpha(s))x\in x+s[e_\alpha,x]+\g(\tau,\geq i+2d).
$$
Since $d\geq2$, the degree-two component of $\Ad(u)v$ is $v$, and its component of degree $4$ is $[a,v]$, where $a$ is the sum of the $a_\alpha e_\alpha$ over the roots $\alpha$ of degree $2$. Hence $F$ vanishes on $Q\cdot V_2$ and therefore on $Z$.
\end{proof}

We now choose coordinates on $V_2$ and $\g(\tau,4)$. A root with coefficients $b_4$ and $b_6$ at $\alpha_4$ and $\alpha_6$ has degree $2(b_4+b_6)$. A positive root with $b_4=0$ is a root of the Levi subgroup on the nodes $\{1,2,3,5,6,7\}$, of type $A_3A_2A_1$, so it has $b_6\leq1$. Hence the roots of degree $2$ are those with $(b_4,b_6)$ equal to $(1,0)$ or $(0,1)$, and those of degree $4$ are those with $(b_4,b_6)$ equal to $(1,1)$ or $(2,0)$. The coordinates of $v\in V_2$ form four $2\times2$ matrices $K_0$, $K_1$, $K_2$ and $N$. Those of $z\in\g(\tau,4)$ form three such matrices $H_0$, $H_1$, $H_2$ and three scalars $z_{01}$, $z_{02}$, $z_{12}$. Rows and columns are indexed by $0$ and $1$. With $\nu_0=0$, $\nu_1=\alpha_3$ and $\nu_2=\alpha_1+\alpha_3$, the roots of the coordinates are
$$
\begin{array}{ll}
\toprule
\text{Coordinate}&\text{Root}\\ \midrule
(K_i)_{bc}&\alpha_4+\nu_i+b\alpha_2+c\alpha_5\\
N_{cd}&\alpha_6+(1-c)\alpha_5+d\alpha_7\\
(H_i)_{bd}&\alpha_4+\alpha_5+\alpha_6+\nu_i+b\alpha_2+d\alpha_7\\
z_{ij}\ (i<j)&2\alpha_4+\alpha_2+\alpha_5+\nu_i+\nu_j\\ \bottomrule
\end{array}
$$
We also use the coordinates as names for their roots, writing $K_{ibc}$ for the root of $(K_i)_{bc}$ and $H_{ibd}$ for the root of $(H_i)_{bd}$.

Let $I=\{2,3,4,5\}$, so that $x_I$ represents the orbit $D_4$ by Section~\ref{sec:converse}, and write $\mathcal R_I=\mathcal R_I(\tau)$. We show that $x_I\notin G\cdot Z$. By Lemma~\ref{lem:fixed-torus}, this holds if and only if $x_R\notin Z$ for every $R\in\mathcal R_I$. Let $W(L)$ be the Weyl group of $L$, and let $w\in W(L)$ and $R\in\mathcal R_I$. Since $w$ fixes $\tau$, every root of $wR^+$ has positive degree and is therefore positive. It follows that $\Pi(wR)=w\Pi(R)$ and $wR\in\mathcal R_I$. The element $n_w$ lies in $L$ and sends $x_R$ to a $T$-conjugate of $x_{wR}$. Since $Z$ is $L$-stable, we have $x_R\in Z$ if and only if $x_{wR}\in Z$. We therefore only need to consider one $R$ from each $W(L)$-orbit on $\mathcal R_I$.

For $R\in\mathcal R_I$, we call the element of $\Pi(R)$ at the central node of the Dynkin diagram the central root, and the other three elements the ends. The highest root of $R$ is the sum of the three ends and twice the central root. Its degree is at most $12$, the degree of the highest root $2234321$ of $E_7$. The central root therefore has degree $2$, and the ends have degree $2$ except that one of them may have degree $4$. The reflections at nodes $1$ and $3$ permute the three values of $i$, and those at nodes $2$, $5$ and $7$ interchange the two values of $b$, $c$ and $d$, respectively. We may therefore assume that the central root is $K_{211}$ or $N_{10}$.

The possible ends are the roots of degree $2$ or $4$ which have inner product $-1$ with the central root. For $K_{211}$ those of degree $2$ are $K_{000}$, $K_{100}$, $N_{10}$ and $N_{11}$, and those of degree $4$ are $H_{000}$, $H_{001}$, $H_{100}$ and $H_{101}$. The inner products computed from the table show that the mutually orthogonal triples of ends are the triples $\{K_{i00},N_{1d},H_{j,0,1-d}\}$ with $\{i,j\}=\{0,1\}$. The stabiliser of $K_{211}$ in $W(L)$ interchanges $i$ and $j$ and, independently, the two values of $d$. For $N_{10}$ the possible ends are $K_{ib1}$ and $z_{jk}$. Two orthogonal roots $K_{ib1}$ must differ in both $i$ and $b$, so three cannot be mutually orthogonal. At most one end has degree $4$, so the only other possibility is that one end is $z_{jk}$. The root $K_{ib1}$ is orthogonal to $z_{jk}$ only if $i$ is the unique index outside $\{j,k\}$, so the other two ends would have the same $i$ and would not be orthogonal. Hence, up to $W(L)$, the only simple system is
$$
 K_{211},\quad K_{000},\quad N_{10},\quad H_{101}.
$$

We now construct a function $F$ as in Lemma~\ref{lem:bracket-identity} which is nonzero at $x_R$ for this simple system. For $2\times2$ matrices $K$ and $H$ let $\det(K,H)=\det(K+H)-\det K-\det H$, so that $\det(KC,HC)=\det(K,H)\det C$ for every $2\times2$ matrix $C$. Let $a,v\in V_2$, and write $K'_i$ and $N'$ for the matrices of $a$ which correspond to the matrices $K_i$ and $N$ of $v$. If $z=[a,v]$, addition of the roots in the table gives
$$
 H_i=K_iN'+K'_iN,\qquad
 z_{ij}=\det(K_i,K'_j)+\det(K_j,K'_i).
$$
Here every nonzero bracket of positive root vectors has coefficient $1$ because $G$ is simply laced and $p=2$.

We obtain a relation between these coordinates from the matrices $K_i+tK'_i$ and $N+tN'$ of $v+ta$, where $t$ is an indeterminate. These matrices satisfy
$$
\det\bigl((K_i+tK'_i)(N+tN'),(K_j+tK'_j)(N+tN')\bigr)=\det(K_i+tK'_i,K_j+tK'_j)\det(N+tN').
$$
The coefficient of $t$ in $(K_i+tK'_i)(N+tN')$ is $H_i$, and in $\det(K_i+tK'_i,K_j+tK'_j)$ it is $z_{ij}$. Let $q_{ij}=\det(K_i,K_j)$. Comparing the coefficients of $t$ on the two sides gives
$$
\det(H_i,K_jN)+\det(K_iN,H_j)=z_{ij}\det N+q_{ij}\det(N,N').
$$
Let $\kappa_{ij}=\det(H_i,K_jN)+\det(K_iN,H_j)+z_{ij}\det N$. Since $p=2$, we have $\kappa_{ij}=q_{ij}\det(N,N')$ whenever $z=[a,v]$.

Let $F=q_{02}\kappa_{12}+q_{12}\kappa_{02}$. Its value at $(v,[a,v])$ is $2q_{02}q_{12}\det(N,N')$, which is $0$ in characteristic $2$, so $F$ vanishes on $Z$ by Lemma~\ref{lem:bracket-identity}.

Write $E_{bc}$ for the matrix unit in row $b$ and column $c$. At $x_R$ for the displayed simple system, the nonzero matrices are $K_0=E_{00}$, $K_2=E_{11}$, $N=E_{10}$ and $H_1=E_{01}$. Thus $q_{02}=1$ and $q_{12}=0$, and $\kappa_{12}=\det(E_{01},E_{10})=1$. Hence $F$ takes the value $1$ at $x_R$, and $x_R\notin Z$. It follows that $x_I\notin G\cdot Z$, and $D_4\not\leq A_6$.

\subsubsection*{The orbit \texorpdfstring{$D_5$}{D5}}

Let $G$ have type $E_8$, let $p=3$, let $\lambda=(0,0,0,1,0,0,0,1)$ and let $P=P(\lambda)$. The $\lambda$-degrees of the roots run from $-8$ to $8$, with $\g(\lambda,8)=\k e_{\tilde\alpha}$ and $\g(\lambda,-8)=\k e_{-\tilde\alpha}$. To show that $D_5$ does not lie in the closure of the smaller orbit $A_7$, we again find a closed set $G\cdot Z$ which contains this closure but not $D_5$. Here
$$
Z=\{x\in\g(\lambda,\geq1)\mid(\operatorname{ad}x)^7h_{\tilde\alpha}=0\}.
$$
We show that $Z$ is $P$-stable and contains a representative of the smaller orbit $A_7$, but does not contain $x_R$ for any $R$ of type $D_5$.

To show that $Z$ is $P$-stable, we first rewrite the condition $(\operatorname{ad}x)^7h_{\tilde\alpha}=0$. For $x\in\g(\lambda,\geq1)$ let $\Psi_x=(\operatorname{ad}x)^7\operatorname{ad}(e_{\tilde\alpha})$, so that $\Psi_xe_{-\tilde\alpha}=(\operatorname{ad}x)^7h_{\tilde\alpha}$. The operators $\operatorname{ad}x$ and $\operatorname{ad}(e_{\tilde\alpha})$ are skew-adjoint for $(\ ,\ )_\g$, and they commute because $[x,e_{\tilde\alpha}]$ has $\lambda$-degree at least $9$ and is therefore zero. Hence $\Psi_x$ is self-adjoint. It raises $\lambda$-degree by at least $15$, so it vanishes on $\g(\lambda,i)$ for $i\geq-6$ and maps $\g(\lambda,-7)$ into $\k e_{\tilde\alpha}$. If $x\in Z$ and $y\in\g(\lambda,-7)$, then $(\Psi_xy,e_{-\tilde\alpha})_\g=(y,\Psi_xe_{-\tilde\alpha})_\g=0$, and therefore $\Psi_xy=0$. Thus $x\in Z$ if and only if $\Psi_x=0$. Since $P$ stabilises $\g(\lambda,\geq1)$ and $\k e_{\tilde\alpha}$, the set $Z$ is $P$-stable.

We calculate $(\operatorname{ad}x)^7h_{\tilde\alpha}$ with small matrices. Let $R$ be a subsystem of $\Phi$ of type $A_7$ or $D_5$ whose simple roots have positive $\lambda$-degree, and let $x$ be a combination of the simple root vectors of $R$ with nonzero coefficients. By \cite[Theorem~1]{Ste67}, the root vectors $e_{\pm\gamma}$ with $\gamma\in R$ generate a Lie algebra with a Chevalley basis of type $R$. We let this Lie algebra act on its natural module, which has dimension $8$ or $10$. Let $z=[x,h_{\tilde\alpha}]$. The highest root $\delta$ of $R$ is the only root of $R$ of height $7$, so $(\operatorname{ad}x)^7h_{\tilde\alpha}=(\operatorname{ad}x)^6z$ is a multiple of $e_\delta$. It is therefore zero if and only if it acts as zero on the natural module. In characteristic $3$ the operator $(\operatorname{ad}x)^3$ sends a matrix $m$ to $x^3m-mx^3$, and hence
$$
(\operatorname{ad}x)^6z=x^6z+x^3zx^3+zx^6.
$$
Since $T$ fixes $h_{\tilde\alpha}$ and scales the simple root vectors of $R$ independently, we may choose the nonzero coefficients of $x$ freely.

Let $e$ be the sum of the root vectors at the roots
$$
00111100,\quad 11110000,\quad 00011110,\quad 01111000,\quad 00000111,\quad 10111000,\quad 01011100,
$$
which have $\lambda$-degree $1$ and form a chain of type $A_7$ in this order. The $7\times7$ minor of the coefficients of these roots at $\alpha_2,\dots,\alpha_8$ has absolute value $1$, so Lemma~\ref{lem:primitive} shows that the chain is a simple system of the root system of a Levi subgroup. By Section~\ref{sec:converse}, the element $e$ represents the smaller orbit $A_7$. We may assume that $e$ acts as the standard single Jordan block $J$. The inner product of a root with $\tilde\alpha$ is its coefficient at $\alpha_8$, which is $1$ for the fifth root and $0$ for the others. It follows that $[e,h_{\tilde\alpha}]$ acts as $-E_{56}$. The matrices $J^6E_{56}$, $J^3E_{56}J^3$ and $E_{56}J^6$ are all zero, and therefore $e\in Z$.

Now let $R$ have type $D_5$, with simple roots $\gamma_1,\dots,\gamma_5$ in Bourbaki order. To show that $x_R\notin Z$, let $d_i=(\gamma_i,\tilde\alpha)$, the coefficient of $\gamma_i$ at $\alpha_8$. Then $d_i\geq0$ and $d_1+2d_2+2d_3+d_4+d_5=(\delta,\tilde\alpha)$, where $\delta=\gamma_1+2\gamma_2+2\gamma_3+\gamma_4+\gamma_5$. The root $\delta$ has $\lambda$-degree at least $7$ and coefficient at most $6$ at $\alpha_4$, so $(\delta,\tilde\alpha)$ is $1$ or $2$. If $(\delta,\tilde\alpha)=1$, then exactly one of $d_1$, $d_4$ and $d_5$ is $1$ and the other $d_i$ vanish. If $(\delta,\tilde\alpha)=2$, then $\delta=\tilde\alpha$, so $d_i=(\gamma_i,\delta)$, which is $1$ for $i=2$ and $0$ otherwise.

Let $E_{i,j}$ be the matrix units for the basis $v_1,\dots,v_5,v_{-5},\dots,v_{-1}$ of the natural module, and let $X_i=E_{i,i+1}-E_{-i-1,-i}$ for $i\leq4$ and $X_5=E_{4,-5}-E_{5,-4}$. We may assume that $x_R$ acts as $\sum_iX_i$, and then $[x_R,h_{\tilde\alpha}]$ acts as $-\sum_id_iX_i$. Among the products of seven of the matrices $X_i$, only $X_1X_2X_3X_5X_4X_3X_2$ and $X_1X_2X_3X_4X_5X_3X_2$ have a nonzero $(1,-2)$-entry, and in both cases it is $-1$. In the three terms of the formula for $(\operatorname{ad}x)^6z$ above, $z$ is the last, the middle and the first of the seven factors. The $(1,-2)$-entry of the sum is therefore $2d_2+(d_4+d_5)+2d_1$, which is nonzero in all the cases above. Thus $x_R\notin Z$.

By Lemma~\ref{lem:fixed-torus} with $\tau=2\lambda$, the set $G\cdot Z$ is closed, so it contains the closure of the smaller orbit $A_7$. Let $I=\{1,2,3,4,5\}$, so that $x_I$ represents the orbit $D_5$ by Section~\ref{sec:converse}. The subsystems in $\mathcal R_I(2\lambda)$ have type $D_5$ and their simple roots have positive $\lambda$-degree, so the same lemma shows that $x_I\notin G\cdot Z$. Thus $D_5\not\leq A_7$.

\subsection{The closure orderings for \texorpdfstring{$E_7$ and $E_8$}{E7 and E8}}\label{sec:remaining}

Corollary~\ref{cor:dense} compares the orbits $\mathcal O_\Delta$ with each other, so it remains to consider the smaller orbits.

\begin{lemma}\label{lem:small-below-dense}
Let $(G,p)$ be $(E_7,2)$, $(E_8,2)$ or $(E_8,3)$, let $\Delta$ be a label with two nilpotent orbits and let $\Gamma$ be any diagram. Then the smaller orbit labelled $\Delta$ lies in $\cl{\mathcal O_\Gamma}$ if and only if $\Delta\preceq\Gamma$.
\end{lemma}

\begin{proof}
Let $\mathcal O$ be the smaller orbit labelled $\Delta$. Proposition~\ref{prop:identify} gives $\mathcal O\leq \mathcal O_\Delta$, so if $\Delta\preceq\Gamma$, then $\mathcal O\leq \mathcal O_\Gamma$ by Corollary~\ref{cor:dense}. Conversely, suppose that $\mathcal O\leq \mathcal O_\Gamma$. Unless $\Delta$ is $D_7(a_1)$, the orbit $\mathcal O$ is represented by $x_I$ for a set $I$ of nodes such that $M_I$ has type $\Delta$, by Section~\ref{sec:converse}. Lemma~\ref{lem:levi-sum} then gives $\Delta\preceq\Gamma$.

Now let $\Delta$ be $D_7(a_1)$, so that $G$ has type $E_8$ and $p=2$. By Proposition~\ref{prop:identify}, the orbits $A_7$ and $D_6$ are $\mathcal O_{A_7}$ and $\mathcal O_{D_6}$. They lie in $\cl{\mathcal O}\subseteq\cl{\mathcal O_\Gamma}$ by Proposition~\ref{prop:inclusions}, so Corollary~\ref{cor:dense} gives $A_7\preceq\Gamma$ and $D_6\preceq\Gamma$. In the characteristic-zero ordering, every common upper bound of $A_7$ and $D_6$ is an upper bound of $D_7(a_1)$. Hence $D_7(a_1)\preceq\Gamma$.
\end{proof}

We exclude further relations by comparing ranks. For $x$ in a nilpotent orbit $\mathcal O$, let $r_j(\mathcal O)$ be the rank of $x^j$ on the $56$-dimensional minuscule module in type $E_7$, and of $(\operatorname{ad}x)^j$ on $\g$ in type $E_8$. The minors of the corresponding matrix are polynomials in the coordinates of $x$, so $\mathcal O\leq\mathcal O'$ implies $r_j(\mathcal O)\leq r_j(\mathcal O')$. Table~\ref{tab:rank-obstructions} lists relations which fail for this reason. The ranks are computed from the tables of Jordan blocks in \cite[Tables~3 and~10]{Ste16}, since a block of size $m$ contributes $\max(m-j,0)$ to $r_j$. In those tables $(\Delta)^{(2)}$ denotes $(\Delta)_2$, and the primes are those of \cite[Section~13]{FJLS17}. In every row of Table~\ref{tab:rank-obstructions} the orbit $\mathcal O'$ is the smaller of the two orbits with its label. The same holds for $\mathcal O$ in the row for $A_6\leq D_5A_2$. The tables in \cite{Ste16} were computed by machine, and we have checked the ranks by an independent computation.

\begin{table}[!ht]
\centering
\caption{Rank inequalities in characteristic $2$.}\label{tab:rank-obstructions}
\begin{tabular}{@{}llrrr@{}}
\toprule
Group & Excluded relation $\mathcal O\leq \mathcal O'$ & $j$ & $r_j(\mathcal O)$ & $r_j(\mathcal O')$\\
\midrule
$E_7$ & $(A_5)^{(1)}\leq A_6$ & 7 & 2 & 0\\
 & $D_4(a_1)\leq A_3A_2$ & 3 & 12 & 8\\
 & $(A_3A_1)^{(1)}\leq A_3A_2$ & 3 & 10 & 8\\
\midrule
$E_8$ & $E_6(a_1)\leq D_7$ & 2 & 188 & 184\\
 & $D_6(a_1)\leq D_5A_2$ & 2 & 174 & 168\\
 & $E_6(a_3)\leq A_6$ & 7 & 20 & 14\\
 & $A_4\leq D_4A_2$ & 2 & 136 & 120\\
 & $D_4(a_1)\leq A_3A_2$ & 3 & 54 & 46\\
 & $A_6\leq D_5A_2$ & 2 & 174 & 168\\
\bottomrule
\end{tabular}
\end{table}

\begin{lemma}\label{lem:smaller-comparisons}
Let $(G,p)$ be $(E_7,2)$, $(E_8,2)$ or $(E_8,3)$, let $\Delta$ be a label with two nilpotent orbits, and let $\mathcal O'$ be the smaller one. Let $A$ be the set in the row for $\Delta$ of Table~\ref{tab:smaller-comparisons}.
\begin{enumerate}
\item\label{comparisons:dense} For a diagram $\Gamma$, we have $\mathcal O_\Gamma\leq\mathcal O'$ if and only if $\Gamma\preceq a$ for some $a\in A$.
\item\label{comparisons:small} Let $\Delta'$ be another label with two nilpotent orbits. The smaller orbit labelled $\Delta'$ lies in $\cl{\mathcal O'}$ if and only if $\Delta'\preceq a$ for some $a\in A$, or $\Delta'$ is $D_7(a_1)$ and $\Delta$ is $D_7$.
\end{enumerate}
\end{lemma}

\begin{proof}
Corollary~\ref{cor:dense} and Proposition~\ref{prop:inclusions} show that $\mathcal O_\Gamma\leq\mathcal O'$ whenever $\Gamma\preceq a$ for some $a\in A$.

Conversely, suppose that $\mathcal O_\Gamma\leq\mathcal O'$. Since $\mathcal O'\leq \mathcal O_\Delta$, we have $\Gamma\preceq\Delta$. Let $B$ be the set in the same row of Table~\ref{tab:smaller-comparisons}. For all but two of the entries $b$ in column $B$, Proposition~\ref{prop:exclusions} or Table~\ref{tab:rank-obstructions} gives $\mathcal O_b\not\leq \mathcal O'$ directly. In the row for $D_5A_2$, Table~\ref{tab:rank-obstructions} shows that the smaller orbit $A_6$ does not lie in $\cl{\mathcal O'}$. This orbit lies in $\cl{\mathcal O_{A_6}}$, so $\mathcal O_{A_6}\not\leq\mathcal O'$. In the row for $D_7(a_1)$, we have $E_6(a_1)\not\leq D_7$ by Table~\ref{tab:rank-obstructions} and $D_7(a_1)\leq D_7$ by Proposition~\ref{prop:inclusions}, and therefore $E_6(a_1)\not\leq D_7(a_1)$. Since $\mathcal O_\Gamma\leq\mathcal O'$, it follows from Corollary~\ref{cor:dense} that $b\not\preceq\Gamma$ for every $b\in B$. By the definition of $B$, we have $\Gamma\preceq a$ for some $a\in A$. This proves part~\ref{comparisons:dense}.

For part~\ref{comparisons:small}, let $\mathcal O$ be the smaller orbit labelled $\Delta'$. If $\Delta'\preceq a$ for some $a\in A$, then $\mathcal O\leq \mathcal O_{\Delta'}\leq \mathcal O_a\leq \mathcal O'$. Conversely, if $\mathcal O\leq \mathcal O'$, then $\mathcal O\leq \mathcal O_\Delta$, so $\Delta'\preceq\Delta$ by Lemma~\ref{lem:small-below-dense}. The only pairs $(\Delta',\Delta)$ of different labels with two nilpotent orbits such that $\Delta'\preceq\Delta$ and $\Delta'\not\preceq a$ for every $a\in A$ are $(A_6,D_5A_2)$ and $(D_7(a_1),D_7)$, in type $E_8$ with $p=2$. For these two pairs, Table~\ref{tab:rank-obstructions} gives $A_6\not\leq D_5A_2$, and Proposition~\ref{prop:inclusions} gives $D_7(a_1)\leq D_7$.
\end{proof}

\needspace{6\baselineskip}
\begin{proposition}\label{prop:generators}
Let $(G,p)$ be $(E_7,2)$, $(E_8,2)$ or $(E_8,3)$. The closure ordering on the nilpotent orbits of $\g$ is the partial order generated by the following relations.
\begin{enumerate}
\item\label{generators:dense} The relations $\mathcal O_\Delta\leq \mathcal O_\Gamma$ for diagrams $\Delta\preceq\Gamma$.
\item\label{generators:split} The relations $\Delta\leq(\Delta)_p$ for the labels $\Delta$ with two nilpotent orbits.
\item\label{generators:additional} The inclusions of Proposition~\ref{prop:inclusions}.
\end{enumerate}
\end{proposition}

\begin{proof}
Corollary~\ref{cor:dense} and Propositions~\ref{prop:identify} and~\ref{prop:inclusions} give the stated relations. It remains to show that these relations generate the closure ordering. By Corollary~\ref{cor:dense} and Lemma~\ref{lem:small-below-dense}, every relation $\mathcal O\leq\mathcal O_\Gamma$ follows from those in \ref{generators:dense} and \ref{generators:split}. Now let $\mathcal O'$ be the smaller of two orbits with the same label. By Lemma~\ref{lem:smaller-comparisons}, every relation $\mathcal O\leq\mathcal O'$ follows from those in \ref{generators:additional}, together with \ref{generators:dense} and \ref{generators:split}.
\end{proof}

Proposition~\ref{prop:generators} gives the orderings shown in Appendix~\ref{sec:diagrams} for $(E_7,2)$, $(E_8,2)$ and $(E_8,3)$. Together with Sections~\ref{sec:transfer} and~\ref{sec:g2-f4}, this completes the proof of Theorem~\ref{thm:orders} for nilpotent orbits.

\begin{remark}\label{rem:restricted-nullcone}
Let $G$ be of exceptional type and let $p$ be bad for $G$. Then the elements $x\in\g$ with $x^{[p]}=0$ form the closure of a single orbit $\mathcal O_\Delta$. The pairs $(G,\Delta)$ are as follows.
$$
\begin{array}{@{}l@{\qquad}l@{}}
p=2 & (G_2,\,\widetilde A_1),\quad (F_4,\,A_1\widetilde A_1),\quad (E_6,\,A_1^3),\quad (E_7,\,A_1^4),\quad (E_8,\,A_1^4)\\[0pt]
p=3 & (G_2,\,G_2(a_1)),\quad (F_4,\,\widetilde A_2A_1),\quad (E_6,\,A_2^2A_1),\quad (E_7,\,A_2^2A_1),\quad (E_8,\,A_2^2A_1^2)\\[0pt]
p=5 & (E_8,\,A_4A_3)
\end{array}
$$
This follows from Theorem~\ref{thm:orders} and the Jordan blocks in \cite[Tables~10, 12, 14 and~16]{Ste16}, and agrees with \cite[Theorem~4.2(B)]{VIG05}.
\end{remark}

\raggedbottom
\makeatletter\@secpenalty=0 \makeatother
\section{Unipotent classes of exceptional groups}\label{sec:unipotent}

In this section we prove Theorem~\ref{thm:orders} for unipotent classes.

\subsection{Dense classes in stratum closures}\label{sec:dense-classes}

For a weighted Dynkin diagram $\Delta$, we saw in Section~\ref{sec:pieces} that $G\cdot U_{\Delta,\geq2}$ is the closure of a unipotent stratum. It is therefore closed and irreducible. Since $G$ has finitely many unipotent classes, by the classification in \cite{LS12}, there is a dense class in $G\cdot U_{\Delta,\geq2}$, which we denote by $\mathcal C_\Delta$. Theorem~\ref{thm:pieces}\ref{pieces:unipotent} and the exponential map over $\C$, as in Section~\ref{sec:pieces}, show that $\mathcal C_\Delta\leq\mathcal C_\Gamma$ if and only if $\Delta\preceq\Gamma$.

\begin{proposition}\label{prop:identify-unipotent}
Let $G$ be of exceptional type and let $\Delta$ be a weighted Dynkin diagram. If $\Delta$ is a label with two unipotent classes (see Table~\ref{tab:split}), then $\mathcal C_\Delta$ is the class labelled $(\Delta)_p$, and the class labelled $\Delta$ lies in its closure. Otherwise $\mathcal C_\Delta$ is the class labelled $\Delta$.
\end{proposition}

\begin{proof}
By \cite[Tables~22.1.1--22.1.5]{LS12}, every class labelled $\Delta$ or $(\Delta)_p$ has weighted Dynkin diagram $\Delta$, and by \cite[p.~351]{LS12} it has a representative $u$ in $U_{\Delta,\geq2}$. By \cite[Theorem~17.4(ii)]{LS12}, the $P_\Delta$-orbit of $u$ is dense in $U_{\Delta,\geq2}$ unless the class is listed in \cite[Table~17.2]{LS12}. A unipotent class is listed there if and only if it is the smaller of two classes with the same label. For every other such class, the class of $u$ is therefore dense in $G\cdot U_{\Delta,\geq2}$, so it is $\mathcal C_\Delta$. If $\Delta$ is a label with two unipotent classes, the smaller one meets $U_{\Delta,\geq2}$, which lies in the closure of $\mathcal C_\Delta$.
\end{proof}

Suppose that $(G,p)$ is not one of the cases of Table~\ref{tab:split}. By Proposition~\ref{prop:identify-unipotent}, every unipotent class is then $\mathcal C_\Delta$ for its label $\Delta$, so the closure ordering on unipotent classes is the one in characteristic zero. This proves Theorem~\ref{thm:orders} for unipotent classes outside the cases of Table~\ref{tab:split}.

\subsection{The closure orderings for \texorpdfstring{$G_2$ and $F_4$}{G2 and F4}}\label{sec:unipotent-g2-f4}

For $(G_2,3)$ we argue as in Section~\ref{sec:g2-f4}. By \cite[Table~22.1.5]{LS12}, the class $A_1$ and the smaller class $\widetilde A_1$ both have dimension $6$, so neither lies in the closure of the other. The smaller class $\widetilde A_1$ lies in $\cl{\mathcal C_{\widetilde A_1}}$ by Proposition~\ref{prop:identify-unipotent}. Hence the closure ordering is the one shown in Appendix~\ref{sec:diagrams}.

In the rest of this subsection, $G$ has type $F_4$ and $p=2$. By Table~\ref{tab:split}, the labels with two unipotent classes are $\widetilde A_1$, $B_2$, $\widetilde A_2A_1$ and $C_3(a_1)$. For such a label $\Delta$, we write $\mathcal C'_\Delta$ for the smaller class. For a set $I$ of nodes, let $u_I$ be the product of the elements $x_{\alpha_i}(1)$ with $i\in I$, in a fixed order. By \cite[pp.~287--288]{LS12}, a unipotent class whose label is the type of $M_I$ is represented by $u_I$, and if there are two classes with this label, then $u_I$ represents the smaller one.

\begin{proposition}\label{prop:f4-unipotent}
Let $(G,p)$ be $(F_4,2)$. The closure ordering on the unipotent classes of $G$ is the partial order generated by the relations $\mathcal C_\Delta\leq\mathcal C_\Gamma$ for diagrams $\Delta\preceq\Gamma$, the relations $\mathcal C'_\Delta\leq\mathcal C_\Delta$ for the labels $\Delta$ with two unipotent classes, and the relations
\begin{equation}\label{eq:f4-unipotent}
\mathcal C_0\leq\mathcal C'_{\widetilde A_1},\qquad
\mathcal C_{A_1\widetilde A_1}\leq\mathcal C'_{B_2}\leq\mathcal C'_{C_3(a_1)},\qquad
\mathcal C_{\widetilde A_2}\leq\mathcal C'_{\widetilde A_2A_1}\leq\mathcal C'_{C_3(a_1)}.
\end{equation}
\end{proposition}

\begin{proof}
The relations between the classes $\mathcal C_\Delta$ hold by Section~\ref{sec:dense-classes}, and Proposition~\ref{prop:identify-unipotent} gives $\mathcal C'_\Delta\leq\mathcal C_\Delta$. Since $\mathcal C_0=\{1\}$, we have $\mathcal C_0\leq\mathcal C'_{\widetilde A_1}$. The special isogeny $\varphi$ of Section~\ref{sec:g2-f4} is continuous and permutes the finitely many unipotent classes, so it induces an automorphism of the partially ordered set of unipotent classes. The group of fixed points of $\varphi$ is ${}^2F_4(2)$, and by \cite[p.~336]{LS12} the isogeny $\varphi$ fixes $\mathcal C'_{B_2}$ and interchanges the two classes in each of the pairs $(\mathcal C_{A_1},\mathcal C'_{\widetilde A_1})$, $(\mathcal C_{A_2},\mathcal C_{\widetilde A_2})$, $(\mathcal C_{A_2\widetilde A_1},\mathcal C'_{\widetilde A_2A_1})$ and $(\mathcal C_{B_2},\mathcal C'_{C_3(a_1)})$. Applying $\varphi$ to $\mathcal C_{A_2}\leq\mathcal C_{A_2\widetilde A_1}\leq\mathcal C_{B_2}$ and $\mathcal C'_{B_2}\leq\mathcal C_{B_2}$, we obtain $\mathcal C_{\widetilde A_2}\leq\mathcal C'_{\widetilde A_2A_1}\leq\mathcal C'_{C_3(a_1)}$ and $\mathcal C'_{B_2}\leq\mathcal C'_{C_3(a_1)}$.

For $\mathcal C_{A_1\widetilde A_1}\leq\mathcal C'_{B_2}$, the reflection at node $1$ shows that $x_{1100}(1)x_{\alpha_3}(1)$ represents $\mathcal C'_{B_2}$. By the commutator formula, conjugation by $x_{-\alpha_2}(1)$ sends this element to $x_{1100}(1)x_{\alpha_1}(1)x_{\alpha_3}(1)$. Since $T$ scales the three root coordinates independently, $x_{\alpha_1}(1)x_{\alpha_3}(1)$ lies in $\cl{\mathcal C'_{B_2}}$, and this element represents $\mathcal C_{A_1\widetilde A_1}$.

It remains to show that these relations generate the closure ordering. Suppose first that $\mathcal C'_\Delta\leq\mathcal C_\Gamma$. We show that $\Delta\preceq\Gamma$. If $\Delta$ is not $C_3(a_1)$, then $\mathcal C'_\Delta$ is represented by $u_I$ for a set $I$ of nodes such that $M_I$ has type $\Delta$. Since $\cl{\mathcal C_\Gamma}=G\cdot U_{\Gamma,\geq2}$, there exists $g\in G$ such that $gu_Ig^{-1}\in U_{\Gamma,\geq2}$. The element $g$ lies in a Bruhat cell, so $g=bn_wb'$ with $b,b'\in B$ and $w\in W$. Since $B$ normalises $U_{\Gamma,\geq2}$, the element $n_wb'$ also conjugates $u_I$ into $U_{\Gamma,\geq2}$. Conjugation by $b'$ only scales the root coordinates of $u_I$ at the simple roots, so the coordinate of $b'u_Ib'^{-1}$ at each $\alpha_i$ with $i\in I$ is nonzero. By the argument with root elements in the proof of Theorem~\ref{thm:pieces}\ref{pieces:unipotent}, every $w\alpha_i$ with $i\in I$ has $\tau_\Gamma$-degree at least $2$. Hence $\Ad(n_w)x_I\in\g(\Gamma,\geq2)$, and Lemma~\ref{lem:levi-sum} gives $\Delta\preceq\Gamma$. For $C_3(a_1)$ we now use \eqref{eq:f4-unipotent} as in the proof of Proposition~\ref{prop:f4}.

If $\mathcal C'_{\Delta'}\leq\mathcal C'_\Delta$, then $\Delta'\preceq\Delta$ as in that proof, and the relation follows from \eqref{eq:f4-unipotent}, since $\mathcal C'_{\widetilde A_1}$ lies in the closures of $\mathcal C_{A_1\widetilde A_1}$ and $\mathcal C_{\widetilde A_2}$. Finally, suppose that $\mathcal C_\Gamma\leq\mathcal C'_\Delta$. The classes $\mathcal C_{A_1}$ and $\mathcal C'_{\widetilde A_1}$ have the same dimension, since $\varphi$ interchanges them, so $\mathcal C_{A_1}\not\leq\mathcal C'_{\widetilde A_1}$. Since $\widetilde A_2\not\preceq B_2$, we have $\mathcal C_{\widetilde A_2}\not\leq\mathcal C_{B_2}$, and applying $\varphi$ gives $\mathcal C_{A_2}\not\leq\mathcal C'_{C_3(a_1)}$. The rest of the argument is the same as for Proposition~\ref{prop:f4}, with $C_3(a_1)$ in place of $C_3$.
\end{proof}

Proposition~\ref{prop:f4-unipotent} gives the ordering on unipotent classes shown in Appendix~\ref{sec:diagrams} for $(F_4,2)$.

\subsection{The closure orderings for \texorpdfstring{$E_7$ and $E_8$}{E7 and E8} in characteristics two and three}\label{sec:group-two}

Let $(G,p)$ be $(E_7,2)$, $(E_8,2)$ or $(E_8,3)$. In this subsection we deduce the closure ordering on unipotent classes from the closure ordering on nilpotent orbits. For a nonzero diagram $\Delta$, let $\bar\g_\Delta=\g(\Delta,\geq2)/\g(\Delta,\geq4)$, and let $\theta\colon\g(\Delta,\geq2)\to\bar\g_\Delta$ be the quotient map, as in Section~\ref{sec:small-orbits}. The map $\theta$ is $P_\Delta$-equivariant. Let
$$
\theta_\Delta\colon U_{\Delta,\geq2}\longrightarrow\bar\g_\Delta
$$
be the map which sends $\prod_\alpha x_\alpha(t_\alpha)$, a product in the fixed order over the roots of $\tau_\Delta$-degree at least $2$, to $\theta(\sum_\alpha t_\alpha e_\alpha)$. By the commutator formula, the commutator of two elements of $U_{\Delta,\geq2}$ lies in $U_{\Delta,\geq4}$. Hence $\theta_\Delta$ is a homomorphism of groups with kernel $U_{\Delta,\geq4}$, and the formula for $\theta_\Delta$ holds for the factors in any order.

\begin{lemma}\label{lem:theta-equivariant}
Let $\Delta$ be a nonzero weighted Dynkin diagram. Then $\theta_\Delta(gug^{-1})=\Ad(g)\theta_\Delta(u)$ for all $g\in P_\Delta$ and $u\in U_{\Delta,\geq2}$.
\end{lemma}

\begin{proof}
For fixed $g$, both sides are homomorphisms in $u$. The group $P_\Delta$ is generated by $T$ and the root elements $x_\beta(s)$ at the roots $\beta$ of $\tau_\Delta$-degree at least $0$. We therefore only need to consider these generators $g$ and the elements $u=x_\alpha(t)$, where $\alpha$ has degree at least $2$. For $g\in T$ both sides are $\theta(\alpha(g)te_\alpha)$. Let $g=x_\beta(s)$, and recall that $G$ is simply laced. The degree of $\beta$ is at least $0$, so $\beta\neq-\alpha$. If $\alpha+\beta$ is not a root, then $g$ commutes with $x_\alpha(t)$ and fixes $e_\alpha$ by \cite[Lemma~15 and Section~3]{Ste67}. Otherwise, $\alpha+\beta$ is the only root of the form $i\alpha+j\beta$ with $i,j>0$, and the same results give $gug^{-1}=x_{\alpha+\beta}(cst)\,x_\alpha(t)$ and $\Ad(g)e_\alpha=e_\alpha+cse_{\alpha+\beta}$, where $[e_\beta,e_\alpha]=ce_{\alpha+\beta}$. Both sides are then $\theta(te_\alpha+cste_{\alpha+\beta})$.
\end{proof}

The proof of the next lemma uses root coordinates, as in the proof of Theorem~\ref{thm:pieces}\ref{pieces:unipotent}, and the map $\pi_\Gamma\colon U_{\Gamma,\geq2}\to\g(\Gamma,2)$ of Section~\ref{sec:pieces}.

\begin{lemma}\label{lem:stratum-transfer}
Let $\Delta$ and $\Gamma$ be nonzero weighted Dynkin diagrams, and let $\bar Z$ be a subset of $\bar\g_\Delta$ which is stable under $P_\Delta$. Then $\mathcal H^{\mathrm u}_\k(\Gamma)$ meets $G\cdot\theta_\Delta^{-1}(\bar Z)$ if and only if $\mathcal H_\k(\Gamma)$ meets $G\cdot\theta^{-1}(\bar Z)$.
\end{lemma}

\begin{proof}
By Lemma~\ref{lem:theta-equivariant}, the sets $Z=\theta^{-1}(\bar Z)$ and $Z^{\mathrm u}=\theta_\Delta^{-1}(\bar Z)$ are $P_\Delta$-stable. Let $\mathcal X$ be the set of elements of $\g(\Gamma,\geq2)$ whose component in $\g(\Gamma,2)$ is $L^\perp_\k(\tau_\Gamma)$-semistable, and let $\mathcal X^{\mathrm u}$ be the set of elements of $U_{\Gamma,\geq2}$ whose image under $\pi_\Gamma$ is $L^\perp_\k(\tau_\Gamma)$-semistable. By Sections~\ref{sec:strata-closures} and~\ref{sec:pieces}, these sets are $P_\Gamma$-stable, and their $G$-conjugates form the strata $\mathcal H_\k(\Gamma)$ and $\mathcal H^{\mathrm u}_\k(\Gamma)$, respectively.

Since $G$ is the union of the double cosets $P_\Gamma n_wP_\Delta$ with $w\in W$, the stratum $\mathcal H_\k(\Gamma)$ meets $G\cdot Z$ if and only if $\mathcal X$ meets $\Ad(n_w)Z$ for some $w\in W$. In the same way, $\mathcal H^{\mathrm u}_\k(\Gamma)$ meets $G\cdot Z^{\mathrm u}$ if and only if $\mathcal X^{\mathrm u}$ meets $n_wZ^{\mathrm u}n_w^{-1}$ for some $w\in W$. We fix $w$ and show that $\mathcal X$ meets $\Ad(n_w)Z$ if and only if $\mathcal X^{\mathrm u}$ meets $n_wZ^{\mathrm u}n_w^{-1}$.

Let $\Omega$ be the set of roots $\alpha$ such that $\langle\alpha,\tau_\Gamma\rangle\geq2$ and $\langle w^{-1}\alpha,\tau_\Delta\rangle\geq2$. For $t=(t_\alpha)\in\k^\Omega$ let
$$
x_t=\sum_{\alpha\in\Omega}t_\alpha e_\alpha\qquad\text{and}\qquad u_t=\prod_{\alpha\in\Omega}x_\alpha(t_\alpha),
$$
where the product is in a fixed order. The elements $x_t$ form the intersection of $\g(\Gamma,\geq2)$ and $\Ad(n_w)\g(\Delta,\geq2)$. By the argument with root elements in the proof of Theorem~\ref{thm:pieces}\ref{pieces:unipotent}, the elements $u_t$ form the intersection of $U_{\Gamma,\geq2}$ and $n_wU_{\Delta,\geq2}n_w^{-1}$. The component of $x_t$ in $\g(\Gamma,2)$ and the element $\pi_\Gamma(u_t)$ are both the sum of the $t_\alpha e_\alpha$ with $\langle\alpha,\tau_\Gamma\rangle=2$. Hence $x_t\in\mathcal X$ if and only if $u_t\in\mathcal X^{\mathrm u}$.

For each $\alpha\in\Omega$ there exists $c_\alpha\in\k^\times$ such that $\Ad(n_w^{-1})e_\alpha=c_\alpha e_{w^{-1}\alpha}$ and $n_w^{-1}x_\alpha(s)n_w=x_{w^{-1}\alpha}(c_\alpha s)$ for every $s\in\k$. Thus $n_w^{-1}u_tn_w$ is the product of the elements $x_{w^{-1}\alpha}(c_\alpha t_\alpha)$, and $\theta_\Delta$ sends it to the image under $\theta$ of the sum of the $c_\alpha t_\alpha e_{w^{-1}\alpha}$, which is $\theta(\Ad(n_w^{-1})x_t)$. Therefore $x_t\in\Ad(n_w)Z$ if and only if $u_t\in n_wZ^{\mathrm u}n_w^{-1}$, which completes the proof.
\end{proof}

Let $\Delta$ be a label with two unipotent classes. By Table~\ref{tab:split}, this label is $A_3A_2$ in type $E_7$, one of $A_3A_2$, $D_4A_2$, $D_5A_2$ and $D_7(a_1)$ for $(E_8,2)$, or $A_7$ for $(E_8,3)$. Each of these labels also has two nilpotent orbits. As in Sections~\ref{sec:g2-f4} and~\ref{sec:unipotent-g2-f4}, we write $\mathcal O'_\Delta$ and $\mathcal C'_\Delta$ for the smaller orbit and the smaller class labelled $\Delta$. To apply Lemma~\ref{lem:stratum-transfer} to the closure of $\mathcal O'_\Delta$, we write this closure in the form $G\cdot\theta^{-1}(\bar Z)$.

\begin{lemma}\label{lem:small-orbit-closure}
For each label $\Delta$ with two unipotent classes, there exists a closed, irreducible and $P_\Delta$-stable subset $\bar Z_\Delta$ of $\bar\g_\Delta$ such that
$$
\cl{\mathcal O'_\Delta}=G\cdot\theta^{-1}(\bar Z_\Delta).
$$
\end{lemma}

\begin{proof}
Let $\Delta$ be such a label, and let $L=L(\tau_\Delta)$. We use a representative $e\in\g(\Delta,2)$ of $\mathcal O'_\Delta$ which satisfies the hypothesis of Lemma~\ref{lem:parabolic-orbit}. For $D_5A_2$ and $D_7(a_1)$, let $e$ be the representative in Section~\ref{sec:small-orbits}, where we checked this hypothesis. For $A_3A_2$, $D_4A_2$ and $A_7$, let $I$ be a set of nodes such that $M_I$ has type $\Delta$, and let $\tau'$ be the sum of the positive coroots of $M_I$. Then $\langle\alpha_i,\tau'\rangle=2$ for $i\in I$, and the dominant conjugate of $\tau'$ is $\tau_\Delta$. Let $e=\Ad(n_w)x_I$, where $w\in W$ and $w\tau'=\tau_\Delta$. Then $e$ lies in $\g(\Delta,2)$, and it represents $\mathcal O'_\Delta$ by Section~\ref{sec:converse}. For $A_3A_2$ and $D_4A_2$, the dimensions in the following table are from \cite[Section~15.3 and Tables~22.1.1 and~22.1.2]{LS12}, and the third column gives the number of roots of $\tau_\Delta$-degree $1$ or $2$.
\begin{center}
\begin{tabular}{@{}llrrr@{}}
\toprule
Group & $\Delta$ & Roots & $\dim C_L(e)$ & $\dim C_G(e)$\\
\midrule
$E_7$ & $A_3A_2$ & 31 & 6 & 37\\
$E_8$ & $A_3A_2$ & 59 & 13 & 72\\
$E_8$ & $D_4A_2$ & 42 & 14 & 56\\
\bottomrule
\end{tabular}
\end{center}
In every row the first two numbers add up to the third. Since $\dim[\g(\Delta,1),e]\leq\dim\g(\Delta,3)$, the hypothesis of Lemma~\ref{lem:parabolic-orbit} holds.

Now let $\Delta$ be $A_7$, so that $I=\{1,3,4,5,6,7,8\}$ and $\tau_\Delta=(1,0,0,1,0,1,1,0)$. There are $8$, $14$, $13$ and $14$ roots of $\tau_\Delta$-degree $0$, $1$, $2$ and $3$. Thus $\dim L=16$ and $\dim C_L(e)\geq\dim L-\dim\g(\Delta,2)=3$, and $\dim C_G(e)=32$ by \cite[Table~22.1.1]{LS12}. Since $32=3+14+13+14-12$, the hypothesis of Lemma~\ref{lem:parabolic-orbit} holds if $\dim[\g(\Delta,1),e]\leq12$. Since $\Ad(n_w)$ maps $\g(\tau',1)$ onto $\g(\Delta,1)$ and $x_I$ to $e$, this follows once we find two linearly independent elements of $\g(\tau',1)$ which commute with $x_I$.

Let $\nu$ be the cocharacter of $T$ with $\langle\alpha_2,\nu\rangle=1$ and $\langle\alpha_i,\nu\rangle=0$ for $i\in I$, and let $G_I$ be the derived subgroup of $M_I$. It is simply connected of type $A_7$, since $G$ is simply connected, and it acts on $\g(\nu,-1)$ and $\g(\nu,1)$. We identify $G_I$ with $\mathrm{SL}(V)$, where $V$ has a basis $v_1,\dots,v_8$ of weight vectors for $T\cap G_I$ and $\alpha_1,\alpha_3,\alpha_4,\dots,\alpha_8$ are the simple roots $\varepsilon_1-\varepsilon_2,\dots,\varepsilon_7-\varepsilon_8$, in this order. After rescaling the $v_i$, the element $x_I$ acts on $V$ as the operator $J$ with $Jv_i=v_{i-1}$ for $i\geq2$ and $Jv_1=0$. Since $\langle\alpha_i,\tau'\rangle=2$ for $i\in I$, we have $\tau'(t)v_i=t^{9-2i}v_i$. The weight of $T\cap G_I$ on $e_{-\alpha_2}$ is $\varepsilon_1+\varepsilon_2+\varepsilon_3$, because $\langle-\alpha_2,\alpha_i^\vee\rangle$ is $1$ for $i=4$ and $0$ for the other $i\in I$. Its orbit under the Weyl group of $G_I$ has $56$ elements, and there are $56$ roots with coefficient $-1$ at $\alpha_2$. It follows that the weights of $\g(\nu,-1)$ are the elements of this orbit, each with multiplicity $1$. The module $\g(\nu,-1)$ is therefore simple with highest weight $\varepsilon_1+\varepsilon_2+\varepsilon_3$, and it is isomorphic to $\Lambda^3V$. In the same way, $\g(\nu,1)$ is isomorphic to $\Lambda^3(V^*)$.

Write $v_{ijk}=v_i\wedge v_j\wedge v_k$, and let $y=v_{238}+v_{256}-v_{148}-v_{157}-v_{247}$. We have $\tau'(t)y=ty$ for every $t\in\k^\times$. The images under $J$ of $v_{238}$, $v_{256}$, $v_{148}$, $v_{157}$ and $v_{247}$ are
$$
v_{138}+v_{237},\qquad v_{156}+v_{246},\qquad v_{138}+v_{147},\qquad v_{147}+v_{156},\qquad v_{147}+v_{237}+v_{246},
$$
so $Jy=-3v_{147}$, which is $0$ since $p=3$. The linear map from $V^*$ to $V$ which sends the dual basis vector $v_i^*$ to $(-1)^iv_{9-i}$ commutes with $J$ and with $\tau'$, so $\Lambda^3(V^*)$ contains such an element as well. We obtain nonzero elements of $\g(\nu,-1)$ and $\g(\nu,1)$ which lie in $\g(\tau',1)$ and commute with $x_I$, as required.

In every case, Lemma~\ref{lem:parabolic-orbit} shows that $\cl{P_\Delta\cdot e}=\theta^{-1}(\bar Z_\Delta)$, where $\bar Z_\Delta=\cl{\theta(P_\Delta\cdot e)}$ is a closed, irreducible and $P_\Delta$-stable subset of $\bar\g_\Delta$. Since $G/P_\Delta$ is projective, the set $G\cdot\cl{P_\Delta\cdot e}$ is closed, and therefore $\cl{\mathcal O'_\Delta}=G\cdot\theta^{-1}(\bar Z_\Delta)$.
\end{proof}

For each label $\Delta$ with two unipotent classes we fix a set $\bar Z_\Delta$ as in Lemma~\ref{lem:small-orbit-closure}. We also need to know which orbits and classes lie in each stratum. For a diagram $\Gamma$, let $\mathcal O$ be a nilpotent orbit labelled $\Gamma$ or $(\Gamma)_p$, and let $\mathcal H_\k(\Gamma_0)$ be the stratum which contains $\mathcal O$. For every diagram $\Gamma'$, the orbit $\mathcal O$ lies in $\cl{\mathcal O_{\Gamma'}}$ if and only if $\Gamma\preceq\Gamma'$, by Corollary~\ref{cor:dense} and Lemma~\ref{lem:small-below-dense}. By Corollary~\ref{cor:closure-union}, this holds if and only if $\Gamma_0\preceq\Gamma'$. Hence $\Gamma_0=\Gamma$, and every nilpotent orbit lies in the stratum of its label. For unipotent classes, Theorem~\ref{thm:pieces}\ref{pieces:unipotent} shows that $\cl{\mathcal H^{\mathrm u}_\k(\Gamma)}$ is the union of the strata $\mathcal H^{\mathrm u}_\k(\Gamma')$ with $\Gamma'\preceq\Gamma$, and that $\mathcal H^{\mathrm u}_\k(\Gamma)$ is open in its closure. The dense class $\mathcal C_\Gamma$ therefore lies in $\mathcal H^{\mathrm u}_\k(\Gamma)$.

\begin{proposition}\label{prop:unipotent-from-nilpotent}
Let $(G,p)$ be $(E_7,2)$, $(E_8,2)$ or $(E_8,3)$, and let $\Delta$ be a label with two unipotent classes. The class $\mathcal C'_\Delta$ lies in $\mathcal H^{\mathrm u}_\k(\Delta)$, and its closure is $G\cdot\theta_\Delta^{-1}(\bar Z_\Delta)$. For every nonzero diagram $\Gamma$, the stratum $\mathcal H^{\mathrm u}_\k(\Gamma)$ meets $\cl{\mathcal C'_\Delta}$ if and only if $\mathcal H_\k(\Gamma)$ meets $\cl{\mathcal O'_\Delta}$.
\end{proposition}

\begin{proof}
We first show that $G\cdot\theta_\Delta^{-1}(\bar Z_\Delta)$ is the closure of a class in $\mathcal H^{\mathrm u}_\k(\Delta)$ other than $\mathcal C_\Delta$, and then identify this class. In root coordinates $\theta_\Delta$ is a projection of affine spaces, and it is $P_\Delta$-equivariant by Lemma~\ref{lem:theta-equivariant}. Since $\bar Z_\Delta$ is closed, irreducible and $P_\Delta$-stable, so is its inverse image $\theta_\Delta^{-1}(\bar Z_\Delta)$. The variety $G/P_\Delta$ is projective and $G$ has finitely many unipotent classes, so $G\cdot\theta_\Delta^{-1}(\bar Z_\Delta)$ is the closure of a single class, which we denote by $\mathcal K_\Delta$. By Lemmas~\ref{lem:stratum-transfer} and~\ref{lem:small-orbit-closure}, the stratum $\mathcal H^{\mathrm u}_\k(\Gamma)$ meets $\cl{\mathcal K_\Delta}$ if and only if $\mathcal H_\k(\Gamma)$ meets $\cl{\mathcal O'_\Delta}$, for every nonzero diagram $\Gamma$. It remains to show that $\mathcal K_\Delta$ lies in $\mathcal H^{\mathrm u}_\k(\Delta)$ and that $\mathcal K_\Delta=\mathcal C'_\Delta$.

Let $\mathcal H^{\mathrm u}_\k(\Gamma_0)$ be the stratum which contains $\mathcal K_\Delta$. Since $\theta_\Delta^{-1}(\bar Z_\Delta)$ lies in $U_{\Delta,\geq2}$, we have $\Gamma_0\preceq\Delta$. The orbit $\mathcal O'_\Delta$ lies in $\mathcal H_\k(\Delta)$, so $\mathcal H^{\mathrm u}_\k(\Delta)$ meets $\cl{\mathcal K_\Delta}$, and therefore $\Delta\preceq\Gamma_0$. Thus $\mathcal K_\Delta$ lies in $\mathcal H^{\mathrm u}_\k(\Delta)$.

Let $b$ be the last label in column $B$ of Table~\ref{tab:smaller-comparisons} in the row for $\Delta$. Then $b\preceq\Delta$, and $\mathcal O_b\not\leq\mathcal O'_\Delta$ by Lemma~\ref{lem:smaller-comparisons}\ref{comparisons:dense}. Since only one nilpotent orbit has the label $b$, the stratum $\mathcal H_\k(b)$ is the single orbit $\mathcal O_b$, and it does not meet $\cl{\mathcal O'_\Delta}$. Hence $\mathcal H^{\mathrm u}_\k(b)$ does not meet $\cl{\mathcal K_\Delta}$. The class $\mathcal C_b$ lies in this stratum and in $\cl{\mathcal C_\Delta}$, and therefore $\mathcal K_\Delta\neq\mathcal C_\Delta$.

By Proposition~\ref{prop:identify-unipotent}, every unipotent class is $\mathcal C_\Gamma$ for a diagram $\Gamma$ or $\mathcal C'_{\Delta'}$ for a label $\Delta'$ with two unipotent classes. Since each $\mathcal C_\Gamma$ lies in $\mathcal H^{\mathrm u}_\k(\Gamma)$ and $\mathcal K_\Delta\neq\mathcal C_\Delta$, the class $\mathcal K_\Delta$ is not of the form $\mathcal C_\Gamma$. Thus there exists a label $\sigma(\Delta)$ with two unipotent classes such that $\mathcal K_\Delta=\mathcal C'_{\sigma(\Delta)}$. The classes $\mathcal K_\Delta$ for different $\Delta$ lie in different strata, so $\sigma$ is a permutation of the labels with two unipotent classes. By Proposition~\ref{prop:identify-unipotent}, the class $\mathcal K_\Delta$ lies in $\cl{\mathcal C_{\sigma(\Delta)}}$, so $\Delta\preceq\sigma(\Delta)$ for every such label $\Delta$. Since there are finitely many labels, the permutation $\sigma$ is the identity, and $\mathcal K_\Delta=\mathcal C'_\Delta$.
\end{proof}

\begin{corollary}\label{cor:unipotent-ordering}
Let $(G,p)$ be $(E_7,2)$, $(E_8,2)$ or $(E_8,3)$. There is an isomorphism of partially ordered sets from the set of unipotent classes of $G$ onto the set of nilpotent orbits of $\g$ other than the smaller orbit $A_6$ when $p=2$ and the smaller orbit $D_7$ when $(G,p)=(E_8,2)$. It sends $\mathcal C_\Gamma$ to $\mathcal O_\Gamma$ for every diagram $\Gamma$, and $\mathcal C'_\Delta$ to $\mathcal O'_\Delta$ for every label $\Delta$ with two unipotent classes.
\end{corollary}

\begin{proof}
This map is bijective by Propositions~\ref{prop:identify} and~\ref{prop:identify-unipotent}. Let $\mathcal C$ be a unipotent class, let $\mathcal O$ be its image, and let $\Gamma$ be the diagram such that $\mathcal C$ lies in $\mathcal H^{\mathrm u}_\k(\Gamma)$. Then $\mathcal O$ lies in $\mathcal H_\k(\Gamma)$, since every class and every orbit lies in the stratum of its label. For every diagram $\Gamma'$, each of the relations $\mathcal C\leq\mathcal C_{\Gamma'}$ and $\mathcal O\leq\mathcal O_{\Gamma'}$ holds if and only if $\Gamma\preceq\Gamma'$.

It remains to show that $\mathcal C\leq\mathcal C'_\Delta$ if and only if $\mathcal O\leq\mathcal O'_\Delta$, for every label $\Delta$ with two unipotent classes. If $\Gamma=\Delta$, then each of these relations holds if and only if it is an equality, since $\mathcal C_\Delta$ and $\mathcal O_\Delta$ are larger than $\mathcal C'_\Delta$ and $\mathcal O'_\Delta$. Suppose that $\Gamma\neq\Delta$. The exception in Lemma~\ref{lem:smaller-comparisons}\ref{comparisons:small} does not occur here, since the label $D_7$ has only one unipotent class. By that lemma, an orbit in $\mathcal H_\k(\Gamma)$ lies in $\cl{\mathcal O'_\Delta}$ if and only if $\Gamma\preceq a$ for some label $a$ in column $A$ of Table~\ref{tab:smaller-comparisons} in the row for $\Delta$.

\looseness=-1 Suppose first that $\mathcal C\leq\mathcal C'_\Delta$. The zero orbit lies in every closure, so we may assume that $\Gamma\neq0$. By Proposition~\ref{prop:unipotent-from-nilpotent}, the stratum $\mathcal H_\k(\Gamma)$ meets $\cl{\mathcal O'_\Delta}$. Thus $\Gamma\preceq a$ for some such label $a$, and therefore $\mathcal O\leq\mathcal O'_\Delta$.

For the converse, suppose that $\mathcal O\leq\mathcal O'_\Delta$. Then $\Gamma\preceq a$ for some such label $a$, and so $\mathcal C\leq\mathcal C_a$. Only one unipotent class has the label $a$, so $\mathcal C_a$ is the whole stratum $\mathcal H^{\mathrm u}_\k(a)$. Since $\mathcal O_a\leq\mathcal O'_\Delta$, Proposition~\ref{prop:unipotent-from-nilpotent} gives $\mathcal C_a\leq\mathcal C'_\Delta$, and therefore $\mathcal C\leq\mathcal C'_\Delta$.
\end{proof}

\looseness=-1 By Corollary~\ref{cor:unipotent-ordering} and Proposition~\ref{prop:generators}, the closure orderings on unipotent classes for $(E_7,2)$, $(E_8,2)$ and $(E_8,3)$ are those shown in Appendix~\ref{sec:diagrams}, where for $p=2$ the classes $\mathcal C_{A_6}$ and $\mathcal C_{D_7}$ have the labels $A_6$ and $D_7$. Together with Sections~\ref{sec:dense-classes} and~\ref{sec:unipotent-g2-f4}, this completes the proof of Theorem~\ref{thm:orders} for unipotent classes.

\looseness=-1 After Spaltenstein's labels are translated, the orderings for $(E_7,2)$, $(E_8,2)$ and $(E_8,3)$ agree with his diagrams in \cite[Section~IV.2, pp.~248--249]{Spa82}. In an addendum in \cite[p.~258]{Spa82} he noted that Mizuno's tables contain several errors, and that his results agree with Mizuno's lemmas wherever the tables differ.
\makeatletter\enddoc@text\let\enddoc@text\relax\makeatother
\appendix
\section{Hasse diagrams for the closure orderings}\label{sec:diagrams}

In each of the following diagrams, a row contains the orbits or classes of the dimension shown on the left, and a line joins each orbit or class to those that it covers. The larger of two orbits or classes with the same label has the subscript $p$, whereas Spaltenstein gives it to the smaller one in \cite{Spa82,Spa84}. When a diagram is for both nilpotent orbits and unipotent classes, $0$ also stands for the identity class.

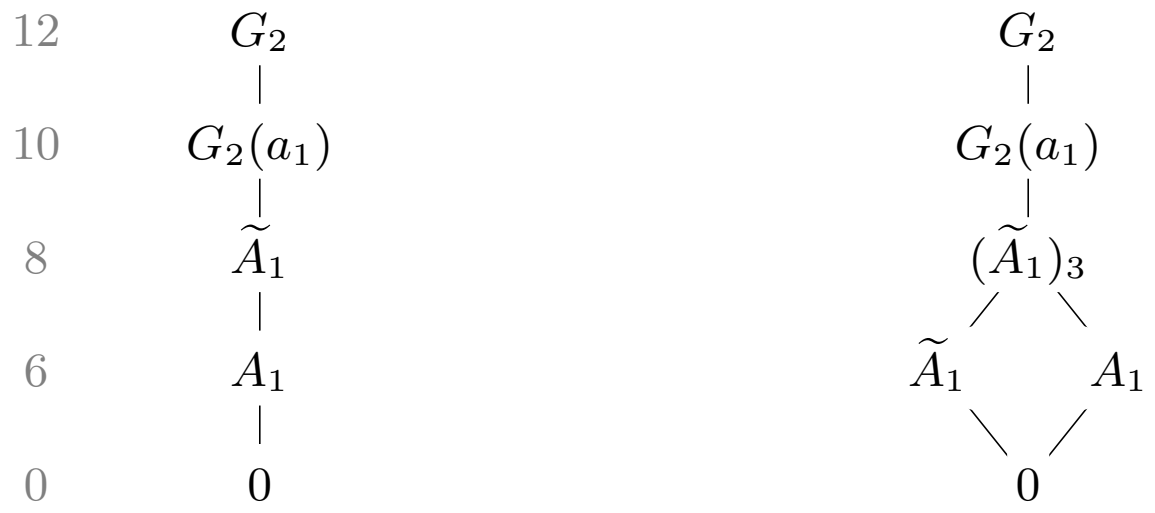
\makeatletter
\pgfdeclareshape{hasse label}{%
  \inheritsavedanchors[from=rectangle]%
  \inheritanchorborder[from=rectangle]%
  \inheritanchor[from=rectangle]{center}\inheritanchor[from=rectangle]{base}%
  \backgroundpath{%
    \southwest\pgf@xa=\pgf@x\pgf@ya=\pgf@y
    \northeast\pgf@xb=\pgf@x\pgf@yb=\pgf@y
    \pgf@xc=.25\pgf@xb\advance\pgf@xc by-.25\pgf@xa
    \pgfpathmoveto{\pgfpoint{\pgf@xa}{\pgf@ya-1pt}}%
    \pgfpathlineto{\pgfpoint{\pgf@xa+\pgf@xc}{\pgf@ya}}%
    \pgfpathlineto{\pgfpoint{\pgf@xb-\pgf@xc}{\pgf@ya}}%
    \pgfpathlineto{\pgfpoint{\pgf@xb}{\pgf@ya-1pt}}%
    \pgfpathlineto{\pgfpoint{\pgf@xb}{\pgf@yb+1pt}}%
    \pgfpathlineto{\pgfpoint{\pgf@xb-\pgf@xc}{\pgf@yb}}%
    \pgfpathlineto{\pgfpoint{\pgf@xa+\pgf@xc}{\pgf@yb}}%
    \pgfpathlineto{\pgfpoint{\pgf@xa}{\pgf@yb+1pt}}%
    \pgfpathclose}}
\makeatother
\tikzset{
  hasse/.style 2 args={line width=0.3pt,every node/.style={font=\footnotesize,inner xsep=1.5pt,inner ysep=0.5pt,text height=#1,text depth=#2}},
  orbit/.style={shape=hasse label,fill=white},
  dim/.style={text=gray}}

\newcommand{\captionline}[1]{{\leftskip=0.6em plus 1fil\rightskip=0.6em plus 1fil#1\par}}

\begin{figure}[H]
\centering
\begin{minipage}[b]{0.28\textwidth}
\centering

\end{minipage}

\vspace{\abovecaptionskip}
\captionline{Nilpotent orbits and unipotent classes in type $G_2$ for $p\neq3$ (left) and $p=3$ (right).}
\end{figure}

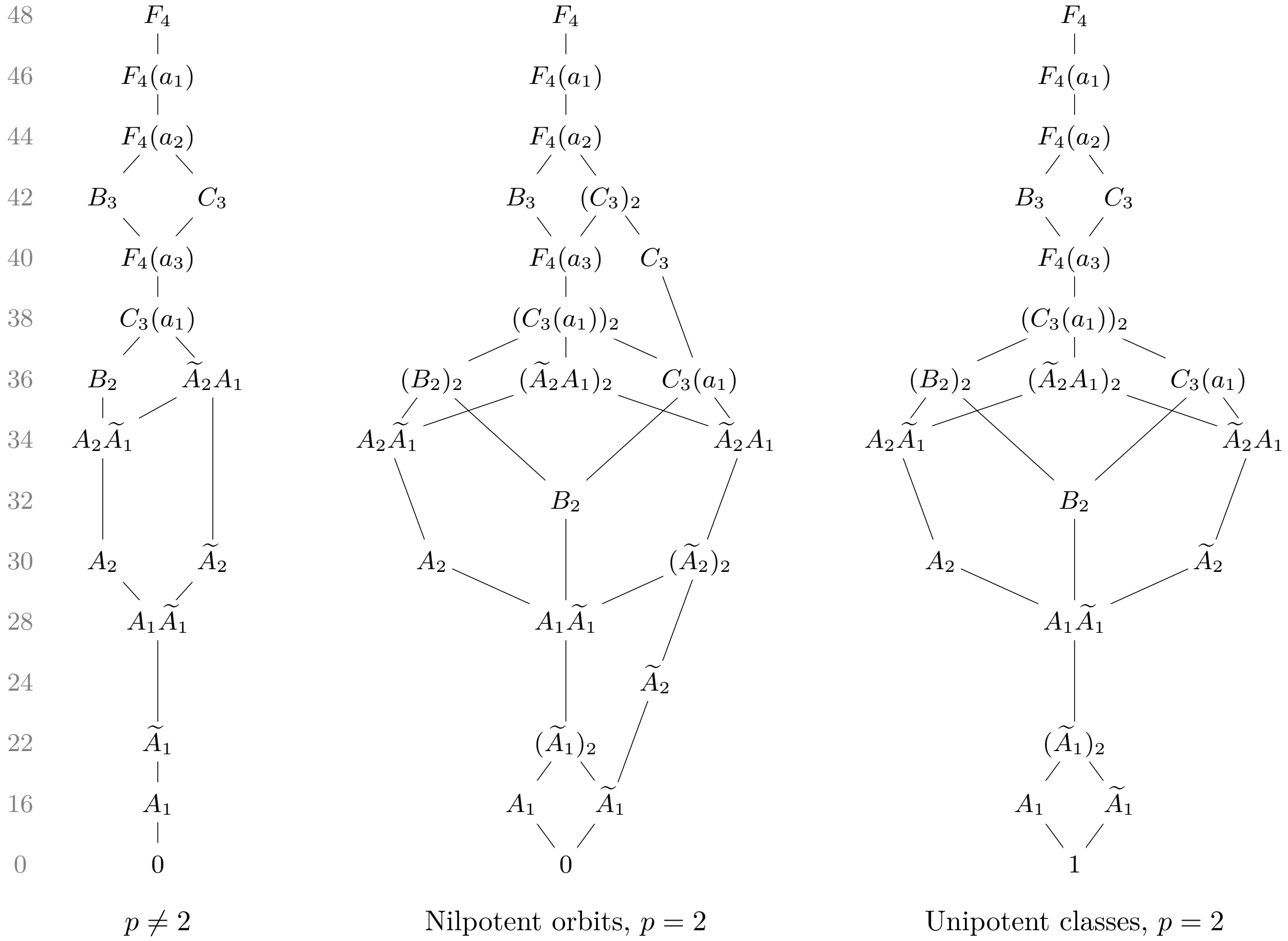
\begin{figure}[H]
\centering
\begin{minipage}[b]{0.26\textwidth}
\centering
%
\end{minipage}

\vspace{\abovecaptionskip}
\captionline{Nilpotent orbits and unipotent classes in type $F_4$.}
\end{figure}

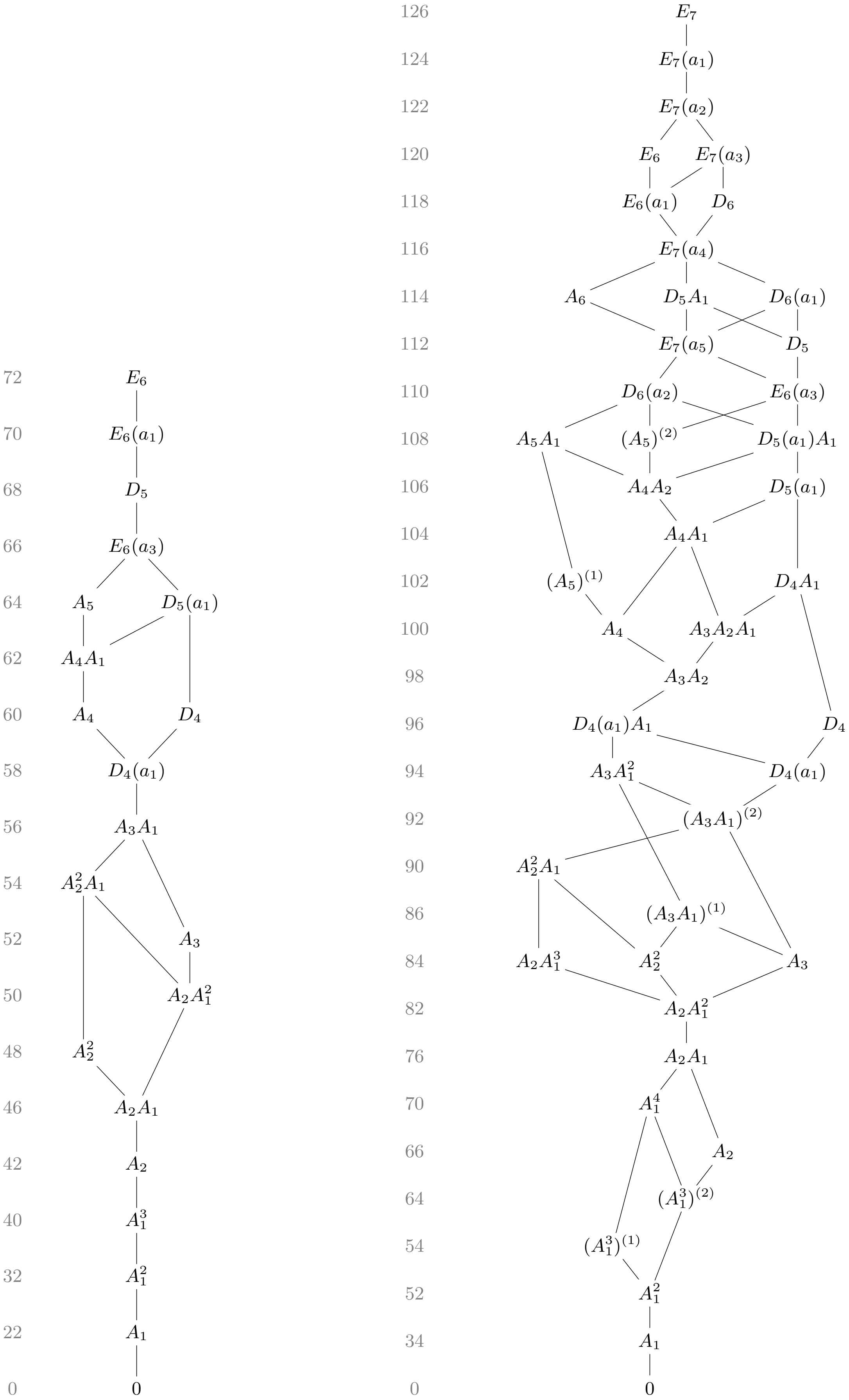
\begin{figure}[H]
\centering
\begin{minipage}[b]{0.48\textwidth}
\centering
%
\end{minipage}

\vspace{\abovecaptionskip}
\captionline{Nilpotent orbits and unipotent classes in type $E_6$ for every $p$ (left) and in type $E_7$ for $p\neq2$ (right).}
\end{figure}

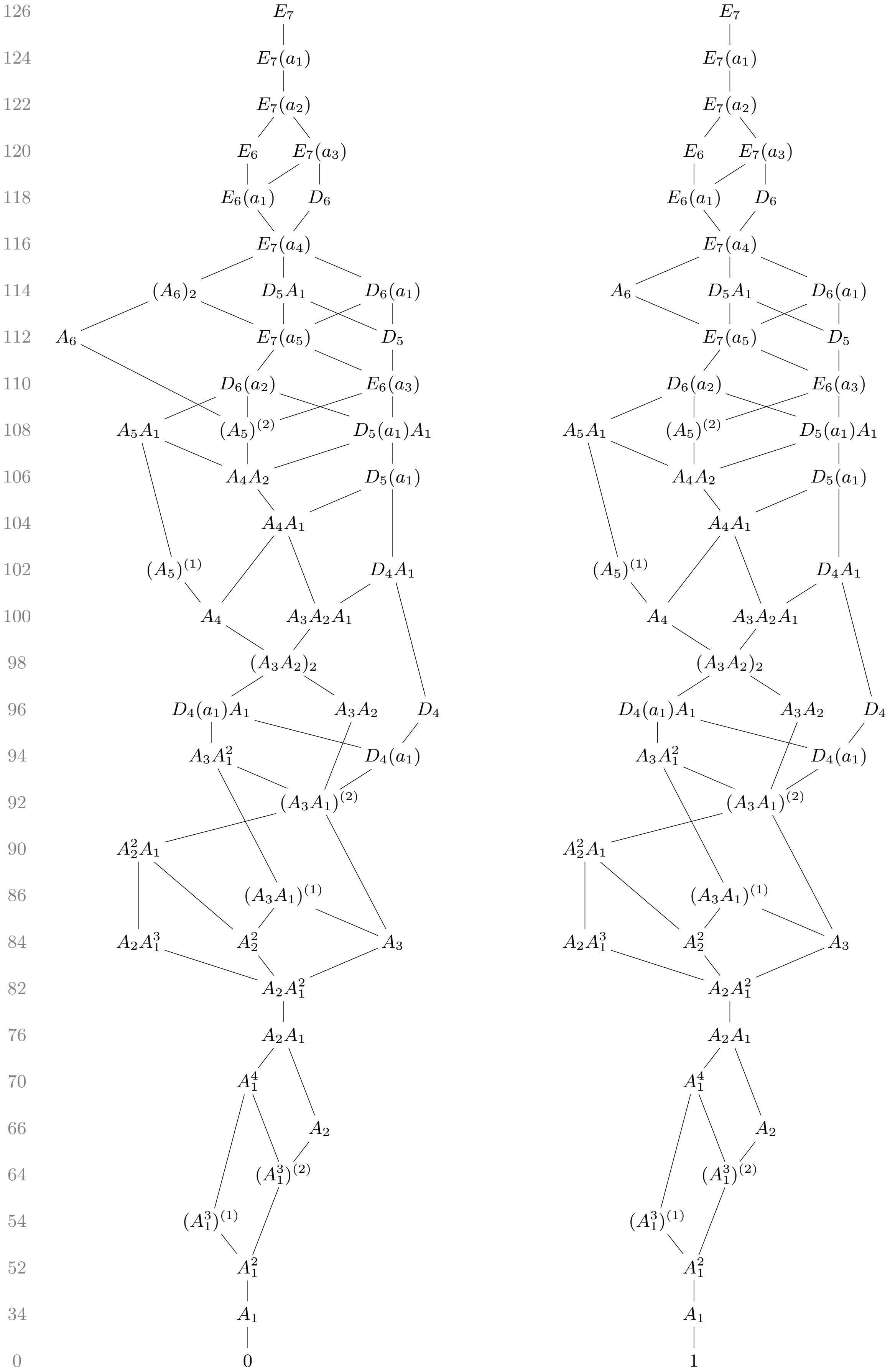
\begin{figure}[H]
\centering
\begin{minipage}[b]{0.51\textwidth}
\centering
%
\end{minipage}

\vspace{\abovecaptionskip}
\captionline{Nilpotent orbits (left) and unipotent classes (right) in type $E_7$ for $p=2$.}
\end{figure}

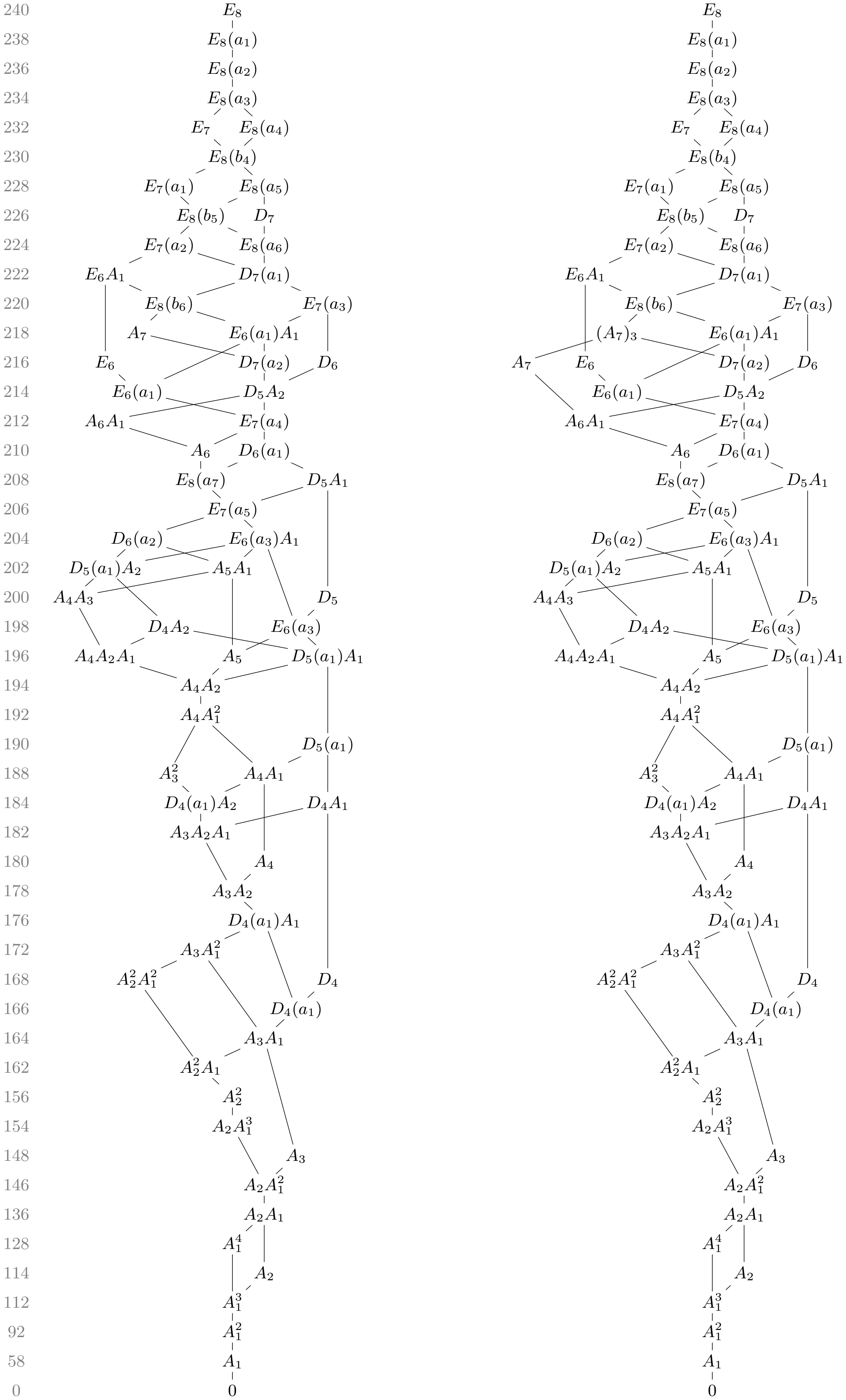
\begin{figure}[H]
\centering
\begin{minipage}[b]{0.51\textwidth}
\centering
%
\end{minipage}

\vspace{\abovecaptionskip}
\captionline{Nilpotent orbits and unipotent classes in type $E_8$ for $p\neq2,3$ (left) and $p=3$ (right).}
\end{figure}

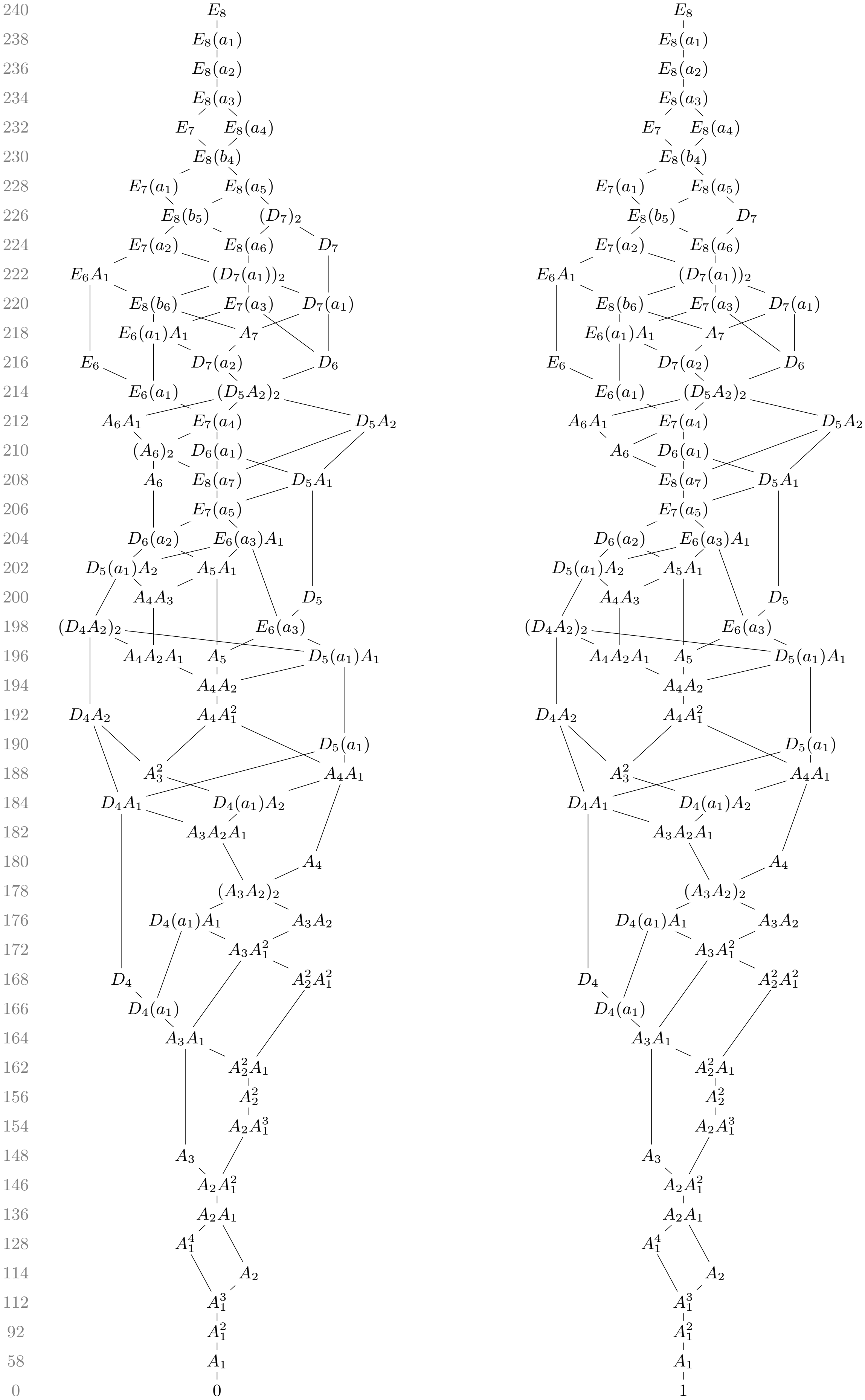
\begin{figure}[H]
\centering
\begin{minipage}[b]{0.51\textwidth}
\centering
%
\end{minipage}

\vspace{\abovecaptionskip}
\captionline{Nilpotent orbits (left) and unipotent classes (right) in type $E_8$ for $p=2$.}
\end{figure}
\end{document}